\documentclass[11pt]{article}
\usepackage[T1]{fontenc}
\usepackage{lmodern}
\usepackage[margin=1in]{geometry}
\usepackage{amssymb,amsthm}
\usepackage{graphicx,caption,booktabs,array}
\usepackage{xcolor}
\newenvironment{revision}{\begingroup\color{black}}{\endgroup}
\newcommand{\reviewblue}[1]{\textcolor{black}{#1}}
\usepackage{microtype,needspace}
\newcommand{\Description}[1]{}
\usepackage[numbers,sort&compress]{natbib}
\usepackage[hidelinks]{hyperref}
\usepackage{xurl}
\usepackage{amsmath,mathtools}
\usepackage{tikz}
\usepackage{wrapfig}
\usetikzlibrary{arrows.meta,calc}
\numberwithin{equation}{section}
\usepackage{aliascnt}
\usepackage[capitalise,nameinlink,noabbrev]{cleveref}
\newtheorem{theorem}{Theorem}[section]
\newaliascnt{lemma}{theorem}
\newtheorem{lemma}[lemma]{Lemma}
\aliascntresetthe{lemma}
\newaliascnt{corollary}{theorem}
\newtheorem{corollary}[corollary]{Corollary}
\aliascntresetthe{corollary}
\newaliascnt{proposition}{theorem}
\newtheorem{proposition}[proposition]{Proposition}
\aliascntresetthe{proposition}
\theoremstyle{definition}
\newaliascnt{definition}{theorem}

\aliascntresetthe{definition}
\newtheorem{assumption}{Assumption}

\crefname{assumption}{Assumption}{Assumptions}
\Crefname{assumption}{Assumption}{Assumptions}
\newcommand{\PP}{\mathbb P}
\newcommand{\EE}{\mathbb E}
\newcommand{\CC}{\mathcal C}
\newcommand{\pDim}{\textcolor{black}{\theta_d}}
\newcommand{\lambdaCrit}{\textcolor{black}{\lambda_c(d)}}

\newcommand{\Man}{\textcolor{black}{\mathcal M}}

\newcommand{\dif}{\mathrm{d}}

\newcommand{\diam}{\operatorname{diam}}
\newcommand{\TV}{\mathrm{TV}}

\newcommand{\sss}{\scriptscriptstyle}
\newcommand{\pto}{\xrightarrow{\sss \mathbb{P}}}

\newcommand{\blfootnote}[1]{%
  \begingroup
  \renewcommand{\thefootnote}{}%
  \footnotetext{#1}%
  \endgroup
}
\title{\reviewblue{Giants in Motion: Dynamic Percolation and Broadcasting in Interacting Mobile Geometric Graphs}}
\author{%
  \textsc{Eashvar Srinivasan}\thanks{Georgia Institute of Technology.
    Email: \href{mailto:esrinivasan3@gatech.edu}{\texttt{esrinivasan3@gatech.edu}}},\quad
  \textsc{Souvik Dhara}\thanks{Georgia Institute of Technology.
    Email: \href{mailto:sdhara@gatech.edu}{\texttt{sdhara@gatech.edu}}},\quad
  and\quad
  \textsc{Harsha Honnappa}\thanks{Purdue University.
    Email: \href{mailto:honnappa@purdue.edu}{\texttt{honnappa@purdue.edu}}}%
}
\date{}
\hypersetup{pdftitle={Giants in Motion: Dynamic Percolation and Broadcasting in Interacting Mobile Geometric Graphs},pdfauthor={}}
\providecommand{\doi}[1]{\href{https://doi.org/#1}{doi: #1}}
\begin{document}
\maketitle

\begin{abstract}
How does information spread through a dynamic network of moving particles?
We study this question for a system of \(N\) interacting diffusions on a
compact \(d\)-dimensional Riemannian manifold of unit volume without
boundary, with \(d\ge2\). The particles start from independent uniform
locations and evolve with independent Brownian noise and bounded drifts
that may depend on the history of the entire system. At each time, two
particles are joined by an edge if their geodesic distance is at most
\(r_N\), and a message travels through connected components in the system. Versions of this model have been studied under the name
\emph{mobile geometric graphs}. Our general setting is motivated by
attention mechanisms in noisy transformers and the stability of orbital
networks in low Earth orbit.

In the thermodynamic regime \(Nr_N^d\to\lambda\), we show that the
static continuum percolation threshold separates two time scales for
broadcast. Above the threshold, a message from a single source reaches
every particle within \(O(r_N^2\log N(\log\log N)^2)\) time with high
probability. Below the threshold, full broadcast requires at least
order \(r_N\) time with high probability, a polynomially longer time
scale. We also establish several results of independent interest for
these mobile geometric graphs. We prove uniform-in-time concentration of the
size of the supercritical giant component and obtain tail bounds for
the detection time, when the source first encounters another particle,
and the percolation time, when it first encounters the giant component.
We also provide bounds on the time required for the message to reach a
\(1-o(1)\) fraction of the particles.
\end{abstract}

\noindent\textbf{Keywords:} dynamic continuum percolation, broadcast time, interacting diffusions, dynamic random graphs, random geometric graphs, mobile geometric graphs, stochastic geometry.

\blfootnote{%
  \textit{Acknowledgments.} ES acknowledges
  the summer internship program at the Edwardson School of Industrial
  Engineering, Purdue University, where the project started. HH acknowledges Abhi Deshmukh IE Frontiers Grant, from the Edwardson School of Industrial Engineering.
}

\section{Introduction}\label{sec:introduction}
Consider a collection of $N$ particles on a compact $d$-dimensional Riemannian manifold of unit volume, with $d\ge 2$. The particles start from independent uniform locations and each follows a diffusive trajectory according to some stochastic differential equations (SDEs). At each time $t$, two particles are joined by an edge if their geodesic distance is at most $r_N$. As the particles move into and out of range, edges appear and disappear, yielding a time-evolving random graph known as a \emph{mobile geometric graph}~\cite{sinclair2010mobile,peres2013}.
At each fixed time, the particle locations and the edges between them form a \emph{random geometric graph} (RGG). A classical question stemming from continuum percolation theory concerns the emergence of a \emph{giant component}~\cite{meester-roy1996,penrose-pisztora1996,penrose2003random}. In the thermodynamic regime with $Nr_N^d\to\lambda$, there is a dimension-dependent threshold $\lambda_c(d)\in(0,\infty)$ separating the subcritical and the supercritical phase. 
If $\lambda<\lambda_c(d)$, the largest component has at most logarithmic size with high probability. If $\lambda>\lambda_c(d)$, the largest component contains $(\zeta_\lambda\mp o(1))N$ vertices for some $\zeta_\lambda>0$, while the second-largest component has at most polylogarithmic size, with high probability~\cite{dubin2026geometry,duminil2020,penrose-pisztora1996,penrose2003random}.

An important reason to study these evolving models is to understand
how information spreads through temporal networks.
Particles that are initially disconnected may later come into contact,
exchange information, and carry it to others. We assume that information
is transmitted instantaneously throughout each connected component.
Starting with information
held by a designated source, three fundamental questions arise
\cite{peres2013,sinclair2010mobile}.
The \emph{detection time} is the time until the source first passes
information to another particle. The \emph{percolation time} is the time
until the source first passes information directly to the giant component.
The \emph{broadcast time} is the time until its information reaches every particle. Our study is motivated
by the following two applications.

\paragraph{Motivation 1: Noisy Transformers.}
Large language models based on transformer neural networks divide input text into tokens, map
them to vectors called embeddings, and use successive self-attention layers \cite{vaswani2017,rigollet2026}
to update each token's representation using information from the tokens it
is ``permitted to attend to''~\cite{vaswani2017}. 
Mathematically, self-attention can be modeled as a dynamical system on the $d$-dimensional sphere $\mathbb{S}^d$ in
which token representations $\{X_i : i \in [N]\}$, evolve through successive layers (see Rigollet's recent ICM
survey~\cite{rigollet2026}). In an idealized continuous-depth formulation,
time represents depth. An emerging line of work studies the resulting
systems of coupled ordinary differential equations (ODEs) and establishes results on
synchronization~\cite{geshkovski2025} and
metastability~\cite{geshkovski2024,karagodin2024}. More recent work
considers \emph{noisy transformers}~\cite{shalova2026,balasubramanian2025,mun2026,rigollet2026},
in which token representations evolve according to stochastic differential equations (SDEs) of the form,
\begin{equation}\label{eq:intro-attention-sde}
 \dif X_i(t)=P_{X_i(t)}\,\dif W_i(t)-\frac d2X_i(t)\,\dif t
 +P_{X_i(t)}\left(\frac1N\sum_{j=1}^N
 e^{\theta X_i(t)\cdot X_j(t)}X_j(t)\right)\,\dif t, \quad i \in [N], 
\end{equation}
where $P_x=I-xx^{\mathsf T}$, and $\theta\ge0$. The attractive drift term describes the attention mechanism, while
the independent Brownian motions $\{W_i : i \in [N]\}$ model random perturbations as depth
increases~\cite[Section~7]{rigollet2026}.
Much of this literature studies equilibria of the McKean--Vlasov equation
obtained in the mean-field limit as the number of tokens $N$ tends to
infinity. Results include the existence of stationary solutions, uniqueness
under sufficiently strong noise, and bifurcation of nonuniform equilibria
on spheres~\cite{shalova2026}. Related work characterizes continuous and
discontinuous transitions of global free-energy minimizers on the circle
and in arbitrary dimension~\cite{balasubramanian2025,mun2026}.

The performance of transformer neural networks depends on how effectively each token's representation incorporates context relevant to a given task. How does the depth (i.e., the number of layers) of a network affect the
information flow from a given token to others? We refer interested readers to accessibility in sparse-transformer
theory~\cite{yun2020sparse,cheng2025unified} and attention
rollout~\cite{abnar2020} for related notions of information propagation in transformers, and to
Reformer~\cite{kitaev2020reformer} and Routing Transformer~\cite{roy2021routing}
which use geometric proximity between token representations as a basis for
selecting attention connections. The mathematical problems in this paper address this high-level question in the idealized noisy transformer setting. 

\paragraph{Motivation 2: Collisions in Low Earth Orbit.}
Low Earth orbit (LEO) encompasses orbits at altitudes of roughly
160 to 2,000~km above Earth's surface~\cite{esa-orbits,esa-spacecraft-orbits}.
Over the past decade, the number of active satellites in LEO has grown
rapidly as commercial and government operators have expanded satellite
systems for communications, Earth observation, and disaster
response~\cite{oecd2026space}. These satellites share orbital space with
defunct spacecraft and debris, making it increasingly important to
understand how frequently objects come into close proximity and when
such encounters pose a collision risk.
The usual approach relies on simulations of the orbital debris
environment~\cite{ordem,Legend,solem}. Such simulations are computationally
expensive, and it often do not characterize the statistical
properties that govern the long-term stability of the system. Stochastic
models for LEO have largely drawn inspiration from compartmental models that use
low-dimensional ODEs to track average populations of
objects~\cite{talent,fade,mocat}. Recent studies also examine how
fluctuations in these compartmental models affect the evolution of the
populations~\cite{behera2026orbital,choi2026narrow}.
These compartmental models omit spatial information such as the relative
positions of individual objects. In an idealized high-fidelity model, one may represent objects in LEO as particles and use
their proximity as a measure of collision risk. The detection time then
measures the waiting time until a designated object first comes within a
prescribed distance of another object. The percolation time measures the
waiting time until it first encounters a member of a large group connected
by such proximity links. These encounter times motivate the mathematical
results developed here. Connecting them quantitatively to collision risk
requires a model calibrated to orbital motion, positional uncertainty,
and avoidance maneuvers, which we will explore in future work.

\paragraph*{Mathematical literature on mobile geometric graphs.}
Mobile geometric graphs have their roots in the theory of dynamic
Boolean percolation. On discrete spaces, two prominent lines of work
concern trees and lattices. On trees, the papers
\cite{haggstrom1997dynamical,haggstrom1999nearcritical,khoshnevisan2008trees,peres2009sensitivity}
study exceptional times for percolation in models where edges open and
close according to independent Markov chains. On lattices, an extensive
literature studies models related to the frog model, in which particles
perform random walks and carry an ``infection''. Questions include the
growth and asymptotic shape of the infected region on
\(\mathbb Z^d\)~\cite{kesten2005spread,kesten2008shape,berard2016front,dauvergne2023spread}
and the time for a message to reach all walkers on finite grids and
discrete tori~\cite{pettarin2011tight,lam2012dissemination,gracar2018flooding}.
In the continuum, van den Berg, Meester, and White~\cite{vandenberg1997} were the first to introduce a dynamic Boolean model on \(\mathbb R^d\) in which infinitely many particles initially form a homogeneous Poisson point process and move independently according to processes with stationary increments, thereby generating an evolving continuum percolation model.
For Brownian particles, they proved that, almost surely, percolation occurs
at every time above the static percolation threshold and at no time
below it.

The questions related to detection time, percolation time, and broadcast time were studied for this particle system subsequently. 
An exact formula for the detection-time tail of a fixed target
was obtained in~\cite{kesidis2003surveillance} in terms of the expected
volume of the Wiener sausage, the region swept out by a radius-\(r\)
ball along a single Brownian path.
The term \emph{mobile geometric graph} was introduced
in~\cite{sinclair2010mobile}. This work and~\cite{peres2013}
established tail bounds for detection and percolation times, while
isolation times were studied in~\cite{peres2013isolation}.
In the infinite particle system, the time required to broadcast a
message to every particle is almost surely infinite, so full broadcast
has only been studied for large but finite systems of Brownian particles.
On the \(d\)-dimensional torus, an upper bound of
\(O(\log N(\log\log N)^{3+6/d})\) was obtained for the broadcast
time~\cite[Corollary~1.7]{peres2013}. More recently, a bound of
\(O(\log N(\log\log N)^{\varepsilon})\) for every fixed
\(\varepsilon>0\) was obtained for the mobile soft Boolean model
on the torus, which permits long-range connections at each fixed
time~\cite{gracar2024mobile}.
Detection-time bounds have also been obtained for a mobile random
geometric graph in the hyperbolic plane~\cite{kiwi2022hyperbolic}
and for dynamic Boolean models with random radii and independent
\(\alpha\)-stable particle motions~\cite{gracar2026detection}.
These works are direct precedents
for ours. Related work studied the fraction of time that the origin
belongs to the infinite component under a different model of particle
motion~\cite{hirsch2022percolation}. Results for related epidemic
models include a shape theorem for the Brownian frog
model~\cite{beckman2018frog} and results on survival and extinction
for Brownian snails with removal~\cite{grimmett2022snails,hartarsky2023snails}.

\paragraph{Our contributions.}
We consider a finite system with \(N\) particles initialized independently and uniformly on a
compact, connected, unit-volume Riemannian manifold of dimension \(d\ge2\)
without boundary. The particles evolve according to SDEs having independent Brownian components and
uniformly bounded drifts that may depend on the history of the entire
system. 
This general set up is motivated by the two potential application areas mentioned above.
We assume that \(Nr_N^d\to\lambda\in(0,\infty)\), with
\(\lambda\ne\lambdaCrit\), where \(\lambdaCrit\) denotes the static
continuum percolation threshold in \(\mathbb R^d\)
(\cref{ass:scaling}). Under the standing assumptions on the source
\(X_0\), we obtain the following results.
\begin{enumerate}
\item \emph{Detection.}
We bound the upper tail of the time until the source first comes within
distance \(r_N\) of another particle and show that its expectation is
\(\Theta(r_N^2)\) (\cref{thm:detection}).

\item \emph{Dynamic giant.} We prove time uniform bounds on the size of the giant component. Above the threshold, for any \(\varepsilon>0\), the proportion of
vertices in the unique giant component lies between
\((1-\varepsilon)\pDim(\lambda)\) and \((1+\varepsilon)\pDim(\lambda)\) throughout \([0,c_0r_N]\), while the second-largest component has
\(O((\log N)^d)\) particles throughout the same interval. Below the
threshold, the largest component has \(O(\log N)\) particles throughout
this interval. These bounds hold with high probability and, for
independent Brownian particles, extend to \([0,N^\gamma]\) for every
fixed \(\gamma>0\) (\cref{thm:drift-giant}).

\item \emph{Percolation.}
Above the threshold, we bound the upper tail of the time until the
source first contacts the giant component.
When the \(N\) particles follow independent Brownian motions, the
expected percolation time is shown to be \(\Theta(r_N^2)\) (\cref{thm:drift-tails}).

\item \emph{Broadcast.}
Above the threshold, the time to inform every particle is at least
\(cr_N^2\log N\) and at most \(Cr_N^2\log N(\log\log N)^2\), both
with high probability and in expectation
(\cref{thm:drift-complete}\textup{(i)}). For every fixed \(\alpha>0\),
informing a fraction \(1-(\log N)^{-\alpha}\) of the particles takes
only \(O(r_N^2(\log\log N)^3)\) time in expectation
(\cref{cor:almost-full-broadcast}). Below the threshold, if the source
also follows Brownian motion with uniformly bounded drift, full
broadcast requires at least \(cr_N\) time with high probability,
giving a polynomial separation between the two regimes
(\cref{thm:drift-complete}\textup{(ii)}).
\end{enumerate}

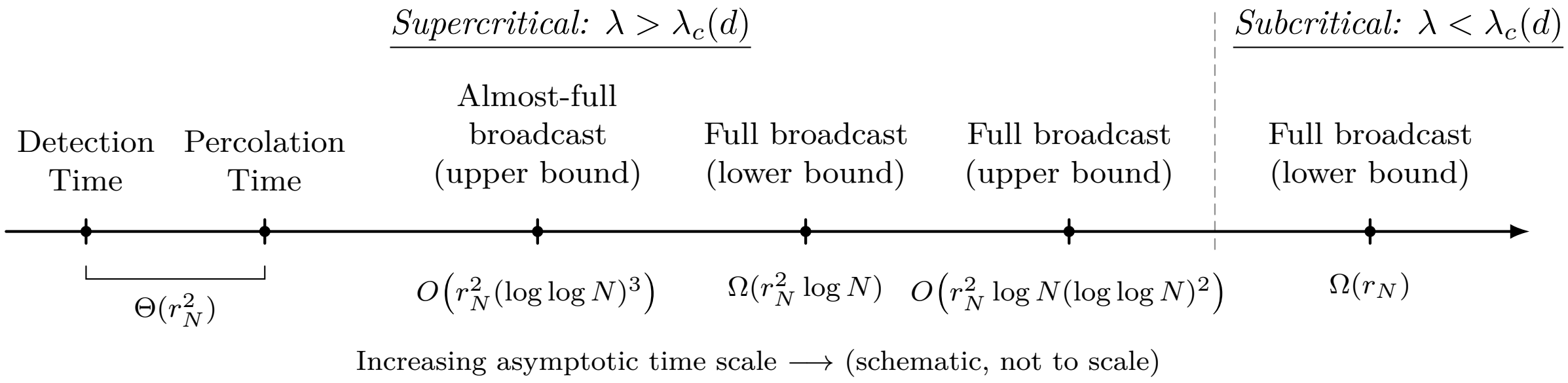
\begin{figure}[!ht]
\centering
\begin{tikzpicture}[x=.95cm,y=1cm,>=Latex,
  every node/.style={font=\footnotesize,text=black,align=center},
  draw=black,line cap=round]

\node[font=\small] at (6.0,2.05)
  {\underline{\emph{Supercritical:} $\lambda>\lambdaCrit$}};
\node[font=\small] at (14.8,2.05)
  {\underline{\emph{Subcritical:} $\lambda<\lambdaCrit$}};
\draw[black!45,densely dashed] (12.85,-.18)--(12.85,2.25);
\draw[black,thick,-{Latex[length=2mm]}] (0,0)--(16.2,0);
\foreach \x in {.85,2.75,5.65,8.5,11.3,14.5}{
  \draw[black,thick] (\x,-.12)--(\x,.12);
  \fill[black] (\x,0) circle (1.6pt);
}
\node[above,text width=1.7cm] at (.85,.28) {Detection\\Time};
\node[above,text width=2.0cm] at (2.75,.28) {Percolation\\Time};
\node[above,text width=2.3cm] at (5.65,.28)
  {Almost-full broadcast\\(upper bound)};
\node[above,text width=2.1cm] at (8.5,.28)
  {Full broadcast\\(lower bound)};
\node[above,text width=2.1cm] at (11.3,.28)
  {Full broadcast\\(upper bound)};
\node[above,text width=2.1cm] at (14.5,.28)
  {Full broadcast\\(lower bound)};
\draw[black] (.85,-.35)--(.85,-.48)--(2.75,-.48)--(2.75,-.35);
\node[below,font=\scriptsize] at (1.8,-.49) {$\Theta(r_N^2)$};
\node[below,font=\scriptsize] at (5.65,-.28) {$O\!\left(r_N^2(\log\log N)^3\right)$};
\node[below,font=\scriptsize] at (8.5,-.28) {$\Omega(r_N^2\log N)$};
\node[below,font=\scriptsize] at (11.3,-.28) {$O\!\left(r_N^2\log N(\log\log N)^2\right)$};
\node[below,font=\scriptsize] at (14.5,-.28) {$\Omega(r_N)$};
\node[below,font=\scriptsize] at (8,-1.05)
 {Increasing asymptotic time scale $\longrightarrow$ (schematic, not to scale)};
\end{tikzpicture}
\captionsetup{labelfont={color=black}}
\caption{Time-scale comparison of detection, percolation, and broadcast.
The almost-full bound concerns broadcasting to a fraction
$1-(\log N)^{-\alpha}$ of vertices, for fixed $\alpha>0$.}
\label{fig:time-scales}
\end{figure}

\section{Mathematical framework}\label{sec:notation}
\subsection{Model description}\label{sec:model}

\subsubsection*{Notation.}
Throughout, \(|x|\) denotes the Euclidean \(\ell_2\) norm of a vector,
and \(x\cdot y\) denotes the dot product.
\reviewblue{For a finite set $A$, $|A|$ denotes its cardinality. We use $\mathcal C$ to denote connected components.}
We use the standard Bachmann--Landau asymptotic notation
\(o(\cdot)\), \(O(\cdot)\), and \(\Omega(\cdot)\).
\begin{revision}

Let $(\mathcal M,g)$ be a fixed smooth compact connected Riemannian manifold
without boundary, of dimension $d\ge2$, with $\operatorname{vol}_g(\mathcal M)=1$. Here $g$ is the Riemannian
metric and $\operatorname{vol}_g$ is its volume measure. Throughout,
$\mathcal M$ is equipped with the Borel $\sigma$-algebra generated by
the geodesic-distance topology.
Write $d(x,y)=d_g(x,y)$ for the geodesic distance and let $\mu=\operatorname{vol}_g$ be the
uniform probability measure on $\mathcal M$.
For $B_r(x)=\{y:d(x,y)\le r\}$ and the Euclidean unit-ball volume $\kappa_d$,
\[
 \mu(B_r(x))=\kappa_dr^d(1+O(r^2))
\]
uniformly in $x$. See Lemma~\ref{lem:main-flatten}.

\par\smallskip\noindent\textbf{Particle motions.}\label{def:source-classes}
Now we discuss the motion of the particles. Particle $0$ denotes an additional
source particle, initially holding the information. For $i\in\{0,\ldots,N\}$,
$X_i(t)$ denotes the position of particle $i$ at time $t$.
Fix a smooth isometric embedding $\iota:\mathcal M\hookrightarrow\mathbb R^D$.
Let $P_x$ be the projection onto $T_x\mathcal M$. Write $\Delta_g$
for the Laplace--Beltrami operator associated with $g$, and set
$H=\Delta_g\iota$.
We identify $\mathcal M$ with its embedded image and write the following
It\^o equations in $\mathbb R^D$. The class $\mathcal I_K$ consists of
$\mathcal M$-valued source processes satisfying
\begin{equation}\label{eq:source-ito-class}
 \mathcal I_K:\quad \dif X_0(t)=b(t)\,\dif t+\sigma(t)\,\dif W_0(t),\qquad
 |b(t)|+\|\sigma(t)\|_{\rm HS}\le K,
\end{equation}
with arbitrary initial law on $\mathcal M$. The coefficients must keep
$X_0$ on $\mathcal M$. In particular, $b$ is the total ambient It\^o
drift and includes the geometric correction determined by $\sigma$.
For projected Brownian noise $\sigma=P_{X_0}$, this means
$b=\beta+\tfrac12H(X_0)$ with tangent drift $\beta$.
Here $|b(t)|$ is the Euclidean norm in
$\mathbb R^D$, and $\|\sigma(t)\|_{\rm HS}
=(\sum_{a,b}\sigma_{ab}(t)^2)^{1/2}$ is the Hilbert--Schmidt norm.
For tangent vectors, the Euclidean norm agrees with the Riemannian norm
because the embedding is isometric. Define the $\mathcal M^N$-valued process
$\mathbf X(t)=(X_1(t),\ldots,X_N(t))$ and its history
$\mathbf X_{[0,t]}=(\mathbf X(s))_{0\le s\le t}$.
For $i\in[N]$, the class $\mathcal S_B$ is specified by
\begin{equation}\label{eq:source-manifold-class}
 \mathcal S_B:\quad
 \begin{cases}
 \dif X_i(t)=P_{X_i(t)}\,\dif W_i(t)+\tfrac12H(X_i(t))\,\dif t
       +\beta_i(t,\mathbf X_{[0,t]};X_{0,[0,t]})\,\dif t,\\
 X_i(0)\sim\mu,\quad
 \beta_i(t,\mathbf X_{[0,t]};X_{0,[0,t]})\in T_{X_i(t)}\mathcal M,\\
 |\beta_i(t,\mathbf X_{[0,t]};X_{0,[0,t]})|\le B.
 \end{cases}
\end{equation}
The processes $W_i$ are standard
Brownian motions in $\mathbb R^D$, with generator
$\tfrac12\Delta_{\mathbb R^D}$. The coefficients are progressively measurable,
and $K,B$ do not depend on $N$.

In these definitions, the other particles have independent uniform
initial positions and independent Brownian drivers relative to a common
filtration. We consider adapted weak solutions. The source is adapted
to its own filtration and is independent of the other particles' initial
positions and Brownian drivers.
\begin{assumption}[Particle motions]\label{def:source-independence}
The source satisfies $X_0\in\mathcal I_K$, and the other particles
satisfy $X_i\in\mathcal S_B$ for $i\in[N]$.
\end{assumption}
Each theorem specifies any changes to these default classes.

Here $X_{0,[0,t]}=(X_0(s))_{0\le s\le t}$ allows dependence on the source
as well as on the other particles. The term $\tfrac12H$ is the geometric It\^o correction, so setting
$\beta_i=0$ gives Brownian motion on $\mathcal M$ with generator
$\tfrac12\Delta_g$ \cite[Chapter~3]{hsu2002}.
The system with $B=0$ consists of independent standard Brownian
motions (SBM), each in $\mathcal S_0$. Their joint distribution remains
$\mu^{\otimes N}$ at every deterministic time.

\subsubsection*{Mobile geometric graph.}
For continuous particle trajectories $X_1,\ldots,X_N$ on $\mathcal M$,
let $G_N(t,r_N)$ have vertex set $[N]=\{1,\ldots,N\}$, with an edge
between distinct particles $i,j$ whenever $d(X_i(t),X_j(t))\le r_N$.
Particle motion creates and removes edges over time.
For independent Brownian particles initialized according to a homogeneous
Poisson process in $\mathbb R^d$, this construction is studied under the
name \emph{mobile geometric graph} \cite{sinclair2010mobile,peres2013}.
It is a dynamic version of the random geometric graph
\cite{penrose2003random}. We impose the following scaling on $r_N$:
\begin{assumption}[Sparse thermodynamic regime]\label{ass:scaling}
The connection radius $r=r_N$ satisfies
$Nr_N^d\to\lambda\in(0,\infty)$ as $N\to\infty$.
\end{assumption}
For independent uniform initial positions, this gives a constant asymptotic
expected degree.
Denote the connected components of $G_N(t,r_N)$ by
$(\CC_j(t))_{j\ge1}$, ordered by decreasing cardinality,
with ties broken by the smallest particle index.

\end{revision}

\subsubsection*{\reviewblue{Static percolation.}}
\begin{revision}
For $\lambda>0$, let $\mathcal P_\lambda$ be a homogeneous Poisson
point process on $\mathbb R^d$ with intensity $\lambda$ relative to
Lebesgue measure. Thus $|\mathcal P_\lambda\cap A|$ is Poisson with mean
$\lambda|A|$ for each bounded Borel set $A$, and $|\mathcal P_\lambda\cap A|$ and $|\mathcal P_\lambda\cap B|$ are
independent for disjoint bounded Borel sets $A,B$. Let $G_\infty(\lambda)$ be the graph with vertex set
$\mathcal P_\lambda$, joining distinct particles whose Euclidean distance
is at most one. Add a particle at the origin and connect it to every
particle within distance one. Denote the augmented graph by
$G_\infty^0(\lambda)$. Write $\CC(0;\lambda)$ for the component containing
the added particle. Following \cite[Chapter~2]{meester-roy1996}, define the percolation probability and critical intensity by
\begin{equation}\label{eq:manifold-order-parameter}
 \pDim(\lambda)=\PP\bigl(|\CC(0;\lambda)|=\infty\bigr),
 \qquad
 \lambdaCrit=\inf\{\lambda>0:\pDim(\lambda)>0\}.
\end{equation}
To see the intensity arising on the manifold, fix a bounded Borel set
$A\subset\mathbb R^d$ in normal coordinates at $x$. The expected number
of particles in its image at scale $r_N$ is
\[
 N\mu(\exp_x(r_NA))=Nr_N^d\int_A(1+O(r_N^2|u|^2))\,\dif u
 \longrightarrow\lambda|A|.
\]
Here the volume measure is already a probability measure because
$\operatorname{vol}_g(\mathcal M)=1$. Thus rescaling distances by
$r_N^{-1}$ gives local limiting intensity $\lambda$.
Thus $\lambdaCrit$ is the same threshold as for an infinite component
in $\mathbb R^d$ and depends only on $d$.
Extending the arguments of \cite{dubin2026geometry,penrose-pisztora1996},
we prove in Corollary~\ref{lem:static-global-giant} that, for uniformly
initialized particles and $\lambda\ne\lambdaCrit$, as $N\to\infty$,
\begin{equation}\label{eq:static-manifold-giant}
 \frac{|\CC_1(0)|}{N}
 \pto \pDim(\lambda)
 \begin{cases}
     >0, & \text{if } \lambda>\lambdaCrit,\\
     =0, & \text{if } \lambda<\lambdaCrit,
 \end{cases}
 \qquad
 |\CC_2(0)|=O((\log N)^d)\quad\text{with high probability.}
\end{equation}
A stronger, time-uniform version for the general interacting
model is established in Theorem~\ref{thm:drift-giant}.
\end{revision}

\subsubsection*{Broadcast.}
\phantomsection\label{sec:message-definition}
\reviewblue{Particle $0$ is the source particle, initially containing some information.
For information propagation, particle $0$ is joined to particles within
 distance $r_N$. Component sizes refer to $G_N$, which excludes particle $0$.
This information propagates instantaneously along edges and hence within connected components.
Once a particle receives the information, it retains it forever.} More precisely,
a particle \(j\in[N]\) is
\emph{informed by time}~\(t\) if there exist
an integer \(m\ge1\), and particles
\(v_0=0,v_1,\ldots,v_{m-1},v_m=j\),
and times \(0\le t_1\le\cdots\le t_m\le t\) such that
\[
 d(X_{v_{k-1}}(t_k),X_{v_k}(t_k))\le r_N,
 \qquad\text{for all } k=1,\ldots,m.
\]
Let \(\mathcal I(t)\subseteq[N]\) be the set of particles
informed by time \(t\). Define
\begin{equation}\label{eq:message-def}
 T_{\rm br}(\eta)
 :=\inf\{t\ge0:|\mathcal I(t)|\ge(1-\eta)N\},
 \quad 0\le\eta<1,\qquad T_{\rm br}:=T_{\rm br}(0),
\end{equation}
with \(\inf\varnothing=+\infty\).
Small \(\eta\) corresponds to \reviewblue{\emph{almost-full broadcast}}, while \(\eta=0\) gives \reviewblue{\emph{full broadcast}}.

\section{Main results}\label{sec:results}\label{sec:results-change}
\begin{revision}

The dimension $d\ge2$
is fixed and $N$ is sufficiently large. Constants may depend on
$(\mathcal M,g),d,\lambda,B,K$ and fixed theorem parameters, but not on $N$.
Define
\begin{equation}\label{eq:detection-definition}
\begin{aligned}
 T_{\rm det}&:=\inf\{t\ge0:\min_{j\in[N]}d(X_0(t),X_j(t))\le r_N\},\\
 T_{\rm perc}&:=\inf\{t\ge0:\min_{j\in\CC_1(t)}d(X_0(t),X_j(t))\le r_N\}.
\end{aligned}
\end{equation}
These are particle $0$'s first contact times with another particle and with
$\CC_1(t)$, respectively.

Throughout this section, Assumptions~\ref{def:source-independence}
and~\ref{ass:scaling} hold unless stated otherwise.

\subsection{Detection time}
Detection is the first step in information propagation. Particle $0$ must contact another particle before its information can spread. The following result bounds the tail and expectation of the detection time.
\begin{theorem}[Detection time]\label{thm:detection}
There exist constants $c,C>0$ for every $A>0$ such that, for
$r_N^2\le t\le1$ and $z=t/r_N^2$,
\begin{equation}\label{eq:main-detection}
 \PP(T_{\rm det}>zr_N^2)\le e^{-c\Phi_d(z)}+CN^{-A},\qquad
 \Phi_d(z)=\begin{cases}
 z/(1+\log z),&d=2,\\
 z,&d\ge3.
 \end{cases}
\end{equation}
Moreover, $\EE T_{\rm det}=\Theta(r_N^2)$.
If $X_i\in\mathcal S_0$, $i\in[N]$, the error term $CN^{-A}$ can be omitted.
The upper tail bound then also holds uniformly over deterministic continuous
paths $X_0$.
\end{theorem}
This is a non-asymptotic counterpart, for the present finite particle
system on a manifold, of the detection-tail bounds for Brownian particles
in $\mathbb R^d$ obtained by Peres et al.~\cite{peres2013}.
For $r_N^2\le t\le t_0$, where $t_0>0$ is a fixed sufficiently
small constant depending on the manifold, Brownian motion started at
$x$ lies in $B_{r_N}(x)$ at time $t$ with probability of order
$r_N^d t^{-d/2}$. Integrating this probability over time gives a
logarithmic factor when $d=2$, but no such factor when $d\ge3$.
This accounts for the two forms of $\Phi_d$.
The Brownian detection bounds are proved in
Theorem~\ref{thm:detection-proof}, and Section~\ref{sec:transfer-detection}
extends them to bounded interacting drifts.

\subsection{Dynamic giant component}
As particles move, nodes in the giant component change. The following result shows that its size nevertheless remains concentrated throughout a time interval.
\begin{theorem}[Dynamic component bounds]\label{thm:drift-giant}
Suppose $\lambda\ne\lambdaCrit$. For every $b,\varepsilon,\gamma>0$,
there are $c_0,C>0$ such that, with probability at least $1-N^{-b}$,
\begin{equation}\label{eq:main-drift-geometry}
 \sup_{0\le t\le T_N}\left|\frac{|\CC_1(t)|}{N}-\pDim(\lambda)\right|
 \le\varepsilon,\qquad
 \sup_{0\le t\le T_N}|\CC_2(t)|\le C(\log N)^d,
\end{equation}
where
\[
T_N=
\begin{cases}
N^\gamma, & \text{if } X_i\in\mathcal S_0 \text{ for all } i\in[N],\\
c_0r_N, & \text{if } X_i\in\mathcal S_B \text{ for all } i\in[N],\ B>0.
\end{cases}
\]
If $\lambda<\lambdaCrit$, then $\sup_{0\le t\le T_N}|\CC_1(t)|\le C\log N$
with probability at least $1-N^{-b}$.
\end{theorem}
Uniform concentration of the giant's size over polynomially long
intervals for Brownian particles is a principal contribution of this work.
To our knowledge, such continuous-time concentration estimates are new.
Van den Berg, Meester and White~\cite{vandenberg1997} proved that the
supercritical Brownian model in $\mathbb R^d$ percolates at every time.
Our result gives a finite-volume counterpart with quantitative control
of the giant's size on a smooth compact connected Riemannian manifold
without boundary. It builds on the static manifold estimates of
Dubin, Gorski and Michelen~\cite{dubin2026geometry}.

In the proof of Corollary~1.7 of \cite{peres2013}, static estimates and
a union bound give a unique giant at discrete times.
At discrete timestamps, we obtain concentration bounds for the giant's
size using a connection radius slightly smaller than $r$.
We choose these timestamps close enough that edges present at the smaller
radius persist at radius $r$ until the next timestamp, giving a uniform
lower bound up to time $T_N$.
The same argument with $r$ increased gives a uniform upper bound, so
together these estimates control the giant's size throughout the interval.
Proposition~\ref{prop:dynamic-giant} proves the
Brownian result. Section~\ref{sec:kd-transfer} transfers it to bounded
interacting drifts on the interval $[0,c_0r_N]$.

\subsection{Percolation time}
Contact with the giant allows particle $0$ to inform a positive fraction of the population immediately. The next result bounds the time required for this contact in the supercritical regime.
\begin{theorem}[Percolation time]\label{thm:drift-tails}
Suppose $\lambda>\lambdaCrit$. There exist constants $c_0,c,C>0$
for every $A>0$ such that, for $r_N^2\le t\le\min\{T_N,1\}$,
\begin{equation}\label{eq:drift-three-tails}
 \PP(T_{\rm perc}>t)\le Ce^{-c\Psi_d(t/r_N^2)}+CN^{-A},\qquad
 \Psi_d(z)=\begin{cases}(z/\log(2+z))^{1/3},&d=2,\\z^{1/3},&d\ge3.
 \end{cases}
\end{equation}
Here $T_N$ is as in Theorem~\ref{thm:drift-giant}, after decreasing
$c_0$ if necessary. The upper tail bound also holds uniformly over
deterministic continuous paths $X_0$. If $X_i\in\mathcal S_0$, $i\in[N]$,
then $\EE T_{\rm perc}=\Theta(r_N^2)$ for $X_0\in\mathcal I_K$.
If $X_0\in\mathcal S_B$,
for every $b>0$ there is $C_b>0$ such that
\[
 \PP\bigl(T_{\rm perc}>C_br_N^2(\log\log N)^3\bigr)
 \le C_b(\log N)^{-b}.
\]
\end{theorem}
The key geometric input is that the giant is spread throughout the
manifold. For every fixed $b>0$ and sufficiently large $K$,
Proposition~\ref{prop:dynamic-giant}(iii) and its extension in
Section~\ref{sec:kd-transfer} show that, with probability at least
$1-N^{-b}$, every geodesic ball of radius $Kr_N\log N$ contains a
particle of the giant simultaneously for all $t\le T_N$.
This sharpens the fixed-time distance bound $r_N(\log N)^2$ in
\cite[Lemma~18]{dubin2026geometry} and makes it uniform over time.

Even for a fixed source, the giant need not travel a macroscopic distance
to reach it. Having a positive fraction of all particles does not by
itself explain rapid contact, but spatial coverage places giant particles
near the source. Still, diffusion across distance $r_N\log N$ takes
time of order $r_N^2(\log N)^2$, which is too slow for our sharper estimate.
We therefore seek contact with the largest component in a smaller box
around the source. Enlarging this box improves the probability that its
largest component belongs to the global giant, at the cost of a longer
trial. Independent trials would give a geometric bound on repeated
failure. For a prescribed source path, we discard trajectories already observed
in earlier trials and thin the remaining particles. This gives independent
Poisson configurations of slightly smaller intensity at the trial times.
For a Brownian source, we instead condition on the other particles and
use the source's transition density to obtain a positive contact
probability after each previous failure. The broadcast proof below uses
a further construction: a fresh Poisson coupling conditional on the
configuration at the beginning of each trial.

Theorem~\ref{thm:percolation-time} proves the Brownian tail and expectation
bounds. Lemma~\ref{lem:brownian-sharp-tail} bounds the probability that a Brownian source has not contacted the
giant by time $C_br_N^2(\log\log N)^3$, and Section~\ref{app:general-tails} transfers
these bounds to bounded interacting drifts.

\subsection{Broadcast time}
Once the giant receives information, subsequent contacts carry it to the remaining particles. We first give bounds for informing every particle, retaining the subcritical regime for comparison.
\begin{corollary}[Full broadcast]\label{sub:thm:sde}\label{thm:drift-complete}
\label{sc:theorem}\label{thm:message-mean}
\begin{enumerate}
\item[\textup{(i)}] \textbf{Supercritical regime.}
If $\lambda>\lambdaCrit$, then for every $b>0$ there are $c,C>0$ such that,
with probability at least $1-(\log N)^{-b}$,
\begin{equation}\label{eq:main-drift-complete}
 cr_N^2\log N\le T_{\rm br}\le Cr_N^2\log N(\log\log N)^2.
\end{equation}
Moreover,
\[
 cr_N^2\log N\le\EE T_{\rm br}\le Cr_N^2\log N(\log\log N)^2.
\]
\item[\textup{(ii)}] \textbf{Subcritical regime.}
If $\lambda<\lambdaCrit$, put $a_2(r)=\log(1/r)$ and
$a_d(r)=r^{2-d}$ for $d\ge3$. For every $b>0$, there are $C_b,C>0$ such that
\begin{equation}\label{sub:eq:sde-upper}
 \PP(T_{\rm br}>C_ba_d(r_N)\log N)\le N^{-b},\qquad
 \EE T_{\rm br}\le Ca_d(r_N)\log N.
\end{equation}
If $X_0\in\mathcal S_B$, there is $c>0$ such that, for every fixed
$A>0$,
\begin{equation}\label{sub:eq:sde-lower}
 \PP(T_{\rm br}<cr_N)\le N^{-A},\qquad
 \EE T_{\rm br}\ge cr_N(1-o(1)).
\end{equation}
\end{enumerate}
\end{corollary}
The supercritical bounds differ by a factor of $(\log\log N)^2$.
Under the stated source assumptions, the subcritical lower bound establishes a polynomial separation between the two regimes.
See Section~\ref{sec:transfer-broadcast} and Proposition~\ref{sub:prop:lower}.

Reaching every particle can take substantially longer than reaching most of the population, because a few isolated particles may delay completion. We therefore also consider informing a fraction $1-(\log N)^{-\alpha}$, which approaches one as $N\to\infty$.
To our knowledge, the following bounds for this vanishing uninformed
fraction have no prior counterpart in this setting.
\begin{corollary}[Almost-full broadcast]\label{cor:almost-full-broadcast}
Suppose $\lambda>\lambdaCrit$. For every $\alpha,b>0$, write
$\eta_N=(\log N)^{-\alpha}$, $L_N=\log\log N$, and
$q_2(N)=\log(2+L_N)$, $q_d(N)=1$ for $d\ge3$.
There is $C>0$ such that
\begin{equation}\label{eq:main-almost-full}
 \PP\bigl(T_{\rm br}(\eta_N)>Cr_N^2L_N^3q_d(N)\bigr)
 \le(\log N)^{-b},\qquad
 \EE T_{\rm br}(\eta_N)\le Cr_N^2L_N^3.
\end{equation}
If $X_0\in\mathcal S_B$, the factor $q_d(N)$ can be omitted.
\end{corollary}
Thus almost-full broadcast occurs on a shorter time scale than full broadcast, even though the fraction of uninformed particles tends to zero.
Section~\ref{sec:transfer-broadcast} proves these almost-full broadcast
bounds by transferring the Brownian estimates to the interacting system.
\end{revision}

\section{The Brownian system}\label{sec:brownian}\label{sec:roadmap}
Throughout this section, \cref{ass:scaling} holds, $d\ge2$ is fixed,
and $r=r_N$. We take $B=0$ for particles $i\in[N]$ and impose
Assumption~\ref{ass:brownian} throughout this section.
\setcounter{assumption}{2}
\begin{assumption}[Independent Brownian particles]\label{ass:brownian}
The particles $X_1,\ldots,X_N$ are independent standard Brownian motions
on $\mathcal M$, with generator $\tfrac12\Delta_g$, and
$(X_1(0),\ldots,X_N(0))\sim\mu^{\otimes N}$.
\end{assumption}
Lemma~\ref{lem:brownian-sharp-tail} and
Corollary~\ref{cor:brownian-almost} additionally assume $X_0\in\mathcal S_0$.
The broadcast bound for $X_0\in\mathcal I_K$ is stated in
Corollary~\ref{thm:drift-complete}(i).
Under Assumption~\ref{ass:brownian}, $\mu^{\otimes N}$ is the stationary
distribution. Hence $(X_1(t),\ldots,X_N(t))\sim\mu^{\otimes N}$ for
every fixed $t\ge0$ \cite[Chapter~4]{hsu2002}.
\reviewblue{Write $v_r=\kappa_dr^d$ and $L=L_N=\log\log N$.} Also set
\[
 J_d(z)=\begin{cases}1+\log z,&d=2,\\1,&d\ge3,\end{cases}
 \qquad d(z,S;t)=\min_{j\in S}d(z,X_j(t)),\qquad
 \diam_t(S)=\max_{j,k\in S}d(X_j(t),X_k(t)),
\]
with distance to the empty set equal to \(+\infty\). \reviewblue{For a component $\CC(t)$, write $d(z,\CC(t))=d(z,\CC(t);t)$.}
The detection and percolation times are defined in \eqref{eq:detection-definition}.

\begin{revision}
We record the analytic estimates used below, with constants depending
on the fixed manifold $(\mathcal M,g)$, which satisfies the assumptions
in Section~\ref{sec:model}.
\begin{revision}
For $p\in\mathcal M$, the exponential map $\exp_p:T_p\mathcal M\to\mathcal M$
is defined by $\exp_p(v)=\gamma_v(1)$, where $\gamma_v$ is the geodesic
with $\gamma_v(0)=p$ and $\dot\gamma_v(0)=v$.
\begin{lemma}[Uniform normal-coordinate estimates]\label{lem:uniform-coordinates}
There exist $\rho>0$ and $K\ge1$ such that, for every $p\in\mathcal M$
and every orthonormal identification $T_p\mathcal M\simeq\mathbb R^d$,
\[
 K^{-1}|u-v|\le d(\exp_pu,\exp_pv)\le K|u-v|,
 \qquad u,v\in B_{\mathbb R^d}(0,\rho).
\]
For every Borel set $E\subset B_{\mathbb R^d}(0,\rho)$,
\[
 K^{-1}|E|\le\mu(\exp_pE)\le K|E|.
\]
\end{lemma}
\begin{proof}
By compactness, there is $r_0>0$, independent of $p$, such that every
$q\in B(p,r_0)$ has a unique representation $q=\exp_p(v)$ with
$v\in B_{T_p\mathcal M}(0,r_0)$. Choose $\rho>0$ with $4\rho<r_0$.
After an orthonormal identification of $T_p\mathcal M$ with $\mathbb R^d$,
write $g_p(w)$ for the metric matrix in these coordinates.
Smoothness and compactness give constants $m,M>0$, independent of $p$,
such that
\[
 m|\xi|^2\le \xi^{\mathsf T}g_p(w)\xi\le M|\xi|^2,
 \qquad |w|\le4\rho,\quad \xi\in\mathbb R^d.
\]
Thus the length of a curve in this chart is between $\sqrt m$ and
$\sqrt M$ times the Euclidean length of its coordinate representation.

For $u,v\in B(0,\rho)$, the straight segment joining them stays in
$B(0,\rho)$. Its image under $\exp_p$ joins $\exp_pu$ to $\exp_pv$,
so $d(\exp_pu,\exp_pv)\le\sqrt M|u-v|$.
For the reverse inequality, take a minimizing geodesic between these
two points. Its length is at most $|u|+|v|<2\rho$, using the path
through $p$. Every point on this geodesic is therefore within $3\rho$
of $p$, so the whole geodesic lies in the coordinate chart.
Its coordinate representation joins $u$ to $v$ and has Euclidean
length at least $|u-v|$. The lower metric bound now gives
$d(\exp_pu,\exp_pv)\ge\sqrt m|u-v|$.

The volume measure in the same coordinates is
$\sqrt{\det g_p(w)}\,\dif w$. The metric bounds imply
$m^{d/2}\le\sqrt{\det g_p(w)}\le M^{d/2}$, and hence
\[
 m^{d/2}|E|\le\int_E\sqrt{\det g_p(w)}\,\dif w
 =\mu(\exp_pE)\le M^{d/2}|E|.
\]
Choosing $K$ large enough gives both assertions.
\end{proof}
\end{revision}

\begin{lemma}[Heat kernel]\label{lem:main-heat}
Let $h_t(x,y)$ be the transition density of Brownian motion on
$\mathcal M$ relative to $\mu$. There are constants $c,C>0$ such that
\[
 c t^{-d/2}e^{-C d(x,y)^2/t}\le h_t(x,y)
 \le C t^{-d/2}e^{-c d(x,y)^2/t},
 \qquad x,y\in\mathcal M,\quad 0<t\le1,
\]
where $\nabla_x$ below denotes the Riemannian gradient with respect
to $x$, and its norm is taken with respect to $g$.
\reviewblue{Moreover,
\[
 |\nabla_xh_t(x,y)|\le Ct^{-(d+1)/2}
 e^{-d(x,y)^2/(Ct)},\qquad 0<t\le1.
\]}
In particular, $\inf_{x,y\in\mathcal M}h_1(x,y)>0$.
\end{lemma}
\begin{proof}
We first compare the volumes of small balls with Euclidean volumes.
Write $V(x,a)=\mu(B_a(x))$. Lemma~\ref{lem:uniform-coordinates} gives
$c a^d\le V(x,a)\le C a^d$ for all sufficiently small $a$, uniformly
in $x$. For the remaining radii up to $2$, the same bounds follow by
monotonicity, after adjusting the constants. In particular,
$V(x,2a)\le C V(x,a)$ for $0<a\le1$. This is the volume-doubling
condition. Compactness also bounds Ricci curvature from below, which
gives a uniform Poincar\'e inequality on balls at these scales
\cite[Chapters~3 and~5]{saloff-coste2001}.

These two properties allow us to apply the Gaussian heat-kernel
bounds in \cite[Chapter~5]{saloff-coste2001}. If $p_s$ is the kernel
for generator $\Delta_g$, then, for $0<s\le1/2$,
\[
 \frac{c e^{-C d(x,y)^2/s}}{\sqrt{V(x,\sqrt s)V(y,\sqrt s)}}
 \le p_s(x,y)\le
 \frac{C e^{-c d(x,y)^2/s}}{\sqrt{V(x,\sqrt s)V(y,\sqrt s)}}.
\]
Each volume in the denominator is comparable to $s^{d/2}$.
Brownian motion here has generator $\tfrac12\Delta_g$, so
$h_t(x,y)=p_{t/2}(x,y)$. Substitution proves the two stated bounds.

To bound the gradient, fix $y$ and $t\le1$ and apply Hamilton's
estimate \cite[Section~1, equation~(1)]{kotschwar2007} to
$u(s,x)=h_{t/2+s}(x,y)$ for $0\le s\le t/2$, with time rescaled
for generator $\tfrac12\Delta_g$. The upper bound just proved gives
$u(s,x)\le A_t:=C t^{-d/2}$. At $s=t/2$, Hamilton's estimate and
the lower bound on $h_t$ give
\[
 |\nabla_x\log h_t(x,y)|^2
 \le\frac Ct\log\frac{A_t}{h_t(x,y)}
 \le\frac Ct\left(1+\frac{d(x,y)^2}{t}\right).
\]
Multiplying the square root of this inequality by the Gaussian upper
bound on $h_t$ yields
\[
 |\nabla_x h_t(x,y)|
 \le Ct^{-(d+1)/2}
 \left(1+\frac{d(x,y)}{\sqrt t}\right)e^{-c d(x,y)^2/t}
 \le C't^{-(d+1)/2}e^{-c'd(x,y)^2/t}.
\]
The last step uses $(1+a)e^{-ca^2}\le C'e^{-c'a^2}$ for $a\ge0$.
Finally, the lower bound at $t=1$ gives
$h_1(x,y)\ge c e^{-C\operatorname{diam}(\mathcal M)^2}>0$
uniformly in $x,y$.
\end{proof}

\begin{lemma}[Maximal displacement]\label{lem:main-displacement}
Fix the smooth isometric embedding $\mathcal M\subset\mathbb R^D$
used in the model. Let $X\in\mathcal I_K$, so that its ambient
It\^o coefficients satisfy $|b_t|+\|\sigma_t\|_{\rm HS}\le K$.
There are constants $c,C>0$, depending only on the fixed embedding
and $K$, such that, for every almost surely finite stopping time $v$,
$0<t\le1$, and $0<R\le\operatorname{diam}(\mathcal M)$,
\[
 \PP\!\left(\sup_{0\le s\le t}d(X(v+s),X(v))\ge R
       \,\middle|\,\mathcal F_v\right)
 \le C e^{-cR^2/t}\quad\text{almost surely}.
\]
The drift and diffusion coefficients may depend on the entire past.
No lower bound on the diffusion coefficient is required.
\end{lemma}
\begin{proof}
We first relate geodesic distance to the Euclidean distance in the
fixed embedding. There exist $\delta,a_0>0$ such that
$|x-y|\ge a_0d(x,y)$ whenever $d(x,y)<\delta$. Indeed, the embedding
has an isometric derivative, so its first-order expansion gives this
comparison for nearby points, uniformly by compactness.
For pairs with $d(x,y)\ge\delta$, the function $|x-y|/d(x,y)$ is
continuous on a compact set. It is strictly positive because the
embedding maps distinct points to distinct points. Its minimum there
is therefore positive. Combining the two cases gives $a>0$ such that
\[
 |x-y|\ge a\,d(x,y),\qquad x,y\in\mathcal M.
\]

Next, separate the displacement after $v$ into its drift and martingale
parts:
\[
 X(v+s)-X(v)=\int_v^{v+s}b_u\,\dif u+M_s,
 \qquad M_s=\int_v^{v+s}\sigma_u\,\dif W_u.
\]
For $s\le t$, the drift integral has norm at most $Kt$.
Each of the $D$ coordinates of $M_s$ has quadratic variation at most
$K^2t$. Set $K_*:=\max\{K,1\}$. The conditional exponential
martingale inequality \cite[Chapter~IV]{revuz1999continuous} bounds
the probability that any one coordinate exceeds $u/\sqrt D$ in
absolute value. Taking a union bound over coordinates gives
\[
 \PP\!\left(\sup_{0\le s\le t}|M_s|\ge u
       \,\middle|\,\mathcal F_v\right)
 \le2D\exp\left(-\frac{u^2}{2DK_*^2t}\right).
\]

Suppose first that $aR\ge2Kt$. A geodesic displacement of at least
$R$ requires a Euclidean displacement of at least $aR$.
The drift accounts for at most half of this, so necessarily
$\sup_{s\le t}|M_s|\ge aR/2$. Substituting $u=aR/2$ in the last
display proves the desired bound in this case.
If $aR<2Kt$, then $R^2/t\le4K^2t/a^2\le4K^2/a^2$.
Choose the prefactor $C$ so that $Ce^{-cR^2/t}\ge1$ throughout this
remaining range. The bound then follows from the elementary upper
bound of one on a probability. All estimates hold conditional on
$\mathcal F_v$, so the argument applies at the stopping time $v$
without requiring a Markov property.
\end{proof}
\begin{lemma}[Product mixing]\label{lem:main-mixing}
Let $\lambda_1>0$ be the first nonzero eigenvalue of $-\Delta_g$. For $m$ independent Brownian motions, let $P_t^{(m)}$ denote their transition law. For $t\ge1$,
\(\sup_{z\in(\Man)^m}\|P_t^{(m)}(z,\cdot)-\mu^{\otimes m}\|_{\TV} \le\frac12\left\{\exp(C_{\mathcal M}m e^{-\lambda_1t})-1\right\}^{1/2}.\)
\end{lemma}
\begin{proof}[Proof of Lemma~\ref{lem:main-mixing}]
Let $(\varphi_k)_{k\ge0}$ be an orthonormal eigenbasis of
$-\Delta_g$ in $L^2(\mu)$, with eigenvalues
$0=\lambda_0<\lambda_1\le\lambda_2\le\cdots$ and $\varphi_0=1$.
The generator of our Brownian motion is $\Delta_g/2$. Symmetry and
the semigroup identity therefore give
\[
 \int h_t(x,y)^2\,\dif\mu(y)=h_{2t}(x,x)
 =1+\sum_{k\ge1}e^{-\lambda_kt}\varphi_k(x)^2.
\]
For $t\ge1$, each nonconstant term is bounded by
$e^{-\lambda_1(t-1)}e^{-\lambda_k}\varphi_k(x)^2$.
The heat kernel at time $2$ is bounded uniformly on the compact manifold,
so summing yields $h_{2t}(x,x)-1\le C_{\mathcal M}e^{-\lambda_1t}$.

Independence makes the product transition density
$f_{t,z}(y)=\prod_{i=1}^m h_t(z_i,y_i)$. Since it integrates to one,
Fubini's theorem gives
\[
 \begin{aligned}
 \int(f_{t,z}-1)^2\,\dif\mu^{\otimes m}
 &=\prod_{i=1}^m\int h_t(z_i,y_i)^2\,\dif\mu(y_i)-1\\
 &\le(1+C_{\mathcal M}e^{-\lambda_1t})^m-1
 \le e^{C_{\mathcal M}m e^{-\lambda_1t}}-1.
 \end{aligned}
\]
Finally, Cauchy--Schwarz with respect to the probability measure
$\mu^{\otimes m}$ gives
\[
 \|P_t^{(m)}(z,\cdot)-\mu^{\otimes m}\|_{\TV}
 =\tfrac12\int|f_{t,z}-1|\,\dif\mu^{\otimes m}
 \le\tfrac12\left(\int(f_{t,z}-1)^2\,\dif\mu^{\otimes m}\right)^{1/2}.
\]
This proves the stated bound uniformly in the starting configuration.
\end{proof}

In particular, take $m\le N+1$ and $t=C_q\log N$.
Then $m e^{-\lambda_1t}\le2N^{1-\lambda_1C_q}$.
Choose $\lambda_1C_q>2q+1$. Using $e^u-1\le2u$ for small $u$,
the preceding bound is at most $N^{-q}$ for all sufficiently large $N$.
Thus mixing to error $N^{-q}$ takes $O(\log N)$ time. 

\end{revision}
\begin{revision}
\subsection{Detection time}\label{sec:detection}
We first prove the detection bounds for independent Brownian particles.
\begin{theorem}[Detection time]\label{thm:detection-proof}
Under \cref{ass:brownian}, for every $X_0\in\mathcal I_K$,
$\EE T_{\rm det}=\Theta(r^2)$. For $r^2\le t\le1$,
\[
 \PP(T_{\rm det}>t)\le
 \begin{cases}
 \exp\{-c(t/r^2)/(1+\log(t/r^2))\},&d=2,\\
 \exp\{-ct/r^2\},&d\ge3.
 \end{cases}
\]
The upper bound holds uniformly over deterministic continuous target
paths.
\end{theorem}

We show that motion over distances of order \(r\) suffices for the target \(X_0\) to form an edge with some particle. The expected number of particles within distance \(r\) of \(X_0\) is uniformly asymptotic to \(Nv_r=\Theta(1)\). We observe potential edges at timestamps spaced \(r^2\) apart. These events are independent for different particles, but can be strongly dependent across time for one particle. A second-moment estimate controls this temporal dependence.

For the lower bound, we keep $X_0$ isolated up to time $kr^2$, for some fixed $k>0$. We require that initially every other particle is sufficiently far from $X_0(0)$, that none approaches this initial position during the interval, and that $X_0$ stays close to it. These three conditions together ensure isolation. To prove the lower bound, we show that their joint probability stays bounded away from zero as $N$ grows.

\noindent\emph{Upper bound on the tail probability.}
Let us first consider a deterministic target path \(X_0(\cdot)\).
We estimate the probability that a single particle comes within
distance \(r\) of the target by time \(t\), and then use independence
across particles.

Let us consider contact events at times separated by \(r^2\).
For \(r^2\le t\le1\), put \(m=\lfloor t/r^2\rfloor\), and define
\[
 A_i(s)=\{d(X_i(s),X_0(s))<r\},\qquad
 I_{i,j}=\mathbf 1_{A_i(t_j)},\qquad
 t_j=jr^2,\qquad Z_i=\sum_{j=1}^{m}I_{i,j}.
\]
Thus \(Z_i\) counts the observation times at which particle \(i\)
is within distance \(r\) of the target. In particular, \(Z_i>0\)
implies detection by time \(t\).
Under \cref{ass:brownian}, each particle is uniformly distributed on \(\Man\)
at every \(t_j\). Thus, \(\EE I_{i,j}=\mu(B_r(X_0(t_j)))\asymp v_r\) and \(\EE Z_i\asymp mv_r\).
Note that contact events for different particles are independent,
but the contact events for a single particle across timestamps
can be strongly dependent. We therefore need to control these
dependencies, namely the joint probabilities
\(\PP(I_{i,k}=1,\ I_{i,j}=1)\), \(k<j\), using a second-moment
argument.

For \(j>k\), \cref{lem:main-heat} gives
\[
 \PP\bigl(I_{i,j}=1\mid X_i(t_k)\bigr)
 \le C v_r\bigl((j-k)r^2\bigr)^{-d/2}
 \reviewblue{=C(v_r r^{-d})(j-k)^{-d/2}}
 \le C(j-k)^{-d/2}.
\]
\reviewblue{Here $v_r\asymp r^d$, so $v_r r^{-d}$ is bounded.} Consequently, \(\EE(I_{i,k}I_{i,j})\le Cv_r(j-k)^{-d/2}\), and hence
\[
 \EE Z_i^2=\sum_j\EE I_{i,j}+2\sum_{k<j}\EE(I_{i,k}I_{i,j})
 \le Cmv_r\Bigl(1+\sum_{h<m}h^{-d/2}\Bigr)\le Cmv_rJ_d(m).
\]
By the Cauchy--Schwarz inequality,
\[
 \PP(Z_i>0)
 \ge \frac{(\EE Z_i)^2}{\EE Z_i^2}
 \ge \frac{cmv_r}{J_d(m)}.
\]
Since the particles are independent, and \(Nv_r\asymp1\),
\[
 \PP(T_{\rm det}>t)\le\prod_{i=1}^{N}\PP(Z_i=0)
 \le e^{-cNmv_r/J_d(m)}
 \le\exp\Bigl\{-c_{d,\lambda}\frac{t/r^2}{J_d(t/r^2)}\Bigr\}.
\]
This proves \eqref{eq:main-detection} for \(r^2\le t\le1\).

\noindent\emph{Upper bound on the expectation.}
To bound the expectation, we also need to control detection after
time \(1\). By Lemma~\ref{lem:main-heat}, for \(t>1\),
\[
 \PP\bigl(A_i(t)^c\mid X_i(t-1)\bigr)\le1-\kappa v_r
\]
for some \(\kappa>0\).
Conditional on the particle positions at an integer time, their
increments over the next unit interval are independent. The probability
that all $N$ particles miss the prescribed target at the next integer
time is therefore at most $q_N=(1-\kappa v_r)^N$. This remains true
after conditioning on all earlier failures. Iterating the conditional
bound at times $2,3,\ldots,\lfloor t\rfloor$ gives
\[
 \PP(T_{\rm det}>t)
 \le \PP(T_{\rm det}>1)
      (1-\kappa v_r)^{N(\lfloor t\rfloor-1)},
 \qquad t\ge1.
\]
Use $\EE T_{\rm det}=\int_0^\infty\PP(T_{\rm det}>t)\,\dif t$.
The interval $[0,r^2]$ contributes at most $r^2$. On $[r^2,1]$,
substitute $t=r^2z$ into the tail estimate. Beyond time $1$, sum the
unit intervals using $\sum_{k\ge0}q_N^k=(1-q_N)^{-1}$. This gives
\[
 \begin{aligned}
 \EE T_{\rm det}
 &\le r^2+r^2\int_1^{r^{-2}}
       \exp\left\{-\frac{cz}{J_d(z)}\right\}\,\dif z
 +\frac{\exp\{-cr^{-2}/J_d(r^{-2})\}}
        {1-(1-\kappa v_r)^N}
 =O(r^2).
 \end{aligned}
\]
Indeed, $Nv_r\to\kappa_d\lambda>0$, so
$q_N\to e^{-\kappa\kappa_d\lambda}<1$ and the denominator is bounded
away from zero. The integral of $e^{-cz/J_d(z)}$ over $[1,\infty)$
is finite. The remaining exponential term is $o(r^2)$.
For $X_0\in\mathcal I_K$, condition on its independent path to obtain
the same bounds and then average over that path.

\noindent\begin{minipage}[t]{.53\linewidth}\vspace{0pt}
\noindent\emph{Lower bound on the expectation.}
Fix a sufficiently small \(k>0\), put \(\tau=kr^2\), and write
\(\rho_i=d(X_i(0),X_0(0))\). Let \(D_1\) require the target to stay within \(r/2\) of \(X_0(0)\) until \(\tau\), and let
\(D_2=\{\rho_i>3r/2\text{ for every }i\}\).
Let \(D_3\) require \(\sup_{s\le\tau}d(X_i(s),X_i(0))<\rho_i-3r/2\) for every \(i\).
On \(D_1\cap D_2\cap D_3\), the target stays within \(r/2\) of \(X_0(0)\), while every particle stays farther than \(3r/2\) from \(X_0(0)\). Hence \(T_{\rm det}>\tau\). By Lemma~\ref{lem:main-displacement},
\(\PP(D_1\mid X_0(0))\ge1-Ce^{-c/(4k)}\ge\tfrac12\).
Each particle starts outside \(B_{3r/2}(X_0(0))\) with probability
\(1-\mu(B_{3r/2}(X_0(0)))\), independently of the others. Thus,
\[
\begin{aligned}
\PP(D_2\mid X_0(0))&=(1-\mu(B_{3r/2}(X_0(0))))^N\\
&\longrightarrow e^{-(\kappa_d\lambda)(3/2)^d}>0.
\end{aligned}
\]
\end{minipage}\hfill
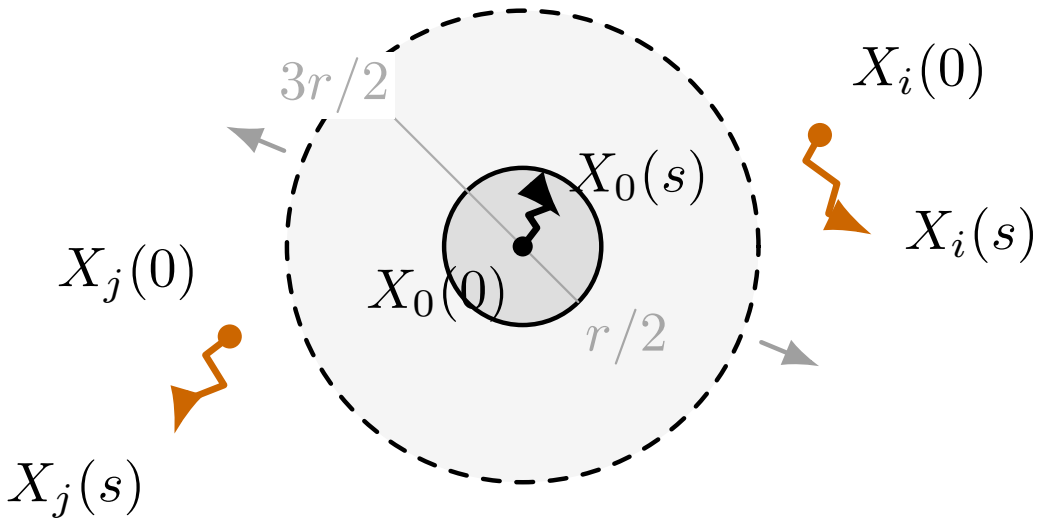
\begin{minipage}[t]{.43\linewidth}\vspace{0pt}

\centering
\resizebox{\linewidth}{!}{%
\begin{tikzpicture}[scale=.9,>=Latex,font=\small,line cap=round,line join=round]
\fill[black!4] (0,0) circle(1.65);
\fill[black!13] (0,0) circle(.55);
\draw[black!60!black,thick] (0,0) circle(.55);
\draw[black!60!black,thick,dashed] (0,0) circle(1.65);
\draw[gray!65] (0,0)--(-1.167,1.167)
 node[pos=.76,above left,fill=white,inner sep=1pt] {$3r/2$};
\draw[gray!70] (0,0)--(.389,-.389)
 node[pos=1,below right,inner sep=1pt] {$r/2$};
\fill[black!75!black] (0,0) circle(2pt);
\node[anchor=north east,inner sep=1pt] at (-.05,-.09) {$X_0(0)$};
\draw[black!75!black,very thick,->] (0,0)--(.10,.13)--(.04,.22)--(.20,.28)--(.27,.20);
\node[anchor=south west,inner sep=1pt] at (.27,.24) {$X_0(s)$};
\fill[orange!80!black] (2.08,.78) circle(2.4pt);
\node[anchor=south west] at (2.15,.88) {$X_i(0)$};
\draw[orange!80!black,very thick,->] (2.08,.78)--(1.98,.60)--(2.20,.44)--(2.14,.23)--(2.45,.08);
\node[anchor=west] at (2.52,.08) {$X_i(s)$};
\fill[orange!80!black] (-2.05,-.63) circle(2.4pt);
\node[anchor=south east] at (-2.12,-.54) {$X_j(0)$};
\draw[orange!80!black,very thick,->] (-2.05,-.63)--(-2.22,-.76)--(-2.09,-.97)--(-2.37,-1.08)--(-2.44,-1.32);
\node[anchor=north east] at (-2.49,-1.34) {$X_j(s)$};
\draw[gray!75,thick,->] (1.67,-.67)--(2.08,-.84);
\draw[gray!75,thick,->] (-1.67,.67)--(-2.08,.84);
\node[align=center] at (0,-2.42) {No other particle enters the dashed ball\\for $0\le s\le\tau$.};
\end{tikzpicture}%
}
\captionof{figure}{Detection lower bound. The source stays within $r/2$ of $X_0(0)$, while other particles remain outside $B_{3r/2}(X_0(0))$. Orange arrows show two particle paths. Gray arrows emphasize exclusion.}
\label{fig:det-lower}
\Description{A source follows a short path inside the inner ball. Two other particles follow paths outside the larger dashed ball and never enter it.}

\end{minipage}
\par\medskip\noindent

\begin{lemma}\label{lem:det-void}
For fixed sufficiently small \(k>0\), uniformly in \(X_0(0)\) and
all sufficiently large \(N\),
\[
 \PP(D_3\mid D_2,X_0(0))\ge c_k>0.
\]
\end{lemma}
\begin{proof}
Conditional on \(D_2,X_0(0)\), the particle positions are independent uniform points outside \(B_{3r/2}(X_0(0))\). By \cref{lem:main-displacement}, the probability that a particle moves farther than its initial distance from the boundary of \(B_{3r/2}(X_0(0))\) is at most
\[
 \frac{C}{1-\mu(B_{3r/2}(x))}
 \int_{\mathcal M\setminus B_{3r/2}(x)}
 e^{-c(d(x,y)-3r/2)^2/(kr^2)}\,\dif\mu(y)
 \le C_{\mathcal M,k}r^d,\qquad x=X_0(0).
\]
\reviewblue{Fix $\rho>0$ smaller than the injectivity radius of $\mathcal M$
and take $r\le\rho/3$.
Split the integral at distance $\rho$. The normal-coordinate volume
element is bounded by $Cs^{d-1}\,\dif s$ after integration over directions,
uniformly in $x$. Substituting $s=r(z+3/2)$, the integral is at most
\[
\begin{aligned}
 &C\int_{3r/2}^{\rho}s^{d-1}e^{-c(s-3r/2)^2/(kr^2)}\,\dif s
       +e^{-c\rho^2/(4kr^2)}\\
 &\quad\le Cr^d\int_0^\infty(z+3/2)^{d-1}e^{-cz^2/k}\,\dif z
       +e^{-c\rho^2/(4kr^2)}\\
 &\quad\le Cr^d(\sqrt{k}+k^{d/2})+e^{-c\rho^2/(4kr^2)}
       \le C_{\mathcal M,k}r^d.
\end{aligned}
\]
Here $(z+3/2)^{d-1}\le C_d(1+z^{d-1})$ and
\[
 \int_0^\infty z^m e^{-cz^2/k}\,\dif z
 =\tfrac12(k/c)^{(m+1)/2}\Gamma((m+1)/2),\qquad m=0,d-1,
\]
while the exponential term is $o(r^d)$ for fixed $k$.
Also, $1-\mu(B_{3r/2}(x))\ge1/2$ for large $N$, so this denominator
is absorbed into $C_{\mathcal M,k}$.
Conditional independence, $\log(1-u)\ge-2u$ for $0\le u\le1/2$,
and $Nr^d\le2\lambda$ now give
\[
 \PP(D_3\mid D_2,X_0(0))
 \ge(1-C_{\mathcal M,k}r^d)^N
 \ge e^{-2C_{\mathcal M,k}Nr^d}
 \ge e^{-4C_{\mathcal M,k}\lambda}=:c_k>0.
\]}

\end{proof}
Conditional on $X_0(0)=x$, the event $D_1$ depends only on the source
motion, while $D_2$ and $D_3$ depend only on the other particles.
Consequently,
\[
 \PP(D_1\cap D_2\cap D_3\mid X_0(0)=x)
 =\PP(D_1\mid x)\PP(D_2\mid x)\PP(D_3\mid D_2,x)\ge c>0.
\]
All three lower bounds are uniform in $x$. Averaging and using
$T_{\rm det}>kr^2$ on this event gives
$\EE T_{\rm det}\ge kr^2\PP(D_1\cap D_2\cap D_3)\ge cr^2$.
This proves \cref{thm:detection-proof}.
Figure~\ref{fig:det-lower} illustrates the lower-bound event.

\end{revision}
\subsection{The giant component \reviewblue{on the manifold}}\label{sec:geometry-main}
\label{def:targets}\label{def:independent-target}\label{thm:classical-densities}
\reviewblue{Recall the Poisson process $\mathcal P_\lambda$, its
unit-connection-radius graph $G_\infty(\lambda)$, and the percolation
probability $\pDim(\lambda)$ and threshold $\lambdaCrit$ defined in
\eqref{eq:manifold-order-parameter}.}
For \(\lambda>\lambdaCrit\), there is almost surely a unique
infinite component \cite[Chapter~2]{meester-roy1996}.
\begin{revision}
We need a finite-system analogue on $\mathcal M$.
The corresponding supercritical estimates on $[0,1]^d$ are
established in \cite{penrose-pisztora1996}, and uniqueness of the
large component in our manifold setting is established in
\cite[Lemmas~13--14]{dubin2026geometry}. We provide a rigorous microscopic geometric framework to extend
these fixed-time estimates to entire time intervals.

Since $\mathcal M$ is smooth, compact and without boundary, its
injectivity radius $R_{\mathcal M}$ is positive. Put $a=Kr\log N$
and take $N$ sufficiently large that $2\sqrt d\,a<R_{\mathcal M}$.
Choose a maximal $a$-separated set $S=\{x_1,\ldots,x_{m_a}\}$:
$d(x_i,x_j)\ge a$ for $i\ne j$, and no further point can be added
while preserving this property. Compactness gives a finite cover by balls of radius $a/3$.
Each such ball can contain at most one point of an $a$-separated set,
so the procedure of adding separated points must stop after finitely
many additions. Write $m_a$ for the resulting number of points.
If some point were outside all $B_a(x_j)$, it could be added to the set.
Maximality therefore implies that these balls cover $\mathcal M$.

Choose an orthonormal frame at each center, identifying its tangent
space with $\mathbb R^d$. The exponential map is a diffeomorphism
on the tangent ball of radius $R_{\mathcal M}$. Define
\begin{equation}\label{eq:coordinate-cube}
 B(x,\ell)=\exp_x\!\left((-\ell/2,\ell/2)^d\right),
 \qquad \sqrt d\,\ell/2<R_{\mathcal M},
\end{equation}
and take the covering family
\begin{equation}\label{eq:coordinate-cover}
 \mathcal B_a^{(N)}=\{B(x_j,4a):j\in[m_a]\}.
\end{equation}

Here $4a$ is the coordinate side length. Each cube contains the open geodesic ball
$B_{2a}^{\circ}(x_j)$ and is contained in $B_{2\sqrt d\,a}(x_j)$, so these
cubes cover $\mathcal M$.

Call two centers neighbors if their distance is less than $3a$.
For neighboring centers, let $z$ be a geodesic midpoint. The triangle
inequality gives
\[
 B_{a/4}(z)\subset B_{2a}^{\circ}(x_i)\cap B_{2a}^{\circ}(x_j)
 \subset B(x_i,4a)\cap B(x_j,4a).
\]
Thus adjacent cubes overlap in a region of volume comparable to $a^d$.
We use a coordinate cube of side $a/(4\sqrt d)$ inside this common
ball to join their local giants. The neighbor graph is connected. Otherwise its centers could be split
into two nonempty groups with every cross-group distance at least $3a$.
The unions of their radius-$a$ balls would be disjoint compact sets
covering $\mathcal M$, contrary to connectedness.

The open radius-$a/2$ balls about the centers are disjoint. Each has
volume at least $ca^d$, so $m_a ca^d\le1$ and $m_a=O(a^{-d})$.
If a covering cube contains $y$, its center lies within $2\sqrt d\,a$
of $y$. The disjoint radius-$a/2$ balls about all such centers lie in
$B_{(2\sqrt d+1)a}(y)$, whose volume is at most $Ca^d$.
There can therefore be at most $C/c$ such centers. This proves bounded
overlap uniformly in $a$ and $y$.
\end{revision}

\reviewblue{At every deterministic time, stationarity and independence imply
that the Brownian particle positions form a uniform binomial point process
of $N$ points on $\Man$ (\cite{penrose2003random}). We transfer estimates from a Poisson point
process of intensity $N\mu$ by the depoissonization procedure in
Lemma~\ref{lem:poisson-binomial-coupling}.}
The following static results also hold for a Poisson point process
of intensity $\alpha N$ relative to $\mu$, for fixed $\alpha>0$, with
$\lambda$ replaced by $\alpha\lambda$ away from criticality.

\par\WFclear
\begin{revision}

\label{sec:box-tessellation}
Write $\CC_i(t,r)$ for the $i$th largest component of $G_N(t,r)$ and,
for a measurable region $R\subseteq\mathcal M$, write $\CC_i(R,t,r)$ for the $i$th largest
component of the graph induced by particles in $R$, with ties resolved
as in Section~\ref{sec:notation}.
\end{revision}

\begin{revision}
We first establish the local structure of the giant component.

\begin{lemma}[Local giant]\label{lem:main-local}
Fix $\lambda>0$, $\lambda\ne\lambdaCrit$, and $\eta>0$. There exist
$L_0,\ell_0,c,C,c_{\rm vol}>0$ such that, for every deterministic
time $t$ and coordinate cube $B=B(x,rL)$ with
$L\ge L_0$ and $rL\le\ell_0$, the following hold simultaneously
with probability at least $1-Ce^{-cL}$, for all sufficiently large $N$:
\begin{enumerate}
\item[(i)] If $\lambda>\lambdaCrit$, then $\CC_1(B,t,r)\subseteq\CC_1(t,r)$.
\item[(ii)] $\displaystyle
 \left|\frac{|\CC_1(B,t,r)|}{N\mu(B)}-\pDim(\lambda)\right|\le\eta,
 \qquad |\CC_2(B,t,r)|\le\eta N\mu(B)$.
\item[(iii)] If $\lambda>\lambdaCrit$, then $\displaystyle
 \mu\!\left(B\cap\bigcup_{i\in\CC_1(B,t,r)}B_r(X_i(t))\right)
 \ge c_{\rm vol}\mu(B)$.
\end{enumerate}
The constants are uniform in $x,t,L$ and the orthonormal frame.

\end{lemma}

For $\lambda>\lambdaCrit$, apply (i)--(ii) to the covering cubes.
For sufficiently large $K$, a union bound gives, with probability
at least $1-CN^{-b}$, simultaneously for every $B\in\mathcal B_a^{(N)}$,
\[
 \CC_1(B,t,r)\subseteq\CC_1(t,r),\qquad
 \left|\frac{|\CC_1(B,t,r)|}{N\mu(B)}-\pDim(\lambda)\right|\le\eta.
\]
Overlap components join the local giants into one component.
To estimate its size, we use a separate family of disjoint boxes covering
all but an arbitrarily small volume of the manifold. Their local sizes
can be summed without counting a particle twice. The upper bound also
accounts for particles near box boundaries. Components outside the joined
giants are controlled by the confinement estimate. These steps are proved
in Appendix~\ref{app:static-details}.

\begin{corollary}[Global component sizes]\label{lem:static-global-giant}
Fix $\lambda>0$, $\lambda\ne\lambdaCrit$, and $\eta,b>0$.
At every deterministic time $t$, with probability at least $1-CN^{-b}$,
\[
 \left|\frac{|\CC_1(t,r)|}{N}-\pDim(\lambda)\right|<\eta,
 \qquad |\CC_2(t,r)|\le C(\log N)^d.
\]
If $\lambda<\lambdaCrit$, the stronger bound
$|\CC_1(t,r)|\le C\log N$ holds on the same event.
\end{corollary}

The next result controls contact with a prescribed point, rather than
coverage of a positive fraction of a cube. It is used in the
percolation-time proof with the observation cube centered at the target.
\begin{corollary}[Contact with the local giant]\label{cor:local-contact}
Assume $\lambda>\lambdaCrit$. Under the scale conditions of
Lemma~\ref{lem:main-local}, increasing $L_0$ if necessary, there is
$p>0$ such that
\[
 \PP\bigl(d(x,\CC_1(B(x,rL),t,r))\le r\bigr)\ge p
\]
uniformly over the admissible $x,t,L$.
\end{corollary}
The proofs of these static results are given in
Appendix~\ref{app:static-details}.
\end{revision}

\subsection{The giant component over time}
\begin{revision}
We are interested in identifying a giant component with these
properties at all times. To obtain this, we discretize
$[0,T=N^\gamma]$ into equally spaced timestamps.
At each timestamp $t_i$, and in each cell of $\mathcal B_a^{(N)}$,
we require a \emph{robust giant component}, containing a positive
fraction of the particles in the cell, that remains connected when
the connection radius is slightly reduced. We restrict particle
displacements so that these robust giants remain connected until
$t_{i+1}$. We also rule out competing large components throughout
the interval by doing a similar analysis using a slightly larger
connection radius. We state the result for graphs between two nearby
geometric graphs. This formulation is needed to transfer the
conclusions to interacting particles in Section~\ref{sec:measure-change}.

\begin{proposition}[Dynamic component geometry]
\label{prop:dynamic-giant}\label{prop:robust-geometry}
\label{thm:dynamic-giant}\label{lem:robust-small}\label{lem:robust-density}
Fix $\lambda>0$, $\lambda\ne\lambdaCrit$, and $\gamma,\varepsilon,b>0$.
Put $T=N^\gamma$. There is $\epsilon>0$ such that, with probability
at least $1-CN^{-b}$, the following hold simultaneously for every
$t\le T$ and every graph $H(t)$ satisfying
\[
 G_N(t,r_-)\subseteq H(t)\subseteq G_N(t,r_+),
 \qquad r_\pm=(1\pm4\epsilon)r.
\]
Write $\CC_i^H(t)$ for its components in decreasing order of size.
\begin{enumerate}
\item[(i)] $\displaystyle
 \sup_{t\le T}\left|\frac{|\CC_1^H(t)|}{N}-\pDim(\lambda)\right|
 \le\varepsilon$.
\item[(ii)] If $\lambda>\lambdaCrit$, then
$|\CC_2^H(t)|=O((\log N)^d)$ uniformly in $t$, and every component
other than the giant has diameter at most $a=Kr\log N$.
\item[(iii)] If $\lambda>\lambdaCrit$, every geodesic ball of radius
$Ca$ contains at least $cNa^d$ particles of $\CC_1^H(t)$.
\item[(iv)] If $\lambda<\lambdaCrit$, then
$\sup_{t\le T}|\CC_1^H(t)|\le C\log N$.
\end{enumerate}
In particular, the conclusions apply to
$H(t)=G_N(t,r)$.
\end{proposition}

\begin{proof}\label{app:dynamic-details}\label{prop:kd-geometry}
Choose $\epsilon>0$ small enough that, for
\[
 \rho_-=(1-8\epsilon)r,\qquad \rho_+=(1+8\epsilon)r,
 \qquad \lambda_\pm=(1\pm8\epsilon)^d\lambda,
\]
we have $|\pDim(\lambda_\pm)-\pDim(\lambda)|\le\varepsilon/2$.
Require $(1-8\epsilon)^d\lambda>\lambdaCrit$ in the supercritical
case, and $(1+8\epsilon)^d\lambda<\lambdaCrit$ in the subcritical
case. This ensures that the altered systems, including those with
connection radii $r_\pm$, remain on the same side of criticality.
In the supercritical case, decrease $\epsilon$ further as required by
the local size comparisons below and Lemma~\ref{lem:two-radius-confinement}.

Discretize $[0,T]$ into $0=t_0<t_1<\cdots<t_m=T$. Set
\begin{equation}\label{eq:main-time-grid}
 \xi=\epsilon r,\qquad
 \delta=\frac{\xi^2}{\kappa_{\rm grid}\log N},\qquad
 m=\lceil T/\delta\rceil,\qquad
 t_i=i\delta\ (i<m),\quad t_m=T.
\end{equation}
All gaps between timestamps are $\delta$, except possibly the last,
which is at most $\delta$. For $i<m$, define
\begin{equation}\label{eq:main-displacement-event}
 E_2(t_i,\xi)=\left\{
 \max_{j\le N}\sup_{t_i\le t\le t_{i+1}}
 d(X_j(t),X_j(t_i))\le \xi\right\}.
\end{equation}
On this event, the triangle inequality bounds the change in each pair
distance by $2\xi$. A pair at distance at most $\rho_-$ at $t_i$
therefore stays at distance at most
$\rho_-+2\xi=(1-6\epsilon)r<r_-$ during the interval.
Its edge is present in $H(t)$. Conversely, if an edge is present in
$H(t)$, its current length is at most $r_+$. At $t_i$ its length was
at most $r_++2\xi=(1+6\epsilon)r<\rho_+$. Hence
\begin{equation}\label{eq:dynamic-graph-inclusions}
 G_N(t_i,\rho_-)\subseteq H(t)\subseteq G_N(t_i,\rho_+),
 \qquad t_i\le t\le t_{i+1}.
\end{equation}
Let $E_1(t_i,\rho)$ be the event that the global component bounds of
Corollary~\ref{lem:static-global-giant} hold at radius $\rho$, with
limiting density $(\rho/r)^d\lambda$ and tolerance $\varepsilon/2$.
In the supercritical case reduce this tolerance further to
$\min\{\varepsilon/2,\pDim(\lambda)/16\}$.
Define
\begin{equation}\label{eq:main-persistent-event}
 E=\bigcap_{i=0}^m\bigl(E_1(t_i,\rho_-)\cap E_1(t_i,\rho_+)\bigr)
 \cap\bigcap_{i=0}^{m-1}E_2(t_i,\xi),
\end{equation}
using these tolerances in the static concentration bounds.
Lemma~\ref{lem:main-displacement} and
Corollary~\ref{lem:static-global-giant} give
\[
 \PP(E^c)\le C(m+1)N^{-q}+CNm e^{-c\xi^2/\delta}.
\]
There are $m+1=O(N^{\gamma+2/d}\log N)$ timestamps.
Substituting the grid size and $\xi^2/\delta=\kappa_{\rm grid}\log N$
into the two error terms gives
\[
 \PP(E^c)\le C N^{\gamma+2/d-q}\log N
       +C N^{1+\gamma+2/d-c\kappa_{\rm grid}}\log N.
\]
Choose $q>b+\gamma+2/d+3$ and use a sufficiently large cover constant
$K$ in the static estimate. Then choose
$c\kappa_{\rm grid}>b+\gamma+2/d+4$.
Both terms are at most $CN^{-b-1}$ for large $N$.

On $E$, the largest component of $G_N(t_i,\rho_-)$ remains
connected in $H(t)$ until $t_{i+1}$. Every component of $H(t)$
is connected in $G_N(t_i,\rho_+)$. Therefore
\[
 |\CC_1(t_i,\rho_-)|\le|\CC_1^H(t)|\le|\CC_1(t_i,\rho_+)|.
\]
The static bounds and the choice of $\epsilon$ imply
\[
 \pDim(\lambda)-\varepsilon
 \le\frac{|\CC_1^H(t)|}{N}
 \le\pDim(\lambda)+\varepsilon.
\]
This proves (i) throughout $[0,T]$.
If $\lambda<\lambdaCrit$, the enlarged radius $\rho_+$ is still
subcritical, and the same graph inclusion gives
\[
 |\CC_1^H(t)|\le|\CC_1(t_i,\rho_+)|\le C\log N.
\]
This proves (iv).

\smallskip\noindent\textbf{Local components and their overlaps.}
Suppose $\lambda>\lambdaCrit$. At each covering center $x_j$, use
the coordinate cube
\[
 B_j=\exp_{x_j}\bigl((-2a,2a)^d\bigr),\qquad j\in[m_a],
 \quad \mathcal B_a^{(N)}=\{B_j:j\in[m_a]\}.
\]
Here $m_a$ is the number of covering centers defined above. For each neighboring pair, let
$Q\subset B_j\cap B_{j'}$ be the coordinate cube of side
$a/(4\sqrt d)$ chosen in their overlap. There is a fixed $\beta>0$
such that $\mu(Q)\ge\beta\max\{\mu(B_j),\mu(B_{j'})\}$.

At timestamp $t_i$, write $D_B^\pm=\CC_1(B,t_i,\rho_\pm)$ and
$\theta_\pm=\pDim(\lambda_\pm)$. Apply Lemma~\ref{lem:main-local}
to the covering cubes at both radii and the overlap cubes at radius
$\rho_-$. Let $F_i$ be the event that, for every such cube,
\[
 \left|\frac{|D_B^\pm|}{N\mu(B)}-\theta_\pm\right|\le\eta,
 \quad |\CC_2(B,t_i,\rho_\pm)|\le\eta N\mu(B),
 \quad |D_Q^-|\ge(\theta_--\eta)N\mu(Q),
\]
and each $D_B^-$ belongs to $\CC_1(t_i,\rho_-)$.
Choose $\epsilon$ and then $\eta>0$ sufficiently small that
\[
 \max\{\eta,\theta_+-\theta_-+2\eta\}
 <\beta(\theta_--\eta),\qquad \beta\le1.
\]
The right-hand side is a lower bound for the overlap giant, expressed
as a fraction of either parent cube's expected particle count. The two
terms on the left bound, respectively, a competing upper-radius component
and the particles gained by the giant when the radius is increased.
First choose $\epsilon$ so that $\theta_+-\theta_-$ is small relative
to $\beta\pDim(\lambda)$. Then choose $\eta$ smaller still.
Continuity of $\pDim$ at $\lambda$ and $\pDim(\lambda)>0$ allow both choices.
There are $O(a^{-d})$ cubes, each with rescaled side comparable to
$K\log N$. Thus $\PP(F_i^c)\le CN^{-q}$ for sufficiently large $K$.

Fix $t\in[t_i,t_{i+1}]$. In each parent cube, use the vertex set of
particles lying there at $t_i$. Since $D_B^-$ is connected and larger
than every nongiant component of the enlarged graph,
$D_B^-\subseteq D_B^+$. Indeed, the upper-radius component containing
$D_B^-$ has at least $(\theta_--\eta)N\mu(B)$ particles, whereas every
component other than $D_B^+$ has at most $\eta N\mu(B)$ particles.
The graph inclusion also keeps $D_B^-$ connected in $H(t)$. Let $K_B(t)$
be its component in the induced graph on this vertex set.
Every other component either lies outside $D_B^+$ or inside
$D_B^+\setminus D_B^-$. Its size is therefore at most
\[
 \max\{|\CC_2(B,t_i,\rho_+)|,\ |D_B^+|-|D_B^-|\}
 \le\max\{\eta,\theta_+-\theta_-+2\eta\}N\mu(B).
\]
For neighboring cubes $B,B'$, the overlap component $D_Q^-$ stays
connected in both induced graphs and exceeds this bound for either
parent. Hence $D_Q^-\subseteq K_B(t)\cap K_{B'}(t)$.
The connected neighbor graph then places all local giants in one
component $S(t)$.

The reduced-radius global giant remains connected in $H(t)$ and
contains each $D_B^-$, so it also lies in $S(t)$. The global static
size bounds at $\rho_\pm$ identify $S(t)$ as the largest component:
every competing component has size at most the larger of the enlarged
graph's second-largest component and the difference between its
giant's size and the reduced-radius giant's size. More explicitly, if $n_\pm=|\CC_1(t_i,\rho_\pm)|$ and
$s_+=|\CC_2(t_i,\rho_+)|$, every component disjoint from $S(t)$ has
size at most $\max\{s_+,n_+-n_-\}$. The first term is polylogarithmic.
The second is at most $N(\theta_+-\theta_-+2\eta_0)$, where $\eta_0$
is the global size tolerance. Choose the radii and $\eta_0$ so that
$\theta_+-\theta_-+2\eta_0<\theta_--\eta_0$.
This makes both terms smaller than $n_-\le|S(t)|$ for large $N$.
Thus $S(t)=\CC_1^H(t)$.

\smallskip\noindent\textbf{Density of the giant.}
For each $y\in\mathcal M$, choose a covering center within distance
$a$ of $y$. Its cube, including the allowed displacements, lies
in $B_{Ca}(y)$ for a fixed $C$. The component $D_B^-$ contributes
at least $cNa^d$ particles to this ball and to $S(t)$, proving (iii).

\smallskip\noindent\textbf{The remaining components.}
The confinement estimate needed for (ii) is proved separately in
Appendix~\ref{app:static-details}, Lemma~\ref{lem:two-radius-confinement}.
The time-uniform second-largest-component bound is not needed in
the subsequent hitting-time and broadcast arguments. Its proof is
included there for completeness.
Let $R_i$ denote its event at time $t_i$, with failure at most
$CN^{-q}$. Every component of $H(t)$ outside $S(t)$ avoids the
reduced-radius giant and is connected in the enlarged graph.
In particular it contains no vertex of $D^-=\CC_1(t_i,\rho_-)$.
It is therefore contained in a component of the graph at radius $\rho_+$
induced on $[N]\setminus D^-$. Lemma~\ref{lem:two-radius-confinement}
bounds that component's size and its diameter at $t_i$. Each particle
moves at most $\xi$ before the next timestamp, so its diameter can
increase by at most $2\xi$. This proves (ii).
After increasing $K$ to absorb its diameter constant, set
\begin{equation}\label{eq:robust-persistent-event}
 \mathcal E_T=E\cap\bigcap_{i=0}^m(F_i\cap R_i),
 \qquad \PP(\mathcal E_T^c)\le CN^{-b}.
\end{equation}
In the subcritical case take $F_i=R_i$ to be the whole sample space.
The bound follows by a union bound over the polynomial number of
timestamps. This completes the proof.
\end{proof}
\end{revision}

\subsection{Percolation time}\label{sec:perc-main}

Next we show that \(X_0\) reaches the giant component quickly. We measure the time taken for the target \(X_0\) to come
within distance \(r\) of this giant, namely \(T_{\rm perc}\),
defined in \eqref{eq:detection-definition}.

\begin{theorem}[Percolation time]\label{thm:percolation-time}\label{prop:brownian-perc}\label{lem:single-scale}\label{lem:brownian-perc-profile}
Assume $\lambda>\lambdaCrit$ and \cref{ass:brownian} for the other
particles, and let \reviewblue{$X_0\in\mathcal I_K$}. For every $A>0$,
\[
 \EE T_{\rm perc}=\Theta(r^2)=\Theta(N^{-2/d}),
\]
\begin{equation}\label{eq:brownian-perc-profile}
 \PP(T_{\rm perc}>t)\le Ce^{-c\Psi_d(t/r^2)}+CN^{-A},
 \quad r^2\le t\le1,\qquad
 \Psi_d(z)=\begin{cases}(z/\log(2+z))^{1/3},&d=2,\\z^{1/3},&d\ge3.\end{cases}
\end{equation}
\reviewblue{The upper tail bound holds uniformly for $X_0(t)=u(t)$
over all prescribed continuous paths $u:[0,\infty)\to\mathcal M$.}
\end{theorem}
\begin{proof}\label{sec:general-target}\label{sec:percolation-proof}\label{sec:deterministic-target}
\leavevmode\par\noindent
\begin{minipage}[t]{0.54\linewidth}
\vspace{0pt}
\centering
\resizebox{\linewidth}{!}{%
\begin{tikzpicture}[x=1cm,y=1cm,line cap=round,line join=round,
  font=\small,>=stealth]
\definecolor{giantred}{RGB}{180,43,54}

\shade[ball color=gray!8,opacity=.6] (1.65,2.4) circle (1.48);
\draw[gray!70] (1.65,2.4) circle (1.48);
\draw[gray!45] (.17,2.4) arc (180:360:1.48 and .43);
\draw[gray!45,dashed] (.17,2.4) arc (180:0:1.48 and .43);
\draw[gray!40] (1.65,.92) arc (-90:90:.52 and 1.48);
\draw[gray!40,dashed] (1.65,.92) arc (270:90:.52 and 1.48);
\node at (1.65,.55) {$\mathbb S^2$};
\path[fill=giantred!8,draw=black,thick]
 (1.70,2.53)--(2.27,2.60)--(2.22,3.10)--(1.68,3.00)--cycle;
\draw[giantred,thick] (1.70,2.70)--(1.91,2.76)--(2.25,2.77);
\draw[giantred,thick] (1.69,2.88)--(1.99,2.94)--(2.23,2.95);
\draw[giantred,thick] (1.84,2.55)--(1.86,2.79)--(1.83,3.02);
\draw[giantred,thick] (2.09,2.58)--(2.05,2.82)--(2.10,3.08);
\node[above] at (1.9,3.23) {a small box};
\draw[gray!60,densely dashed] (2.27,2.60)--(4.2,.75);
\draw[gray!60,densely dashed] (2.22,3.10)--(4.2,4.75);
\begin{scope}[shift={(4.2,.75)}]
\fill[gray!3] (0,0) rectangle (5.8,4);
\draw[black!70,thick] (0,0) rectangle (5.8,4);
\draw[<->] (0,4.28)--node[above] {side length $\asymp r\log N$}(5.8,4.28);
\foreach \yy in {.80,3.15}{
 \draw[giantred!75,line width=.9pt] plot[domain=0:5.8,samples=30]
  (\x,{\yy+.10*sin(180*\x)});
 \foreach \xx in {0,.29,...,5.8}
  \fill[giantred] (\xx,{\yy+.10*sin(180*\xx)}) circle (.047);
}
\foreach \xx in {2.20,4.65}{
 \draw[giantred!75,line width=.9pt] plot[domain=0:4,samples=30]
  ({\xx+.10*sin(180*\x)},\x);
 \foreach \yy in {0,.25,...,4}
  \fill[giantred] ({\xx+.10*sin(180*\yy)},\yy) circle (.047);
}
\foreach \xx/\yy in {.50/.35,1.10/1.93,1.41/2.01,3.05/1.80,3.32/1.70,3.65/.35,5.23/1.68,5.43/1.86,.75/3.62,3.23/3.64}
 \fill[gray!70] (\xx,\yy) circle (.05);
\draw[gray!65] (1.10,1.93)--(1.41,2.01);
\draw[gray!65] (3.05,1.80)--(3.32,1.70);
\draw[gray!65] (5.23,1.68)--(5.43,1.86);
\fill[black!8] (.85,1.90) circle (.43);
\draw[black,dashed] (.85,1.90) circle (.43);
\draw[black,thick] (.85,1.90)--(1.10,1.93);
\fill[black] (.85,1.90) circle (.072);
\fill[gray!70] (1.10,1.93) circle (.05);
\node[black,above left] at (.85,1.90) {$X_0$};
\draw[black!80] (.85,1.90)--node[below,font=\scriptsize] {$r$}(.85,1.47);
\draw[gray!70,->] (.15,2.64)--(1.1,2.02);
\node[anchor=west,font=\scriptsize,align=left] at (.10,2.72) {contact outside\\the giant};
\draw[black,->,densely dashed,line width=.85pt]
 (1.22,2.12) to[out=25,in=170] (2.08,2.35);
\node[black,font=\scriptsize,align=center] at (3.50,2.55)
 {later contact\\with the giant};
\draw[black!70,->] (2.83,2.50)--(2.18,2.35);
\end{scope}
\fill[giantred] (4.35,.30) circle (.055);
\node[anchor=west,font=\scriptsize] at (4.50,.30) {giant particle};
\fill[gray!70] (6.65,.30) circle (.055);
\node[anchor=west,font=\scriptsize] at (6.80,.30) {other particle};
\fill[black] (8.85,.30) circle (.065);
\node[anchor=west,font=\scriptsize] at (9.00,.30) {target};
\end{tikzpicture}%
}

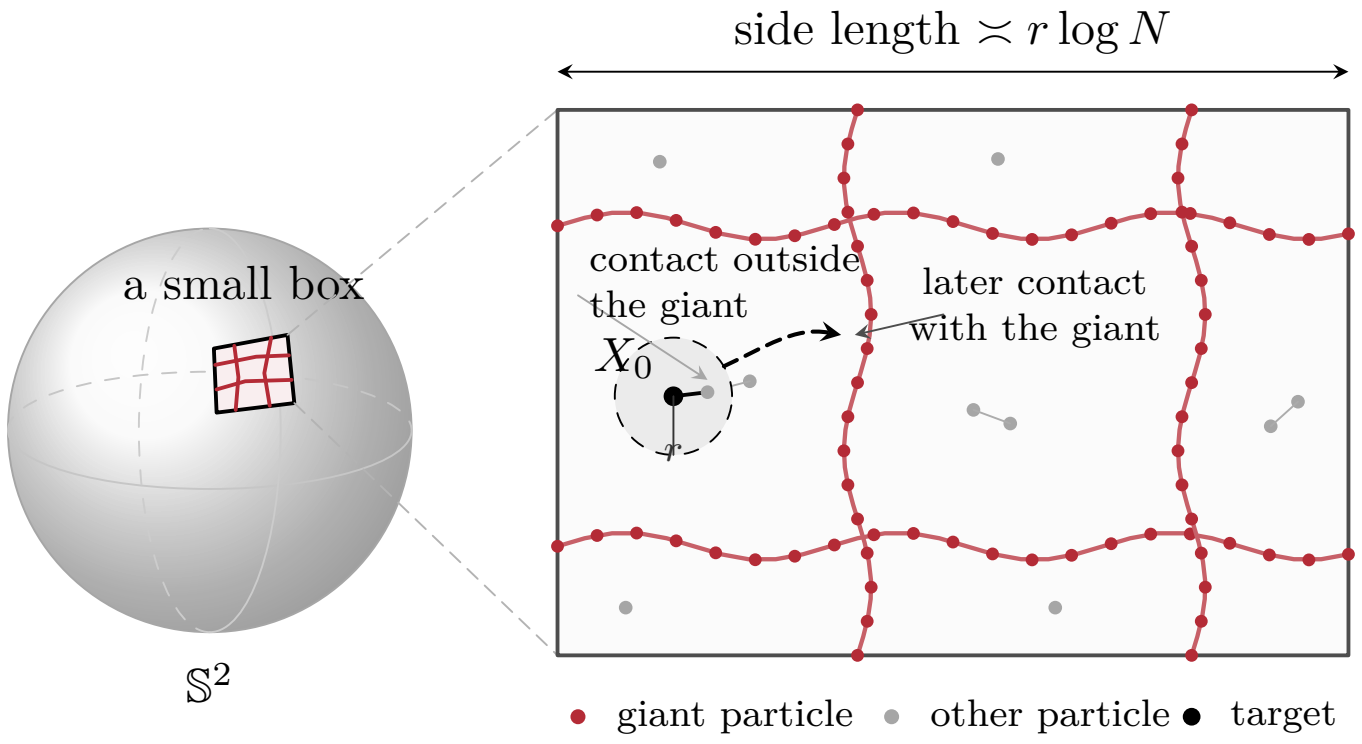
\captionof{figure}{Detection and percolation on \reviewblue{the sphere $\mathbb S^2$}.
$X_0$ (black) is detected outside the giant (red).
The dashed arrow indicates a possible later encounter with the giant,
not a graph edge.}
\label{fig:giant-detection-roadmap}
\end{minipage}\hfill
\begin{minipage}[t]{0.43\linewidth}
\vspace{0pt}
Since $T_{\rm perc}\ge T_{\rm det}$, the detection lower bound applies,
so only the upper bounds remain. Condition on the entire path of $X_0$.
By independence, the other particles remain independent stationary
Brownian motions. We therefore treat the source path as prescribed.
The constants in the estimates below do not depend on that path.
Figure~\ref{fig:giant-detection-roadmap} illustrates the distinction
between detection and percolation.

Let us describe the overall strategy first. As in the detection-time
proof, we discretize time and check for contact
at each timestamp \(t_j\). Around \(X_0(t_j)\), choose a box \(A_j\) for
observation and check for \(X_0\)'s contact with its largest component.
\end{minipage}
\par\medskip
For a fixed box size in units of \(r\), we take timestamps
\(\Theta(r^2)\) apart. Corollary~\ref{cor:local-contact} gives a positive
contact probability in a single trial. The giant component of $A_j$ need not belong
to the global giant at every timestamp, but \reviewblue{Lemma~\ref{lem:main-local}} makes the
probability that this inclusion fails small for sufficiently large boxes. Thus the first
trial has a positive probability of percolation.

We cannot claim independence across timestamps: the same particles may
remain in the observed boxes. To deal with this, at each trial we discard
all particles that were in a previously observed box at its timestamp.
We show that this reduces the density only slightly, so that the trials
can be made independent at the reduced intensity. We first work with a
Poisson process of intensity \((1-\varepsilon)N\), and transfer to the
\(N\)-particle system at the end.

\reviewblue{\smallskip\noindent\textbf{Observation boxes and trial times.}}
Choose \(\varepsilon>0\) with \((1-2\varepsilon)\lambda>\lambdaCrit\).
\begin{revision}
Fix a sufficiently large integer $v$. For each $x\in\mathcal M$,
choose an orthonormal frame identifying $T_x\mathcal M$ with
$\mathbb R^d$, and define the observation box
\[
 A(x,v)=\exp_x\!\left((-rv/2,rv/2)^d\right).
\]
Its coordinate side length is exactly $rv$. We use
$v\le\lceil M\log N\rceil$ below, so these cubes lie within
normal-coordinate neighborhoods for all sufficiently large $N$.
Take $1\le m\le v$ trials at $t_j=j\Delta$, where
$\Delta=K_{\rm gap}r^2v^2\log(2+v)$ for $d=2$ and
$\Delta=K_{\rm gap}r^2v^2$ for $d\ge3$, and set
$A_j=A(X_0(t_j),v)$. The constant $K_{\rm gap}>0$ will be chosen below.
For $t_1$, Corollary~\ref{cor:local-contact} and Lemma~\ref{lem:main-local} give
\(\PP(d(X_0(t_1),\CC_1(A_1,t_1))\le r)\ge p\) and
\(\PP(\CC_1(A_1,t_1)\subseteq\CC_1(t_1))\ge1-Ce^{-cv}\).
Decrease \(p>0\) if needed so these bounds apply also at intensity
\((1-2\varepsilon)N\).

\begin{lemma}[Independent trial configurations]\label{lem:perc-independent-trials}
In the stationary Poisson system of intensity $(1-\varepsilon)N\mu$,
use the boxes and trial times above, with $m\le v$ and $m\Delta\le1$.
For sufficiently large $K_{\rm gap}$, the previously unobserved
particles can be thinned to independent Poisson configurations of
intensity $(1-2\varepsilon)N\mu$ on $A_1,\ldots,A_m$.
\end{lemma}
\begin{proof}
At trial \(j\), retain only particles in \(A_j\) at \(t_j\) that were
outside every previously observed box \(A_h\) at \(t_h\). For one
stationary Brownian particle \(X\), the probability that it was also in
the same observed box as \(X_0\) at some earlier timestamp, conditional
on its current position \(y\in A_j\), is bounded by
\[
 \PP\bigl(\exists h<j:X(t_h)\in A_h\mid X(t_j)=y\bigr)
 \le\sum_{h<j}\int_{A_h}h_{t_j-t_h}(z,y)\,\dif\mu(z).
\]
For $u=t_j-t_h$, stationarity gives the joint density
$h_u(z,y)\,\dif\mu(z)\dif\mu(y)$ for $(X(t_h),X(t_j))$.
The second marginal has density one. Thus the conditional density of
the earlier position given $X(t_j)=y$ is $h_u(z,y)$.
Integrating over $A_h$ and summing over $h<j$ proves the bound.
Taking the largest possible probability over timestamps \(j\) and
positions \(y\in A_j\), Lemma~\ref{lem:main-heat} gives, for \(m\Delta\le1\),
\begin{equation}\label{eq:perc-depletion}
 \sup_j\sup_{y\in A_j}\sum_{h<j}\int_{A_h}
 h_{t_j-t_h}(z,y)\,\dif\mu(z)
 \le C(rv)^d\Delta^{-d/2}\sum_{h=1}^{m}h^{-d/2}
 \le C/K_{\rm gap}^{d/2}.
\end{equation}
For $d=2$, the sum is at most $C\log(2+m)\le C\log(2+v)$,
while $(rv)^2/\Delta=1/(K_{\rm gap}\log(2+v))$.
These logarithms cancel. For $d\ge3$, the sum is bounded by
$\sum_{h\ge1}h^{-d/2}<\infty$ and
$(rv)^d\Delta^{-d/2}=K_{\rm gap}^{-d/2}$.
Choose $K_{\rm gap}$ large enough that the resulting bound is at most
$\varepsilon$ in both cases.
Conditional on the deterministic target path, the retained spatial
intensity relative to $\mu$ is
\[
 \lambda_j(y)=(1-\varepsilon)N
 \PP\bigl(X(t_h)\notin A_h\text{ for all }h<j\mid X(t_j)=y\bigr)
 \ge(1-\varepsilon)^2N,\qquad y\in A_j.
\]
\begin{revision}
Conditional on the source path, the trajectory sets
\[
 \mathcal T_j=\{\omega:\omega(t_j)\in A_j,\ 
              \omega(t_h)\notin A_h\text{ for all }h<j\}
\]
are deterministic and measurable. They are pairwise disjoint because
a trajectory in $\mathcal T_j$ is first observed at trial $j$ and
therefore cannot first be observed at any other trial.
Restrictions of a Poisson process to disjoint measurable sets are
independent Poisson processes. Mapping each retained trajectory to its
position at its observation time gives a spatial Poisson process.
Each mapping acts on only one of the independent restrictions, so
the resulting spatial configurations remain independent
\cite[Chapters~3 and~5]{last-penrose2017}.
\end{revision} Retain each of its points $y$ independently with probability
$(1-2\varepsilon)N/\lambda_j(y)\le1$, using independent thinning
marks across trials. This gives homogeneous intensity
$(1-2\varepsilon)N$ on $A_j$ and preserves independence across trials.
\end{proof}
By Corollary~\ref{cor:local-contact},
\[
 \PP\bigl(d(X_0(t_j),\widehat\CC_1(A_j,t_j))\le r\bigr)\ge p>0,
\]
where \(\widehat\CC_1\) denotes the largest component of these retained,
thinned particles. Thus the probability that all \(m\) trials fail is
at most \((1-p)^m\).

\begin{revision}
We now couple the Poisson system to the $N$-particle system.
Take an infinite sequence of independent stationary Brownian particles
and, independently, $Z\sim\operatorname{Poisson}((1-\varepsilon)N)$.
The first $N$ particles give the original system. The first $Z$ give
the Poisson system. On $\{Z\le N\}$ their inclusion holds at every
time, since matched particles follow the same paths, and
$\PP(Z>N)\le e^{-cN}$.

\begin{lemma}[Comparison with the global giant]\label{lem:perc-global-comparison}
Under this coupling, for each trial $j$,
\[
 \PP\bigl(\widehat\CC_1(A_j,t_j)\not\subseteq\CC_1(t_j)\bigr)
 \le Ce^{-cv}+CN^{-q}+e^{-cN},
\]
where $q>0$ is arbitrary and the constants may depend on $q$.
\end{lemma}
\begin{proof}
The component comparison used here will also be used in the broadcast
proof. If a connected set $\widehat{\mathcal C}$ in a graph $G$ has
more particles than its second-largest component, then
\begin{equation}\label{eq:coupled-component-comparison}
 |\widehat{\mathcal C}|>|\mathcal C_2(G)|
 \quad\Longrightarrow\quad
 \widehat{\mathcal C}\subseteq\mathcal C_1(G).
\end{equation}
Indeed, the component containing $\widehat{\mathcal C}$ cannot be
any component other than the largest.
At trial $j$, the retained and thinned particles in $A_j$ form a
Poisson point process of intensity $(1-2\varepsilon)N\mu$.
Lemma~\ref{lem:main-poisson-box} bounds the size of its largest component
from below, while Lemma~\ref{lem:main-static} bounds the size of the
second-largest component formed by all $N$ particles in $A_j$ from above.
Choose
$\eta<(1-2\varepsilon)\pDim((1-2\varepsilon)\lambda)/3$
in these estimates. Except with probability $Ce^{-cv}+Ce^{-cN}$, they give
\[
 |\widehat\CC_1(A_j,t_j)|>|\CC_2(A_j,t_j)|.
\]
Apply \eqref{eq:coupled-component-comparison} in the graph on all
particles in $A_j$ to obtain
$\widehat\CC_1(A_j,t_j)\subseteq\CC_1(A_j,t_j)$.
Lemma~\ref{lem:main-local} then puts it inside the global giant.
The probability that either component inclusion fails is at most
$Ce^{-cv}+CN^{-q}$, with $q$ arbitrarily large. Adding
$\PP(Z>N)\le e^{-cN}$ proves the assertion.
\end{proof}

The probability $(1-p)^m$ that every trial fails was computed for the
independent Poisson configurations, before imposing their inclusion in
the $N$-particle configuration. We therefore add the probabilities that
this inclusion fails or that a retained component does not lie in the
global giant. A union bound over the $m$ trials gives, for $m\asymp v$,
\end{revision}
\[
 \PP(T_{\rm perc}>m\Delta)
 \le(1-p)^m+Cm(e^{-cv}+N^{-q})+e^{-cN}
 \le Ce^{-cv}+CvN^{-q}+e^{-cN}.
\]
\smallskip\noindent\textbf{The upper tail bound.}
To obtain the tail for a prescribed $r^2\le t\le1$, put $z=t/r^2$.
\begin{revision}

Put $F_2(v)=v^3\log(2+v)$ and $F_d(v)=v^3$ for $d\ge3$,
and let $v_{\max}=\lceil M\log N\rceil$.
For $z$ large enough, choose the largest integer $v\in[L_0,v_{\max}]$
with $K_{\rm gap}F_d(v)\le z$. Take $m=v$ and the trial spacing
$\Delta$ defined above, so that $m\Delta=K_{\rm gap}r^2F_d(v)\le t$.
Every time difference used in the heat-kernel estimates is therefore
at most $t\le1$.
If $v<v_{\max}$, maximality gives
$K_{\rm gap}F_d(v)\le z<K_{\rm gap}F_d(v+1)$.
For $d\ge3$ this gives $v\asymp z^{1/3}$ directly.
For $d=2$, $F_2(v+1)/F_2(v)$ is bounded for $v\ge1$, so
$z\asymp v^3\log(2+v)$. Taking logarithms shows
$\log(2+z)\asymp\log(2+v)$, and substitution yields
$v\asymp(z/\log(2+z))^{1/3}$. Thus $v\asymp\Psi_d(z)$ in either case.
The preceding trial bound gives the required stretched-exponential
term, with $CvN^{-q}\le CN^{-A}$ for sufficiently large $q$.
If $v=v_{\max}$, choose $M$ and then $q$ sufficiently large that
the failure probability at time $v_{\max}\Delta$ is at most $CN^{-A}$.
Monotonicity of $\PP(T_{\rm perc}>t)$ gives the same bound for every
later $t\le1$. For bounded $z$, increase $C$ so that the asserted
tail bound is at least one.

\end{revision}

\smallskip\noindent\textbf{The expectation bound.}
Since \(\int_1^\infty e^{-c\Psi_d(z)}\,\dif z<\infty\),
\(\EE(T_{\rm perc}\wedge1)=O(r^2)\) and
\(\PP(T_{\rm perc}>1)\le CN^{-A}\), for arbitrarily large fixed \(A\).
\end{revision}

\begin{revision}
The tail bound just proved gives $\PP(T_{\rm perc}\le1)\ge1/2$
for all sufficiently large $N$, uniformly over prescribed continuous
target paths, when the particles start independently from $\mu$.
By Lemma~\ref{lem:main-mixing}, choose $s_N=C\log N$ so that
\[
 \sup_{x\in(\Man)^N}
 \bigl\|\mathcal L_x(X_1(s_N),\ldots,X_N(s_N))-\mu^{\otimes N}\bigr\|_{\rm TV}
 \le 1/4.
\]
Set $\tau_k=1+k(s_N+1)$. Conditional on the history through $\tau_k$,
couple the configuration at $\tau_k+s_N$ to an independent uniform
configuration with failure probability at most $1/4$, and use the
same Brownian motions for the following unit interval. The target contacts the giant of the uniform
system with probability at least $1/2$, so it contacts the giant of
the actual system with probability at least
$1/2-1/4=1/4$. Therefore
\[
 \PP(T_{\rm perc}>\tau_{k+1}\mid\mathcal F_{\tau_k})
 \le \frac34\mathbf1_{\{T_{\rm perc}>\tau_k\}}.
\]
Summing over these intervals gives
\[
 \EE(T_{\rm perc}-1)_+
 \le 4(s_N+1)\PP(T_{\rm perc}>1)
 \le CN^{-A}\log N.
\]
Choosing $A>2/d$ and adding $\EE(T_{\rm perc}\wedge1)=O(r^2)$
yields $\EE T_{\rm perc}=O(r^2)$.
\end{revision}
Averaging over $X_0(t)$ completes the proof.
\end{proof}

\begin{lemma}[Percolation time for a Brownian target]\label{lem:brownian-sharp-tail}
\reviewblue{Assume $\lambda>\lambdaCrit$, \cref{ass:brownian}, and
$X_0\in\mathcal S_0$. Then, for every fixed $b>0$,}
\[
 \PP(T_{\rm perc}>C_br^2(\log\log N)^3)\le C_b(\log N)^{-b}.
\]
\reviewblue{The estimate is uniform conditional on $X_0(0)=x$, so it also
holds when the initial law of this Brownian source is arbitrary.}
\end{lemma}
\begin{proof}
\reviewblue{For $X_0\in\mathcal S_0$, condition on the other particle
trajectories and use the Brownian transition law of $X_0$.}
\begin{revision}
Condition on $X_0(0)=x$ and choose a normal-coordinate box $Q_*$
centered at $x$, of side comparable to $a=Kr\log N$.
Its distance from $x$ to the boundary is at least $ca$, uniformly in $x$.

\end{revision}

Cover \(\reviewblue{Q_*}\) by at most
\(C(a/(rL))^d\) small coordinate boxes of side \(rL\), where
\(L=A\log\log N\). Boxes meeting the boundary are retained in full,
so they may extend outside \(\reviewblue{Q_*}\).
Take \(m=\lceil D\log\log N\rceil\) trials at \(t_j=j\Delta\), where
\(\Delta=K_0r^2L^2\), and put \(t=m\Delta\).
By Lemma~\ref{lem:main-displacement},
\(\PP(X_0(s)\in \reviewblue{Q_*}\text{ for all }0\le s\le t)\ge1-Ce^{-ca^2/t}\).

Let \(E\) require, for every small box \(B\) at every trial timestamp,
\(\CC_1(B,t_j)\subseteq\CC_1(t_j)\) and
\(\mu(V(B,t_j))\ge c_{\rm vol}\mu(B)\), where
\(V(B,t_j)=B\cap\bigcup_{v\in\CC_1(B,t_j)}B_r(X_v(t_j))\).
Lemma~\ref{lem:main-local} and a union bound give
\(\PP(E^c)\le Cm(a/(rL))^de^{-cL}\le C(\log N)^{-b}\)
for sufficiently large \(A\).
Condition on all other particle trajectories satisfying \(E\).
Before trial \(j\), choose a covering box \(B_j\) containing
\(X_0(t_{j-1})\). Lemma~\ref{lem:main-heat} and the volume bound give
\[
\begin{aligned}
 &\PP\!\left(d(X_0(t_j),\CC_1(B_j,t_j))\le r
 \mid X_0\text{ up to }t_{j-1},X_1(\cdot),\ldots,X_N(\cdot)\right)
 \\ &\ge\int_{V(B_j,t_j)}h_\Delta(X_0(t_{j-1}),y)\,\dif\mu(y)\ge p>0.
\end{aligned}
\]
Indeed, every point of $B_j$ is within $CrL$ of the starting point,
and $\Delta=K_0r^2L^2$. The Gaussian lower bound is therefore at least
$c(rL)^{-d}$ throughout $B_j$. Multiplication by
$\mu(V(B_j,t_j))\ge c\mu(B_j)\ge c'(rL)^d$ gives $p>0$.
The same bound holds after all earlier failures, provided the starting
point of this trial is still in $Q_*$.
Let $F_j$ require failure at the first $j$ trials and no exit before
$t_j$. Conditional on the other paths satisfying $E$, conditioning at
$t_{j-1}$ gives $\PP(F_j\mid E)\le(1-p)\PP(F_{j-1}\mid E)$.
Here imposing no exit during the next interval can only reduce the
failure probability. Induction yields $\PP(F_m\mid E)\le(1-p)^m$.
Choose $A$ first so the union bound for $E^c$ has the required exponent.
Choose $D$ next so $(1-p)^m\le(\log N)^{-b}$.
Finally, $a^2/t$ grows as a constant times
$(\log N)^2/(\log\log N)^3$, so the exit error is smaller than
$(\log N)^{-b}$ for large $N$. Choose $A,D$ sufficiently large and then $C_b$ so that
$C_br^2(\log\log N)^3\ge m\Delta$.
Successive conditioning and this choice give
\begin{equation}\label{eq:sharp-perc-tail}
 \PP(T_{\rm perc}>C_br^2(\log\log N)^3)
 \le(1-p)^m+Ce^{-ca^2/t}+\PP(E^c)\le C_b(\log N)^{-b}.
\end{equation}
\end{proof}

\subsection{Broadcast time}\label{sec:brownian-fraction}\label{sec:broadcast}
We prove the broadcast bounds in Corollary~\ref{thm:drift-complete}
for independent Brownian particles. Section~\ref{sec:measure-change} transfers
them to the general interacting particle system.
\begin{theorem}\label{thm:brownian-broadcast}
Assume \(\lambda>\lambdaCrit\), \cref{ass:brownian}, and \reviewblue{$X_0\in\mathcal S_0$}. For fixed \(\alpha,b>0\), with probability at
least \(1-C(\log N)^{-b}\),
\[
 T_{\rm br}((\log N)^{-\alpha})\le Cr^2(\log\log N)^3,
 \qquad T_{\rm br}\le Cr^2\log N(\log\log N)^2.
\]
Both bounds also hold in expectation.
\end{theorem}

\begin{revision}
\noindent\emph{Proof.}
First, we would like the message to reach the giant component from
particle $0$. This happens by the time particle $0$ reaches the giant,
namely $T_{\rm perc}$. By Lemma~\ref{lem:brownian-sharp-tail}, this occurs
by $t_b=C_br^2(\log\log N)^3$ with high probability. We then show that,
with high probability, the giant
at every later time up to $T$ contains the message, where $T$ can be
polynomially large in $N$.

Once the giant is informed and retains the message, a remaining particle
receives the information as soon as it contacts the giant. To bound this
waiting time, we divide time into trials and check for contact at the end
of each trial. At its beginning, we choose a small coordinate box of side
length of order $r\log\log N$ around the particle. This box provides a
nearby region in which to find a large component that the particle has a
positive probability of reaching by the end of the trial. We then show
that this component is a subset of the global giant with high probability.

The contact events at different trials are dependent. At the beginning
of each trial, conditional on the current configuration, we construct a
coupling with a fresh Poisson point process of slightly lower intensity.
When the surrounding boxes have enough particles, this Poisson point
process is a subset of the actual configuration at the end of the trial,
except with a small probability. Conditional on the history at the start
of the trial, the Poisson point process is independent of the particle's
motion during that trial. This lets us estimate the probability that the
particle ends the trial within distance $r$ of the Poisson process's
largest component in the small box. We first establish that the giant
retains the message.

Recall that $\mathcal I(t)$ is the set of particles informed by time $t$.
Put \(L=\log\log N\), \(\mathcal A(t)=\{\CC_1(t)\subseteq\mathcal I(t)\}\),
and \(E_N(t)=\PP(\mathcal A(t)^c)\).
\begin{lemma}[The giant retains the message]\label{prop:message-retention}\label{lem:message-reaches-giant}
\label{lem:robust-persistence}\label{cor:giant-retention}
Under \cref{ass:brownian}, with $X_0\in\mathcal S_0$, for fixed
$b,\gamma>0$, set $t_b=C_br^2L^3$, $T=N^\gamma$, and define
\[
 \mathcal A_{t_b}=\{\CC_1(t)\subseteq\mathcal I(t)
                    \text{ for every }t\in[t_b,T]\}.
\]
Then
\[
 \PP(\mathcal A_{t_b})\ge1-C_b(\log N)^{-b}.
\]
\end{lemma}
\begin{proof}
By Lemma~\ref{lem:brownian-sharp-tail}, particle $0$ reaches the giant
by $t_b$ except with probability $C_b(\log N)^{-b}$. At its first
contact, instantaneous transmission informs every particle in the giant.

Now we show retention. Use the timestamps $0=t_0<\cdots<t_m=T$ and the event
$E$ in the proof of Proposition~\ref{prop:dynamic-giant}.
For $\rho_-=(1-8\epsilon)r$, that proof gives $\PP(E^c)\le CN^{-k}$
for any fixed $k>0$, and on $E$ we have, simultaneously for every $i<m$,
\begin{equation}\label{eq:broadcast-persistent-core}
 \CC_1(t_i,\rho_-)\subseteq\CC_1(t,r),
 \qquad t_i\le t\le t_{i+1}.
\end{equation}
Suppose the first contact occurs at $\tau\in[t_i,t_{i+1}]$.
The component $\CC_1(t_i,\rho_-)$ is part of the giant at $\tau$,
so all its particles receive the information then. The same particles
remain in the giant throughout $[\tau,t_{i+1}]$, by
\eqref{eq:broadcast-persistent-core}. At each such time, instantaneous
transmission informs the entire giant containing them.
At $t_{i+1}$, the persistent component $\CC_1(t_{i+1},\rho_-)$ for
the next interval is part of this informed giant. It therefore carries
the information through the next interval in exactly the same way.
Induction over the timestamps proves retention at every time up to $T$.
This argument also covers contact exactly at a timestamp. Adding the two failure probabilities gives
\begin{equation}\label{eq:giant-retention-failure}
 \PP(\mathcal A_{t_b}^c)
 \le C_b(\log N)^{-b}+CN^{-k},
\end{equation}
which proves the lemma after appropriately increasing $C_b$. In particular, for
deterministic $t\le T$,
\begin{equation}\label{eq:ctx-initial-failure}
 E_N(t)\le\PP(T_{\rm perc}>t)+CN^{-k}.\qedhere
\end{equation}
\end{proof}
\end{revision}

\begin{revision}
On $\mathcal A_{t_b}$, the giant remains informed throughout $[t_b,T]$.
Consider an uninformed particle $v$. We estimate how long it takes to reach the
informed giant after $t_b$.

First we define the trials and their lengths. Each trial has length
$\Delta=Hr^2L^2$. Trial $0$ starts at $s_0=t_b$, and each subsequent
trial starts $\Delta$ after the previous one: $s_{j+1}=s_j+\Delta$.

At each trial, we choose the boxes as follows. Use the covering construction
of Section~\ref{sec:geometry-main} at scale $a=A_0r\log N$, with a fixed
ordering $x_1,\ldots,x_{m_a}$ of its maximal $a$-separated centers.
Choose $p_j=x_\ell$, where $\ell$ is the smallest index satisfying
$d(x_\ell,X_v(s_j))\le a$.
The radius-$a$ balls cover the manifold, so at least one such index exists.
Taking the first index makes the choice a measurable function of the
position at $s_j$. Set $W_j=B(p_j,4a)$, the coordinate cube of
side $4a$ in the fixed chart at $p_j$. In that same chart, let $B_j$
be the cube of side $\sqrt\Delta$ centered at $X_v(s_j)$.
Since $d(p_j,X_v(s_j))\le a$ and $\sqrt\Delta=o(a)$, we have $B_j\subset W_j$
for large $N$.

We seek contact with the largest component of the coupled Poisson process
in $B_j$, and then show that it is a subset of the actual global giant.
The comparison through $W_j$ below connects these two configurations.

Each trial considered separately has a positive probability of success,
but the trials are dependent. To handle this dependence, at each trial
we couple the particles to a fresh Poisson point process of slightly
smaller intensity. Conditional on the history at $s_j$, this process is
independent of the motion of $v$ during the trial. Under the density
condition below, this Poisson point process is a subset of the particle configuration at
$s_{j+1}$ except with a small probability.

In the chart at $p_j$, partition $W_j$ and its neighboring coordinate
cubes into coordinate boxes of side comparable to $rL$. Choose enough
neighboring cubes that their union with $W_j$ contains every point at
distance less than $R\sqrt\Delta$ from $W_j$. Denote the resulting
family of boxes by $\mathcal Q_j$. Its boxes satisfy
$\mu(Q)\asymp(rL)^d$ and $|\mathcal Q_j|\le e^{C_{\rm box}L}$.
The exact construction is given in the coupling proof.
Choose fixed small $\delta,\varepsilon>0$ with
$(1-\varepsilon)^2(1-\delta)\lambda>\lambdaCrit$, and write
\[
 \begin{split}
 D_j&=\bigcap_{Q\in\mathcal Q_j}
 \left\{\bigl|\{i\ne v:X_i(s_j)\in Q\}\bigr|
       \ge(1-\delta)(N-1)\mu(Q)\right\},\\
 \nu_N&=(1-\varepsilon)^2(1-\delta)(N-1),\qquad
 \Phi_{s_{j+1}}=\{X_i(s_{j+1}):i\ne v\}.
 \end{split}
\]
Thus $D_j$ requires the number of particles other than $v$ in each box
to be at least a fraction $1-\delta$ of its mean. Under this density
condition, we show that the coupling fails with very small probability
at any given trial.

\begin{lemma}[Poisson coupling]\label{lem:ctx-poisson}\label{app:ctx-coupling}
For every fixed $q>0$, choose $R,H$ sufficiently large. For sufficiently
large $N$, $\Phi_{s_{j+1}}$ can be coupled to a process $\Sigma_j$ whose
conditional law given $\mathcal F_{s_j}$ is Poisson with intensity
$\nu_N\mu$ on $W_j$, such that
\begin{equation}\label{eq:ctx-poisson-error}
 \PP(D_j\cap\{\Sigma_j\not\subseteq\Phi_{s_{j+1}}\}
       \mid\mathcal F_{s_j})
 \le e^{-qL}\mathbf1_{D_j}.
\end{equation}
\end{lemma}
The proof is given after Corollary~\ref{cor:broadcast-expectations}.
The condition $D_j$ is essential for the inclusion estimate. We first
show that it holds at sufficiently many timestamps.

\begin{lemma}[Particle counts]\label{lem:ctx-counts}
For fixed $D,q>0$, choose $H$ sufficiently large. For
$1\le k\le D\log N$, define
\[
 \mathcal D_k=\left\{\sum_{j<k}\mathbf1_{D_j}\ge 3k/4\right\}.
\]
Then
\begin{equation}\label{eq:ctx-counts}
 \PP(\mathcal D_k^c)\le Ce^{-qkL}.
\end{equation}
\end{lemma}

\begin{proof}[Proof of Lemma~\ref{lem:ctx-counts}]
Condition on the entire trajectory $X_v(\cdot)$, making all the boxes deterministic.
Select $0\le j_1<\cdots<j_m<k$ and one box $Q_a\in\mathcal Q_{j_a}$ at each selected time. For each other particle set $Z_w=\sum_{a=1}^m\mathbf1_{\{X_w(s_{j_a})\in Q_a\}}$, and write
\(S=\sum_{w\in[N]\setminus\{v\}}Z_w\), \(m_S=\EE S\asymp mL^d\).
Write $I_a=\mathbf1_{\{X_w(s_{j_a})\in Q_a\}}$ for one particle.
For $a<b$, condition on its position at $s_{j_a}$. The time gap is
$(j_b-j_a)\Delta$, and the target box has volume at most $C(rL)^d$.
The heat-kernel upper bound gives
\[
 \EE[I_aI_b]
 \le\EE I_a\, C(rL)^d((j_b-j_a)\Delta)^{-d/2}
 \le CH^{-d/2}(j_b-j_a)^{-d/2}\EE I_a.
\]
For fixed $a$, the positive integers $j_b-j_a$ are distinct.
Expand $Z_w^2=\sum_a I_a+2\sum_{a<b}I_aI_b$ and sum the bound over
these gaps. It follows that
\[
 \EE Z_w^2\le R_k\EE Z_w,\qquad
 R_k=1+CH^{-d/2}\sum_{\ell=1}^k\ell^{-d/2}
 \le\begin{cases}1+CH^{-1}\log(2+k),&d=2,\\1+CH^{-d/2},&d\ge3.\end{cases}
\]
We first bound the probability that the total count $S$ is too small.
For $z\ge0$, $e^{-\theta z}\le1-\theta z+\theta^2z^2/2$.
Use the second-moment bound for each $Z_w$ and then $1+u\le e^u$:
\[
 \EE e^{-\theta Z_w}
 \le\exp\{(-\theta+\theta^2R_k/2)\EE Z_w\}.
\]
The variables $Z_w$ are independent across particles, conditional on
the source trajectory. Multiplying their bounds and applying Markov's
inequality to $e^{-\theta S}$ yields
\[
 \begin{aligned}
 \PP(S\le(1-\delta)m_S)
 &\le e^{\theta(1-\delta)m_S}\EE e^{-\theta S}\\
 &\le\exp\{(-\theta\delta+\theta^2R_k/2)m_S\}.
 \end{aligned}
\]
Taking $\theta=\delta/R_k$ makes this at most
$\exp\{-\delta^2m_S/(2R_k)\}\le\exp\{-c_\delta mL^d/R_k\}$.
For $k\le D\log N$, we have $\log(2+k)\le C_DL$. Given any fixed
$q_*>0$, choose $H$ large when $d=2$, then $N$ large. The displayed
bound on $R_k$ gives $c_\delta L^d/R_k\ge q_*L$, so the preceding
probability is at most $e^{-q_*mL}$.

Now suppose fewer than $3k/4$ events $D_j$ hold. There are then
$m=\lfloor k/4\rfloor+1$ failed timestamps, with a box containing too few
particles at each. Summing these deficient counts gives
$S\le(1-\delta)m_S$. There are $\binom{k}{m}$ choices of timestamps
and at most $e^{C_{\rm box}Lm}$ choices of boxes. A union bound gives
\[
 \PP\left(\sum_{j<k}\mathbf1_{D_j}<3k/4\right)
 \le\binom{k}{m}e^{C_{\rm box}Lm-q_*Lm}
 \le e^{k\log2-(q_*-C_{\rm box})Lm}\le Ce^{-qkL}
\]
for sufficiently large $q_*$. Since this upper bound is uniform over all
trajectories, we can remove the conditioning on $X_v(\cdot)$ to complete
the proof.
\end{proof}

On $\mathcal D_k$, at least $3k/4$ trials have the particle counts needed
for the coupling. We now estimate the contact probability at each such
trial and then combine the trials.

\begin{lemma}[A remaining particle reaches the informed giant]\label{lem:remaining-particle}
For every fixed $D>0$, there exist $c,C>0$ such that, for every particle
$v$ and $1\le k\le D\log N$ with $s_k\le T$,
\[
 \PP(\mathcal A_{t_b}\cap\{v\notin\mathcal I(s_k)\})\le Ce^{-ck}.
\]
\end{lemma}
\begin{proof}\label{app:ctx-particle-comparisons}
Write
\[
 \widehat\CC_{j,B}=\CC_1(\Sigma_j,B_j),\qquad
 \widehat\CC_{j,W}=\CC_1(\Sigma_j,W_j),\qquad
 U_j=B_j\cap\bigcup_{z\in\widehat\CC_{j,B}}B_r(z).
\]
At each trial $j$, Lemma~\ref{lem:main-local}(iii) and
Lemma~\ref{lem:main-heat} give the following probability of contact
with the largest component of the Poisson configuration in $B_j$:
\begin{equation}\label{eq:ctx-volume-error}
 \PP\bigl(X_v(s_{j+1})\in U_j\mid\mathcal F_{s_j}\bigr)
 \ge p_0\bigl(1-Ce^{-c\sqrt H L}\bigr),
\end{equation}
where $p_0>0$ is independent of $N$ and $j$. Conditional on
$\mathcal F_{s_j}$, the starting position $X_v(s_j)$ is fixed, so the
endpoint $X_v(s_{j+1})$ is not uniformly distributed. The heat kernel
bounds its probability of reaching the region $U_j$, regardless of where
that region lies within $B_j$. Since $B_j$ has coordinate side
$\sqrt\Delta$ and is centered at $X_v(s_j)$, Lemmas~\ref{lem:uniform-coordinates}
and~\ref{lem:main-heat} give
\[
 \mu(B_j)\asymp\Delta^{d/2},\qquad
 \inf_{y\in B_j}h_\Delta(X_v(s_j),y)\ge c\Delta^{-d/2}.
\]
Lemma~\ref{lem:main-local}(iii), at the reduced Poisson intensity, gives
\[
 \PP\bigl(\mu(U_j)\ge c_{\rm vol}\mu(B_j)
                 \mid\mathcal F_{s_j}\bigr)
 \ge1-Ce^{-c\sqrt H L}.
\]
Conditional on $\mathcal F_{s_j}$, the Poisson process $\Sigma_j$ is
independent of the motion of $v$ during the trial. Hence the endpoint
contact probability is
\[
 \begin{aligned}
 \PP\bigl(X_v(s_{j+1})\in U_j\mid\mathcal F_{s_j}\bigr)
 &=\EE\left[\int_{U_j}h_\Delta(X_v(s_j),y)\,\dif\mu(y)
                   \,\middle|\,\mathcal F_{s_j}\right]\\
 &\ge c\Delta^{-d/2}\,c_{\rm vol}\mu(B_j)
                      \bigl(1-Ce^{-c\sqrt H L}\bigr)\\
 &\ge p_0\bigl(1-Ce^{-c\sqrt H L}\bigr).
 \end{aligned}
\]
Thus $v$ has a fixed positive probability of ending the trial within
distance $r$ of the small-box component. It remains to put that
component inside the actual global giant.

Next, Lemma~\ref{lem:main-local}(ii) gives
\begin{equation}\label{eq:ctx-inclusion-error}
 \PP\bigl(\widehat\CC_{j,B}\subseteq\widehat\CC_{j,W},\
       |\widehat\CC_{j,W}|\ge c_*N\mu(W_j)
          \mid\mathcal F_{s_j}\bigr)
 \ge1-Ce^{-c\sqrt H L}.
\end{equation}
We enlarge the box from $B_j$ to $W_j$ and follow its largest component.
All boxes here use the chart defining $W_j$. Starting from $B_j$,
double the side of a cube centered at $X_v(s_j)$ until its side is
between $a/2$ and $a$. These cubes stay inside $W_j$: the coordinates
of $X_v(s_j)$ have Euclidean norm at most $a$, whereas $W_j$ has
coordinate half-side $2a$. Append $W_j$ as the final cube.
The last coordinate side ratio is at most eight, and every earlier
ratio is two. Uniform volume comparison therefore bounds every
successive volume ratio by a fixed $K_{\rm vol}$. With
$\theta=\pDim((1-\varepsilon)^2(1-\delta)\lambda)>0$, choose
$\eta>0$ so that $\theta-\eta>K_{\rm vol}\eta$.
For successive cubes $A\subset A'$, the size bounds give, on their
joint event,
\[
 |\CC_1(\Sigma_j,A)|\ge(\theta-\eta)\nu_N\mu(A)
 >\eta\nu_N\mu(A')\ge|\CC_2(\Sigma_j,A')|.
\]
The component in $A$ stays connected when vertices in $A'\setminus A$
are added. Its containing component cannot be a competing component
of $A'$, by this strict inequality. It must therefore lie in
$\CC_1(\Sigma_j,A')$. Apply this argument successively along the cubes.
The total failure probability is at most
$\sum_{\ell\ge0}Ce^{-c2^\ell\sqrt H L}\le Ce^{-c\sqrt H L}$.

The component in $W_j$ is large enough that it cannot belong to a
non-giant component of the actual graph. Specifically, for any fixed
$A>0$, Corollary~\ref{lem:static-global-giant} gives
\[
 \mathcal E_{\rm comp}=\bigcap_{j<k}
 \{|\CC_2(s_{j+1})|\le K_A(\log N)^d\},\qquad
 \PP(\mathcal E_{\rm comp}^c)\le CN^{-A},
\]
after a union bound over $k\le D\log N$ timestamps.
Choose $A_0$ large enough that $c_*N\mu(W_j)>K_A(\log N)^d$.
On $\mathcal E_{\rm comp}$, whenever the inclusion in
\eqref{eq:ctx-inclusion-error} and the Poisson coupling hold,
\[
 \widehat\CC_{j,B}\subseteq\widehat\CC_{j,W}\subseteq\CC_1(s_{j+1}).
\]
The bound $\PP(\mathcal E_{\rm comp}^c)\le CN^{-A}$ applies to all
$k$ trials together. We add it once, after estimating the probability
that every trial fails.

A trial succeeds when $v$ contacts the small-box component, that
component is a subset of the large-box component, and the coupling
places both in the actual graph. Together with the density condition,
these requirements define
\[
 J_j=D_j\cap\{X_v(s_{j+1})\in U_j\}
       \cap\{\Sigma_j\subseteq\Phi_{s_{j+1}}\}
       \cap\{\widehat\CC_{j,B}\subseteq\widehat\CC_{j,W},\
                  |\widehat\CC_{j,W}|\ge c_*N\mu(W_j)\}.
\]
On $D_j$, contact has the probability in \eqref{eq:ctx-volume-error}.
For this contact to fail to give $J_j$, either the component inclusion
or the coupling must fail. Subtracting their failure probabilities gives
\begin{equation}\label{eq:ctx-one-trial}
 \PP(J_j\mid\mathcal F_{s_j})
 \ge\left[p_0(1-Ce^{-c\sqrt H L})-Ce^{-c\sqrt H L}-e^{-qL}\right]
       \mathbf1_{D_j}
 \ge p\mathbf1_{D_j},
\end{equation}
where $p=p_0/2>0$ for large $N$.
On $\mathcal A_{t_b}\cap\mathcal E_{\rm comp}$, $J_j$ ensures that $v$
receives the message by $s_{j+1}$.

For the following iteration, include completed trials' auxiliary
Poisson variables in the history. The couplings are constructed
sequentially using fresh randomness, so the same one-trial bound holds
conditional on this enlarged history, still denoted $\mathcal F_{s_j}$.
Each trial satisfying $D_j$ therefore reduces the probability of
continued failure by a factor at most $1-p$, conditional on the past.
We count these trials explicitly: put
$F_m=\bigcap_{j<m}J_j^c$ and $M_m=\sum_{j<m}\mathbf1_{D_j}$, with
$F_0=\Omega$ and $M_0=0$. Since $D_j$ is known at time $s_j$,
\[
 \EE\left[\mathbf1_{F_{j+1}}(1-p)^{-M_{j+1}}
                \,\middle|\,\mathcal F_{s_j}\right]
 =\mathbf1_{F_j}(1-p)^{-M_j}
   \frac{\PP(J_j^c\mid\mathcal F_{s_j})}{(1-p)^{\mathbf1_{D_j}}}
 \le\mathbf1_{F_j}(1-p)^{-M_j}.
\]
Iteration gives $\EE[\mathbf1_{F_k}(1-p)^{-M_k}]\le1$.
On $\mathcal D_k$, $M_k\ge3k/4$, and hence
$\PP(F_k\cap\mathcal D_k)\le(1-p)^{3k/4}$.
Together with Lemma~\ref{lem:ctx-counts}, this yields
\begin{equation}\label{eq:ctx-particle-errors}
 \begin{aligned}
 \PP(\mathcal A_{t_b}\cap\{v\notin\mathcal I(s_k)\})
 &\le (1-p)^{3k/4}+Ce^{-qkL}+CN^{-A}\\
 &\le C_1e^{-c_1k}+CN^{-A}.
 \end{aligned}
\end{equation}
Choose $A\ge c_1D$. Since $k\le D\log N$, the last term is absorbed
into $Ce^{-c_1k}$, proving the lemma.
\end{proof}

Summing the particle bound and applying Markov's inequality give the following broadcast bounds.
\begin{corollary}[Broadcast times]\label{cor:brownian-almost}\label{thm:broadcast}\label{cor:brownian-complete}
For independent particles $X_i\in\mathcal S_0$ and an independent source
$X_0\in\mathcal S_0$, in the supercritical regime, for fixed $\alpha,b>0$,
with probability at least $1-C_{\alpha,b}(\log N)^{-b}$,
\[
 T_{\rm br}((\log N)^{-\alpha})\le C_{\alpha,b}r^2L^3,
 \qquad T_{\rm br}\le C_{\alpha,b}r^2\log N\,L^2.
\]
\end{corollary}
\begin{proof}
Summing Lemma~\ref{lem:remaining-particle} over the particles gives
\begin{equation}\label{eq:broadcast-tails}
 \PP(T_{\rm br}>t_b+k\Delta)\le\PP(\mathcal A_{t_b}^c)+CN e^{-ck}.
\end{equation}
For almost-full broadcast, count the particles still uninformed:
$Z_k=N-|\mathcal I(s_k)|$. Then
$\EE[\mathbf1_{\mathcal A_{t_b}}Z_k]\le CN e^{-ck}$, so Markov's inequality gives
\begin{equation}\label{eq:broadcast-fraction-tail}
 \PP(T_{\rm br}(\eta)>t_b+k\Delta)
 \le\PP(\mathcal A_{t_b}^c)+C\eta^{-1}e^{-ck},\qquad N^{-1}\le\eta<1.
\end{equation}

Choose $t_b=C_br^2L^3$ so that
$\PP(\mathcal A_{t_b}^c)\le C_b(\log N)^{-(b+1)}$, by
Lemma~\ref{lem:message-reaches-giant}. In
\eqref{eq:broadcast-fraction-tail}, take $\eta=(\log N)^{-\alpha}$
and $k=\lceil D_1L\rceil$, with $cD_1>\alpha+b+1$.
In \eqref{eq:broadcast-tails}, take $k=\lceil D_2\log N\rceil$,
with $cD_2>2$. Both failure probabilities are
$O((\log N)^{-(b+1)})$, and the respective times are
$O(r^2L^3)$ and $O(r^2\log N L^2)$. A union bound concludes the proof.
\end{proof}

\begin{corollary}[Expected broadcast times]\label{cor:broadcast-expectations}\label{app:broadcast-mean}
For independent particles $X_i\in\mathcal S_0$ and an independent source
$X_0\in\mathcal S_0$, in the supercritical regime, for every fixed $\alpha>0$,
\[
 \EE T_{\rm br}((\log N)^{-\alpha})=O(r^2L^3),\qquad
 \EE T_{\rm br}=O(r^2\log N L^2).
\]
\end{corollary}
\begin{proof}
The argument holds at every deterministic starting time $s\le1$, with
$\mathcal A_s=\{\CC_1(t)\subseteq\mathcal I(t)\text{ for all }t\in[s,T]\}$.
By the retention argument in Lemma~\ref{lem:message-reaches-giant},
$\PP(\mathcal A_s^c)\le E_N(s)+CN^{-A}$ for any fixed $A>0$.

Put $S=T_{\rm perc}$, $T_f=T_{\rm br}$ and
$T_a=T_{\rm br}((\log N)^{-\alpha})$.
We integrate the preceding bounds at deterministic starting times, rather
than restart at the random time $S$. The proof of
Lemma~\ref{lem:message-reaches-giant} bounds the probability that the giant
fails to remain informed after a deterministic $s$ by $\PP(S>s)+CN^{-A}$.
Thus, taking sufficiently many trials, for any fixed $A>1$,
\begin{equation}\label{eq:broadcast-mean-tail}
 \PP(T_f>s+C_Ar^2\log N L^2)\le\PP(S>s)+CN^{-A},\qquad
 0\le s\le1.
\end{equation}
Theorem~\ref{thm:percolation-time} gives $\EE S=O(r^2)$ and
$\PP(S>s_*)\le CN^{-A}$ for $s_*=C_Ar^2(\log N)^3L$.
Write $h_f=C_Ar^2\log N L^2$ and set $H_*=s_*+h_f=o(1)$.
For large $N$, every starting time used below is less than one.
The first $h_f$ units contribute at most $h_f$ to the truncated mean.
For the remaining times, put $u=s+h_f$ to obtain
\[
 \begin{aligned}
 \EE(T_f\wedge H_*)&=\int_0^{H_*}\PP(T_f>u)\,\dif u\\
 &\le h_f+\int_0^{s_*}\bigl(\PP(S>s)+CN^{-A}\bigr)\,\dif s
 \le h_f+\EE S+CH_*N^{-A}.
 \end{aligned}
\]
Evaluating the same tail inequality at $s=s_*$ also bounds the
probability of exceeding $H_*$. Thus
\[
 \EE(T_f\wedge H_*)\le C_Ar^2\log N L^2+\EE S+CH_*N^{-A},\qquad
 \PP(T_f>H_*)\le CN^{-A}.
\]
For $T_a$, fix $q>4$ and allow an additional time $C_{\alpha,q}r^2L^3$.
Equation~\eqref{eq:broadcast-fraction-tail}
at each deterministic start $s$ gives
\[
 \PP(T_a>s+C_{\alpha,q}r^2L^3)\le\PP(S>s)+C(\log N)^{-q}+CN^{-A}.
\]
Put $h_a=C_{\alpha,q}r^2L^3$. Split the integral at $h_a$ and
apply this bound with $s=u-h_a$ on $h_a\le u\le H_*$. It follows that
\[
 \begin{aligned}
 \EE(T_a\wedge H_*)&\le h_a+
 \int_0^{(H_*-h_a)_+}
 [\PP(S>s)+C(\log N)^{-q}+CN^{-A}]\,\dif s\\
 &\le h_a+\EE S+CH_*((\log N)^{-q}+N^{-A}).
 \end{aligned}
\]
It remains to control the waiting time beyond $H_*$. If broadcast is
incomplete, wait until every remaining particle meets the source directly.
Proposition~\ref{sub:prop:sde-upper} gives
\[
 \EE[(T_f-H_*)_+\mid\mathcal F_{H_*}]
 \le M_N\mathbf1_{\{T_f>H_*\}},\qquad M_N=Ca_d(r)\log N,
\]
where $a_2(r)=\log(1/r)$ and $a_d(r)=r^{2-d}$ for $d\ge3$.
Since $T_a\le T_f$, both remaining expectations are at most $CM_NN^{-A}$.
For $A>1$ and $Nr^d\to\lambda$,
\[
 \frac{M_NN^{-A}}{r^2}=
 \begin{cases}O(N^{1-A}(\log N)^2),&d=2,\\
 O(N^{1-A}\log N),&d\ge3,\end{cases}
 \qquad H_*(\log N)^{-q}=O(r^2(\log N)^{3-q}L).
\]
These terms are negligible, proving both assertions.
\end{proof}
Together, these probability and expectation bounds prove
Theorem~\ref{thm:brownian-broadcast}. The extension to
$X_0\in\mathcal I_K$ and interacting particles is proved in
Section~\ref{app:interacting-means}.

It remains to give the coupling construction used above.

\begin{proof}[Proof of Lemma~\ref{lem:ctx-poisson}]
We adapt the coupling in \cite[Proposition~5.1]{peres2013} to the
manifold heat kernel. Throughout, condition on $\mathcal F_{s_j}$ and
put $\rho=(1-\delta)(N-1)$. We construct auxiliary Poisson nodes, match
them to actual particles in the same small boxes, and couple their
endpoints. We then retain a subset of the matched endpoints to obtain
the required Poisson intensity on $W_j$.

Recall that $W_j$ is a coordinate cube of side $4a$, of order
$r\log N$. Subdivide it into boxes of side comparable to
$rL=r\log\log N$ and extend this grid into neighboring coordinate
cubes. These additional boxes supply particles that can enter $W_j$
during the trial. We extend far enough that every point outside the
resulting union is at distance at least $R\sqrt\Delta$ from $W_j$.
More precisely, in the orthonormal frame defining $W_j$, set
\[
 n=\left\lceil\frac{4a}{rL}\right\rceil,\qquad b=\frac{4a}{n},\qquad
 m=\left\lceil\frac{KR\sqrt\Delta}{b}\right\rceil,
\]
where $K$ is from Lemma~\ref{lem:uniform-coordinates}. Define
\[
 Q_{j,\mathbf k}=\exp_{p_j}\left(
 \prod_{\nu=1}^d[-2a+k_\nu b,-2a+(k_\nu+1)b)\right),\qquad
 \mathcal Q_j=\{Q_{j,\mathbf k}:\mathbf k\in\{-m,\ldots,n+m-1\}^d\}.
\]
The indices $\{0,\ldots,n-1\}^d$ give the subdivision of $W_j$.
The remaining indices give the surrounding boxes that supply particles
from outside $W_j$. The union of \emph{all}
these boxes is $V_j=\exp_{p_j}([-2a-mb,2a+mb)^d)$, up to boundaries.
For large $N$ it lies in one normal chart, and
$d(W_j,\mathcal M\setminus V_j)\ge R\sqrt\Delta$.
Also $b\asymp rL$, $\mu(Q)\asymp(rL)^d$, and
$|\mathcal Q_j|=(n+2m)^d\le e^{C_{\rm box}L}$.
All these boxes are chosen at $s_j$ and remain fixed during the trial.

Independently for each $Q\in\mathcal Q_j$, generate a count
$Y_Q\sim\operatorname{Poi}((1-\varepsilon)\rho\mu(Q))$ of auxiliary
nodes. Let $n_Q$ be the number of actual particles other than $v$ in
$Q$ at $s_j$. Whenever $Y_Q\le n_Q$, match the auxiliary nodes to
$Y_Q$ distinct particles in $Q$, using any fixed ordering. On $D_j$,
we have $n_Q\ge\rho\mu(Q)$, so all these matches are possible on
\[
 \mathcal B_j=\{Y_Q\le\rho\mu(Q)\text{ for every }Q\in\mathcal Q_j\}.
\]
The Poisson means are smaller than these thresholds by the fixed
factor $1-\varepsilon$. A Chernoff bound and a union bound give
\[
 \PP(\mathcal B_j^c\mid\mathcal F_{s_j})
 \le\sum_{Q\in\mathcal Q_j}e^{-c\rho\mu(Q)}
 \le e^{-qL}
\]
for sufficiently large $N$, since $\rho\mu(Q)\asymp L^d$ and $d\ge2$.

To couple endpoints, we need a density that works for every starting
position in the same box. For $y\in\mathcal M$, set
\[
 g_Q(y)=\inf_{z\in Q}h_\Delta(z,y),\qquad
 a_Q=\int_{\mathcal M}g_Q(y)\,\dif\mu(y)\in[0,1].
\]
Retain each auxiliary node from $Q$ independently with probability
$a_Q$, and give each retained node an endpoint with density
$g_Q/a_Q$ relative to $\mu$. For a matched pair, assign that same
endpoint to the actual particle when the auxiliary node is retained.
If it is not retained, assign the actual particle starting at $z\in Q$
an endpoint with density $(h_\Delta(z,\cdot)-g_Q)/(1-a_Q)$.
Zero-probability branches are omitted when $a_Q$ is $0$ or $1$.
The resulting density for the actual particle is exactly
\[
 a_Q\frac{g_Q}{a_Q}+(1-a_Q)\frac{h_\Delta(z,\cdot)-g_Q}{1-a_Q}
 =h_\Delta(z,\cdot).
\]
Use independent choices for distinct pairs. Unmatched particles, and
all actual particles in a box with $Y_Q>n_Q$, use their usual transition
laws. Conditional on every collection of counts $(Y_Q)_Q$, the actual
endpoints therefore have their original independent Brownian laws.
Sampling the intervening paths by Brownian bridges preserves the full
conditional law of the particle system.

Generate the retained auxiliary endpoints by the same rule even in
boxes where matching is impossible. Their union, denoted $\widetilde\Sigma_j$,
is consequently always a Poisson process, with intensity density
\[
 \widetilde\nu_j(y)=(1-\varepsilon)\rho
                   \sum_{Q\in\mathcal Q_j}\mu(Q)g_Q(y).
\]
This construction uses the fixed boxes and the heat kernel, not the
individual starting positions within each box. It also uses no motion
of $v$, so the auxiliary process is independent of that motion
conditional on $\mathcal F_{s_j}$.

It remains to bound this intensity from below on $W_j$.
There are two losses: Brownian paths starting outside $V_j$, and replacing
the heat kernel by its infimum in each box.
For the first, $d(y,\mathcal M\setminus V_j)\ge R\sqrt\Delta$.
The Gaussian upper bound and uniform volume comparison give
\[
 \begin{aligned}
 \int_{\mathcal M\setminus V_j}h_\Delta(z,y)\,\dif\mu(z)
 &\le C\Delta^{-d/2}\int_{d(z,y)\ge R\sqrt\Delta}
              e^{-c d(z,y)^2/\Delta}\,\dif\mu(z)\\
 &\le C\int_R^\infty (1+u)^{d-1}e^{-cu^2}\,\dif u
 \le Ce^{-c'R^2}.
 \end{aligned}
\]
The last constant in the exponent may be decreased to absorb the
polynomial factor.

For the second loss, join $z,z'\in Q$ by the image of their coordinate
line segment. It stays in $Q$ and has length at most $Cb$.
Every point $w$ on this curve satisfies $d(w,y)\ge d(z,y)-Cb$.
Since $b/\sqrt\Delta\le C/\sqrt H$, the gradient estimate implies
\[
 |h_\Delta(z,y)-h_\Delta(z',y)|
 \le Cb\Delta^{-(d+1)/2}e^{-d(z,y)^2/(C\Delta)}.
\]
Take the supremum over $z'\in Q$ on the left. This bounds
$h_\Delta(z,y)-g_Q(y)$ even when the infimum is not attained.
The boxes are disjoint up to null boundaries. Integrating over them gives
\[
 \begin{aligned}
 \sum_Q\int_Q(h_\Delta(z,y)-g_Q(y))\,\dif\mu(z)
 &\le Cb\Delta^{-(d+1)/2}
       \int_{\mathcal M}e^{-d(z,y)^2/(C\Delta)}\,\dif\mu(z)\\
 &\le Cb/\sqrt\Delta\le C/\sqrt H.
 \end{aligned}
\]
Since
$\int_{\mathcal M}h_\Delta(z,y)\,\dif\mu(z)=1$, choosing $R$ and then $H$
sufficiently large yields
\begin{equation}\label{eq:ctx-minorant}
 \sum_Q\mu(Q)g_Q(y)\ge1-Ce^{-cR^2}-C/\sqrt H\ge1-\varepsilon.
\end{equation}
Thus $\widetilde\nu_j(y)\ge(1-\varepsilon)^2\rho=\nu_N$ on $W_j$.
Keep each point of $\widetilde\Sigma_j\cap W_j$ independently with
probability $\nu_N/\widetilde\nu_j(y)$ at its location $y$. The resulting
process $\Sigma_j$ has conditional intensity $\nu_N\mu$ on $W_j$.

On $D_j\cap\mathcal B_j$, every retained auxiliary endpoint was
assigned to a distinct actual particle. Thinning preserves this
inclusion, so $\Sigma_j\subseteq\Phi_{s_{j+1}}$. Therefore
\[
 \PP(\{\Sigma_j\not\subseteq\Phi_{s_{j+1}}\}\cap D_j
                \mid\mathcal F_{s_j})
 \le\mathbf1_{D_j}\PP(\mathcal B_j^c\mid\mathcal F_{s_j})
 \le e^{-qL}\mathbf1_{D_j},
\]
which proves the claimed coupling estimate.
\end{proof}
\end{revision}

\begin{revision}
\subsection{Broadcast lower bound}
Broadcast cannot finish while a particle remains isolated. We show that,
with high probability, some particle stays in a small ball while all
others avoid a larger concentric ball for time of order $r^2\log N$.
The next lemma bounds from below the probability that a Brownian
particle starting in $B_{r/2}(z)$ stays in $B_r(z)$ throughout the
interval, and bounds from above the probability that a uniformly
initialized Brownian particle enters the larger ball $B_{4r}(z)$.
\begin{lemma}\label{lem:brownian-isolation-estimates}
For sufficiently small $r>0$ and $0<t\le1/2$, the following estimates
hold uniformly in $z\in\mathcal M$.
For one Brownian motion $Y$, uniformly in $z$,
\begin{align}
 \inf_{y\in B_{r/2}(z)}\PP_y(Y([0,t])\subset B_r(z))
 &\ge ce^{-Ct/r^2},\label{eq:isolation-confinement}\\
 N\PP_\mu(Y([0,t])\cap B_{4r}(z)\ne\varnothing)
 &\le C(1+t/r^2).\label{eq:isolation-hitting-mass}
\end{align}
\end{lemma}
\begin{proof}
For \eqref{eq:isolation-confinement}, work within the injectivity radius
and put $u(y)=d(z,y)^2/r^2$ and $f(y)=(1-u(y))^2$ on $B_r(z)$.
There $|\nabla u|^2=4u/r^2$ and
$\Delta_g u=2d/r^2+O(u)$, uniformly in $z$. The chain rule gives
\[
 \tfrac12\Delta_g f
 =|\nabla u|^2-(1-u)\Delta_g u
 =r^{-2}\bigl(4u-2d(1-u)\bigr)+O(u(1-u)).
\]
Choose a fixed $u_*<1$ with $4u_*-2d(1-u_*)>0$.
For $u\ge u_*$, the leading term is positive and dominates the
bounded error for small $r$. For $u\le u_*$, $f\ge(1-u_*)^2$
and the negative part of the display is at most $Cr^{-2}$.
Increasing $C$ therefore gives
$\tfrac12\Delta_g f\ge-Cr^{-2}f$ throughout the ball.

Let $\tau$ be the first exit from $B_r(z)$. Apply It\^o's formula to
$e^{C(s\wedge\tau)/r^2}f(Y(s\wedge\tau))$ and take expectations.
The drift is nonnegative, and the stopped stochastic integral has
mean zero. As $f=0$ at the boundary,
\[
 f(y)\le\EE_y[e^{C(t\wedge\tau)/r^2}f(Y(t\wedge\tau))]
 =e^{Ct/r^2}\EE_y[f(Y(t))\mathbf1_{\{\tau>t\}}]
 \le e^{Ct/r^2}\PP_y(\tau>t).
\]
On $B_{r/2}(z)$, $f\ge9/16$. This proves the first estimate.

For \eqref{eq:isolation-hitting-mass}, let $\sigma$ be the first
entrance into $B_{4r}(z)$. Choose a fixed $\delta_0\in(0,1)$ so small
that the displacement estimate gives
\[
 \PP\left(\sup_{0\le u\le\delta_0r^2}
 d(Y(\sigma+u),Y(\sigma))\le r\,\middle|\,\mathcal F_\sigma\right)
 \ge\tfrac12.
\]
On this event the path stays in $B_{5r}(z)$ for $\delta_0r^2$ units
after entrance. The strong Markov property consequently gives
\[
 \EE\left[\int_\sigma^{\sigma+r^2}
 \mathbf1_{B_{5r}(z)}(Y(u))\,\dif u\,\middle|\,\mathcal F_\sigma\right]
 \ge\delta_0r^2/2.
\]
When $\sigma\le t$, this occupation interval lies in $[0,t+r^2]$.
Under the stationary initial law, Fubini's theorem now implies
\[
 cr^2\PP_\mu(\sigma\le t)
 \le\EE_\mu\int_0^{t+r^2}\mathbf1_{B_{5r}(z)}(Y(u))\,\dif u
 =(t+r^2)\mu(B_{5r}(z)).
\]
Divide by $r^2$, multiply by $N$, and use $N\mu(B_{5r}(z))\le C$
to obtain the second estimate.

\end{proof}

\begin{lemma}[A particle isolated throughout an interval]\label{lem:persistent-isolation}
Assume \cref{ass:scaling,ass:brownian} and $X_0\in\mathcal I_K$.
There is $c_*>0$ such that, with $t_N=c_*r_N^2\log N$, for every
fixed $A>0$ and all sufficiently large $N$,
\begin{equation}\label{eq:persistent-isolation}
 \PP\left(\exists i\in[N]:\ 
 \inf_{0\le s\le t_N}\min_{j\in\{0,\ldots,N\}\setminus\{i\}}
 d(X_i(s),X_j(s))>2r_N\right)\ge1-N^{-A}.
\end{equation}
In particular, $\PP(T_{\rm br}\le t_N)\le N^{-A}$ and
$\EE T_{\rm br}\ge t_N(1-o(1))$.
\end{lemma}
\begin{proof}
Write $r=r_N$ and $t=c_*r^2\log N$. At a fixed location, we ask for
one particle to stay within distance $r$ and no other particle to come
within distance $4r$. The preceding lemma shows that this costs only
$e^{-O(t/r^2)}$. We show that these conditions hold at some location,
despite the dependence between locations. We use larger balls to group
particles by their initial positions. A local trial uses only particles
starting in its assigned larger ball. Entry by particles from outside
that ball is estimated separately at the end of the proof.

Put $\ell=H\sqrt{t\log N}$. Before sampling the particle paths, fix
a maximal collection of points $z_j$ separated by more than $2\ell$.
The balls $D_j=B_\ell(z_j)$ are disjoint. Their volumes are at least
$c\ell^d$, so there are at most $C\ell^{-d}$ of them.
Maximality makes the radius-$2\ell$ balls cover the manifold.
Their volumes are at most $C\ell^d$, which gives the matching lower
bound on the number of centers. Now condition on $X_0(0)$
and omit the balls whose centers lie within $2\ell$ of $X_0(0)$.
The disjoint radius-$\ell$ balls at omitted centers lie in
$B_{3\ell}(X_0(0))$. Comparing its volume with the lower bound
$c\ell^d$ for each ball shows that only a bounded number are omitted. We work directly with the $N$
independent particle paths in the remaining balls.

For each remaining ball, consider the condition that exactly one particle starts
in $B_{r/2}(z_j)$ and stays in $B_r(z_j)$ throughout $[0,t]$, and no
other particle starting in $D_j$ enters $B_{4r}(z_j)$ during that
interval. For one of the $N$ particles, let $a_j$ be the probability
of starting in $B_{r/2}(z_j)$ and staying in $B_r(z_j)$, and let $h_j$
be the probability of starting in $D_j$ and entering $B_{4r}(z_j)$.
A particle that stays in $B_r(z_j)$ also meets this latter condition.
Thus, by independence of
the particle paths and Lemma~\ref{lem:brownian-isolation-estimates},
\begin{equation}\label{eq:isolation-local-probability}
 \PP(\text{the stated condition holds at }z_j\mid X_0(0))
 =Na_j(1-h_j)^{N-1}\ge c e^{-C(1+t/r^2)}.
\end{equation}
Here $Na_j\ge c e^{-Ct/r^2}$ and $Nh_j\le C(1+t/r^2)$, so
$h_j\le1/2$ for large $N$ and $(1-h_j)^{N-1}\ge e^{-2Nh_j}$.

Let $Z$ count the balls for which this condition holds. Since
$\ell^{-d}\asymp H^{-d}c_*^{-d/2}N/(\log N)^d$, its conditional
mean satisfies
\[
 \EE[Z\mid X_0(0)]\ge
 c\,\frac{N^{1-Cc_*}}{(\log N)^d}.
\]
These conditions need not hold independently across balls. However,
replacing one particle's entire path can affect the condition only in
the ball where its old path started and the ball where its new path
starts. Consequently,
$Z$ changes by at most two. McDiarmid's bounded-differences inequality
therefore applies with $N$ coordinate bounds equal to two. In the bounded-differences inequality the sum of squared coordinate
bounds is $4N$. Taking the deviation to be $\EE[Z\mid X_0(0)]$ gives
an exponent $-\EE[Z\mid X_0(0)]^2/(2N)$.
Choose $c_*$ so that $Cc_*<1/4$. The magnitude of this exponent is at
least $cN^{1-2Cc_*}/(\log N)^{2d}\ge N^{1/3}$ for sufficiently large $N$.
Thus
\begin{equation}\label{eq:isolation-many-regions}
 \PP(Z=0\mid X_0(0))
 \le \exp\left\{-\frac{\EE[Z\mid X_0(0)]^2}{2N}\right\}
 \le e^{-N^{1/3}}
\end{equation}
for all sufficiently large $N$. These estimates are uniform in the
source's initial position.

It remains to show that no particle starting outside $D_j$, including
the source, enters $B_{4r}(z_j)$. Such a particle
must travel at least $\ell-4r\ge\ell/2$ from its initial position.
The same is true of the source, since the retained centers are at
least $2\ell$ from $X_0(0)$. By Lemma~\ref{lem:main-displacement},
and a union bound over at most $CN$ centers and $N+1$ particles,
\[
 \begin{gathered}
 \PP\left(\substack{\text{some }B_{4r}(z_j)\text{ is entered by a particle}\\
 \text{starting outside }D_j\text{ or by the source}}\right)
 \\ \le CN^2e^{-c\ell^2/t}\le CN^{2-cH^2}.
 \end{gathered}
\]
This estimate controls entry into the smaller balls, not confinement
of all particles. If no such entry occurs and $Z>0$, a ball satisfying
the stated condition supplies a particle whose distance from every
other particle exceeds $3r$ throughout $[0,t]$. For each prescribed $A>0$, choose $H$ large.
The probability that no such particle exists is then at most
\[
 e^{-N^{1/3}}+CN^{2-cH^2}\le N^{-A}.
\]
This particle remains uninformed, proving both broadcast bounds.
\end{proof}

\end{revision}

\section{Transfer to the interacting system}\label{sec:measure-change}\label{app:measure-change}\label{sec:kd-transfer}
\begin{revision}
\begin{revision}
We now use Section~4 to study particles with bounded, possibly
history-dependent drifts. Couple each interacting particle to a Brownian
particle using the same initial position and Brownian motion. Over a short
interval the two particles stay close, so a small change in connection
radius lets us compare their graphs and the passage of information.

Couple $X_1,\ldots,X_N\in\mathcal S_B$ to $Y_1,\ldots,Y_N$ by
\[
 \dif Y_i=P_{Y_i}\,\dif W_i+\tfrac12H(Y_i)\,\dif t,\qquad Y_i(0)=X_i(0).
\]
For $X_0\in\mathcal I_K$, set $Y_0=X_0$.
When $X_0\in\mathcal S_B$, we may also couple $X_0$ to
$Y_0\in\mathcal S_0$ to obtain the sharper estimates.
Write $B_*=B$ in both cases.
The coupled Brownian particles are independent. In the first case they
are also independent of the source.
\begin{proposition}\label{prop:synchronous}\label{prop:kd-synchronous}
There exist $c_0,c_1>0$, depending only on $\mathcal M$ and its fixed
embedding, such that, for every fixed $A\ge1$, all sufficiently large $N$,
and $0<T\le(A\log N)^{-1}$,
\[
 \PP\left(\max_i\sup_{t\le T}d(X_i(t),Y_i(t))
 >c_0B_*T e^{c_1T}\right)\le3N^{-A}.
\]
\end{proposition}
\begin{proof}
The smooth functions $P$ and $H/2$ are Lipschitz on the fixed compact
embedded manifold. Also $d(x,y)\le C_0|x-y|$, as established in the
proof of Lemma~\ref{lem:main-displacement}.
For one pair put $Z=X-Y$, $A=P_X-P_Y$, and
$F=(H(X)-H(Y))/2$. Its difference equation is
\[
 \dif Z=A\,\dif W+(F+\beta)\,\dif t,
 \qquad \|A\|_{\rm HS}+|F|\le C|Z|,\quad |\beta|\le B_*.
\]
Here $\beta$ may depend on the entire past. No regularity of $\beta$
as a function of the positions is needed.

Set $U=|Z|^2$. It\^o's formula and the preceding bounds give
\[
 \begin{aligned}
 \dif U&=2Z^{\mathsf T}A\,\dif W+
 (2Z\cdot F+2Z\cdot\beta+\|A\|_{\rm HS}^2)\,\dif t,\\
 2Z\cdot F+2Z\cdot\beta+\|A\|_{\rm HS}^2
 &\le CU+2B_*\sqrt U,\qquad
 \dif\langle U\rangle_t=4|A^{\mathsf T}Z|^2\,\dif t.
 \end{aligned}
\]
To avoid the derivative of the square root at zero, fix $\delta>0$
and let $R_\delta=\sqrt{U+\delta^2}$. A second application of It\^o's
formula gives
\begin{equation}\label{eq:coupled-squared-distance}
 \dif R_\delta=R_\delta q_\delta\cdot\dif W+g_\delta\,\dif t,
 \qquad q_\delta=\frac{A^{\mathsf T}Z}{U+\delta^2},
 \quad |q_\delta|\le C,\quad g_\delta\le CR_\delta+B_*.
\end{equation}
Indeed, the second derivative of the square root contributes
$-|A^{\mathsf T}Z|^2/(2R_\delta^3)$ to the drift. This term is
nonpositive. The other terms are at most
$CU/(2R_\delta)+B_*\sqrt U/R_\delta\le CR_\delta+B_*$.

Put $M_\delta(t)=\int_0^t q_\delta\cdot\dif W$ and
$E_\delta(t)=\exp\{Ct+M_\delta(t)-\langle M_\delta\rangle_t/2\}$.
The integrating-factor formula applied to $R_\delta/E_\delta$
cancels the stochastic terms. Since $R_\delta(0)=\delta$, it gives
\[
 R_\delta(t)\le\delta E_\delta(t)
 +B_*\int_0^t\frac{E_\delta(t)}{E_\delta(s)}\,\dif s
 \le(\delta+B_*T)e^{CT+2\sup_{u\le T}|M_\delta(u)|}.
\]
For the last inequality, the quadratic-variation increment in the
ratio is nonnegative and has a minus sign in the exponential.

The bound on $q_\delta$ gives $\langle M_\delta\rangle_T\le C^2T$.
The exponential martingale inequality therefore implies
\[
 \PP(\sup_{u\le T}|M_\delta(u)|>v)
 \le2\exp\{-v^2/(2C^2T)\}.
\]
Take $v=C\sqrt{2(A+2)T\log(2N+2)}$ and sum over at most $N+1$
pairs. The exceptional probability is at most $N^{-A}$ for large $N$,
uniformly in $\delta$. Outside it, the ambient separation is bounded by
$(\delta+B_*T)\exp\{CT+C'\sqrt{(A+2)T\log(2N+2)}\}$.
Since $A\ge1$ and $T\le(A\log N)^{-1}$, the square-root term is
bounded by a constant independent of $A$ and $N$.

Multiply by $C_0$ to convert to geodesic distance. For any fixed positive
excess above the resulting threshold with $\delta=0$, choose $\delta$
small enough that its deterministic contribution is below that excess.
The same probability bound then holds for exceeding this larger threshold.
Let the excess decrease to zero. Increasing the deterministic constant
slightly, if necessary, gives the asserted bound with $3N^{-A}$.
\end{proof}

\end{revision}

We next choose the time horizon so that the displacement is small
compared with the connection radius. \reviewblue{For $\lambda\ne\lambdaCrit$,
choose $\epsilon>0$ sufficiently small that the perturbed intensities
$(1\pm\epsilon)^d\lambda$ remain on the same side of $\lambdaCrit$
as $\lambda$.} Put $r_\pm=(1\pm\epsilon)r$,
and take $T=c_{\rm time}r$, where $c_0B_*c_{\rm time}<\epsilon/4$.
Since $r\log N\to0$, the restriction in Proposition~\ref{prop:synchronous}
holds for large $N$, and $c_0B_*T e^{c_1T}<\epsilon r/2$.
Define the event
\[
 \mathcal E_N=\left\{\max_i\sup_{t\le T}d(X_i(t),Y_i(t))
 \le\epsilon r/2\right\},
 \qquad \PP(\mathcal E_N)\ge1-3N^{-A}.
\]
For $Z=X,Y$, let $G_N^Z(t,\rho)$ join $i$ and $j$ whenever
$d(Z_i(t),Z_j(t))\le\rho$. On $\mathcal E_N$, \reviewblue{edge lengths} differ
by at most $\epsilon r$, so, simultaneously for all $t\le T$,
\begin{equation}\label{eq:transfer-graphs}
 G_N^Y(t,r_-)\subseteq G_N^X(t,r)\subseteq G_N^Y(t,r_+).
\end{equation}
These inclusions let us transfer the Brownian estimates below.

\subsection{\reviewblue{Component sizes}}
\reviewblue{Suppose first that $\lambda>\lambdaCrit$.}
On the comparison event, the reduced-radius Brownian giant is connected
in the interacting graph. It has at least $(\theta-\eta)N$ particles,
where $\theta=\pDim(\lambda)>0$. Every competing component of the
enlarged-radius Brownian graph has only polylogarithmically many particles.
Thus this connected set lies in its giant as well.
An interacting component disjoint from the reduced-radius giant either
lies outside the enlarged-radius giant or uses only the additional
particles in that giant. Its size is at most
\[
 \max\{ |\CC_2^{Y,r_+}(t)|,
 |\CC_1^{Y,r_+}(t)|-|\CC_1^{Y,r_-}(t)|\}.
\]
Choose the radius perturbation and size tolerances so this is less than
$(\theta-\eta)N$, using continuity of $\pDim$.
The component containing the reduced-radius giant is therefore the
largest interacting component. Proposition~\ref{prop:dynamic-giant}
makes these comparisons simultaneous in time, and yields
\begin{equation}\label{eq:transfer-giant}
 \CC_1^{Y,r_-}(t)\subseteq\CC_1^{X,r}(t)
 \subseteq\CC_1^{Y,r_+}(t),\qquad 0\le t\le T.
\end{equation}
\reviewblue{The Brownian estimates at $r_-$ and $r_+$ give the
supercritical part of Theorem~\ref{thm:drift-giant} by taking
$\epsilon$ sufficiently small.}
The proof of Proposition~\ref{prop:dynamic-giant} supplies, on each
timestamp interval, a fixed reduced-radius Brownian component contained
in the interacting giant throughout that interval. If the interacting
giant is informed at any time in the interval, this component is informed
and carries the message to its right endpoint. The persistent component
for the next interval is then informed as well. The induction used in
Lemma~\ref{lem:message-reaches-giant} proves interacting retention up to $T$.

\begin{revision}
If $\lambda<\lambdaCrit$, choose $\epsilon$ so that
$(1+\epsilon)^d\lambda<\lambdaCrit$.
Every component of $G_N^X(t,r)$ is contained in a component of
$G_N^Y(t,r_+)$ by \eqref{eq:transfer-graphs}. The subcritical part of
Proposition~\ref{prop:dynamic-giant} therefore gives, simultaneously
for $0\le t\le c_{\mathrm{time}}r$,
\[
 |\CC_2^{X,r}(t)|\le |\CC_1^{X,r}(t)|
 \le |\CC_1^{Y,r_+}(t)|\le K\log N.
\]
Since $\pDim(\lambda)=0$ and $\log N/N\to0$, this also gives
the concentration bound in \eqref{eq:main-drift-geometry} for large $N$.
Choosing the error exponent $A>b$ and combining the coupling and
Brownian events proves the subcritical part of
Theorem~\ref{thm:drift-giant} with failure probability at most $N^{-b}$.
\end{revision}

\subsection{Detection time}\label{sec:transfer-detection}
For detection, no supercriticality assumption is needed. Apply
Proposition~\ref{prop:synchronous} with $r_\pm=(1\pm\epsilon)r$ and $T=c_{\mathrm{time}}r$.
On the event that all coupled pairs stay within $\epsilon r/2$,
$T_{\rm det}^{X}\le T_{\rm det}^{Y,r_-}$ whenever
$T_{\rm det}^{Y,r_-}\le T$. Consequently, for $r^2\le t\le T$,
\[
 \PP(T_{\rm det}^{X}>t)
 \le\PP(T_{\rm det}^{Y,r_-}>t)+\PP(\mathcal E_N^c)
 \le e^{-c\Phi_d(t/r^2)}+CN^{-A}.
\]
Here $r_-\asymp r$ allows the fixed radius factor to be absorbed into
$c$. This is \eqref{eq:main-detection} on the comparison interval.
At $T=c_{\mathrm{time}}r$, its exponential term is smaller than every fixed power
of $N^{-1}$. Monotonicity therefore extends the bound to $T\le t\le1$.

Integrating up to $T$ gives $\EE(T_{\rm det}^{X}\wedge T)=O(r^2)$.
If detection has not occurred by $T$, waiting for any one fixed other particle
to meet $X_0$ gives a conditional remaining mean at most \reviewblue{$Ca_d(r)$ by Lemma~\ref{sub:lem:sde-restart}}. The precise expectation decomposition is
\[
 \EE T_{\rm det}^{X}
 =\EE(T_{\rm det}^{X}\wedge T)
 +\EE\left[\mathbf1_{\{T_{\rm det}^{X}>T\}}
 \EE[T_{\rm det}^{X}-T\mid\mathcal F_T]\right].
\]
The second term is at most $Ca_d(r)\PP(T_{\rm det}^{X}>T)
\le Ca_d(r)N^{-A}=o(r^2)$ on choosing $A>1$.
For $d\ge3$, the ratio to $r^2$ is $O(N^{1-A})$.
For $d=2$, it is $O(N^{1-A}\log N)$.
For the lower bound, the Brownian isolation event from
Section~\ref{sec:detection}, at radius $r_+$, has probability bounded
away from zero for a time $kr^2$. On the same coupling event it prevents
interacting detection as well. If $F$ denotes that Brownian isolation event, then
$\PP(F\cap\mathcal E_N)\ge\PP(F)-\PP(\mathcal E_N^c)\ge c/2$
for large $N$. Hence $\EE T_{\rm det}^{X}\ge kr^2c/2$,
proving \cref{thm:detection}.

\subsection{Percolation time}\label{app:general-tails}
\reviewblue{Set $Y_0=X_0$, either for a fixed continuous source
path or for a source in $\mathcal I_K$,}
and let $T_{\rm perc}^{Y,r_-}$ be its first contact with
$\CC_1^{Y,r_-}$. On $\mathcal E_N$ and the geometric event giving
\eqref{eq:transfer-giant}, for every $s\le T$,
\[
\begin{aligned}
 j\in\CC_1^{Y,r_-}(s),\quad d(Y_0(s),Y_j(s))\le r_-
 &\ \Longrightarrow\ j\in\CC_1^{X,r}(s),
 d(X_0(s),X_j(s))&\le r_-+\epsilon r=r,
\end{aligned}
\]
where the component inclusion follows from \eqref{eq:transfer-giant}.
Thus $T_{\rm perc}^{X}\le T_{\rm perc}^{Y,r_-}$ whenever
$T_{\rm perc}^{Y,r_-}\le T$, and
\begin{equation}\label{eq:transfer-percolation}
 \PP(T_{\rm perc}^X>t)\le\PP(T_{\rm perc}^{Y,r_-}>t)+CN^{-A},
 \qquad 0\le t\le T.
\end{equation}
\begin{revision}
Apply the upper tail estimate of Theorem~\ref{thm:percolation-time}
at radius $r_-\asymp r$ to the unchanged source $Y_0=X_0$.
This gives \cref{thm:drift-tails} uniformly over fixed continuous
source paths, and hence for $X_0\in\mathcal I_K$ by conditioning on its
path. No displacement estimate for the source is used in this transfer.
For $X_0\in\mathcal S_B$, couple the source to $Y_0\in\mathcal S_0$
as well. On the joint comparison event, if $Y_0$ is within $r_-$ of
a particle in the reduced-radius Brownian giant, the two displacement
errors increase that distance by at most $\epsilon r$. The corresponding
particle lies in the interacting giant, so the interacting source has
made contact by that time. With $u_b=C_br^2(\log\log N)^3$, this gives
\[
 \PP(T_{\rm perc}^{X}>u_b)
 \le\PP(T_{\rm perc}^{Y,r_-}>u_b)+CN^{-A}
 \le C_b(\log N)^{-b}+CN^{-A}.
\]
The time $u_b=o(r)$ lies inside the comparison interval. The last term
is smaller than $(\log N)^{-b}$ for large $N$, proving the assertion.
\end{revision}

\subsection{Broadcast time}\label{sec:transfer-broadcast}
\begin{revision}
On $\mathcal E_N$, every edge of the Brownian system at radius $r_-$
is present in the interacting system at radius $r$, at the same time.
Information can therefore follow every Brownian contact sequence in the
interacting system. Starting with the same informed source index,
\[
 \mathcal I^{Y,r_-}(t)\subseteq\mathcal I^{X,r}(t),\qquad 0\le t\le T.
\]
Consequently, for $\tau=T_{\rm br}$ or $T_{\rm br}(\eta)$,
\begin{equation}\label{eq:drift-broadcast-tails}
 \PP(\tau^X>t)\le\PP(\tau^{Y,r_-}>t)+3N^{-A},\qquad0\le t\le T.
\end{equation}
For $X_0\in\mathcal S_B$, Corollary~\ref{cor:brownian-almost} applies
to the jointly coupled system. Its time bounds are $o(r)$, so they lie
within the comparison interval and transfer through
\eqref{eq:drift-broadcast-tails}.

\label{proof:general-source-broadcast}
For $X_0\in\mathcal I_K$, first allow enough time for the source to
reach the Brownian giant. Theorem~\ref{thm:percolation-time} gives
\[
 \PP(T_{\rm perc}>t_0)\le C(\log N)^{-(b+2)},\qquad
 t_0=Dr^2L^3q_d(N),
\]
for sufficiently large $D$, where $L=\log\log N$,
$q_2(N)=\log(2+L)$ and $q_d(N)=1$ for $d\ge3$.
Once informed, the giant remains informed with high probability.

We can now use Lemma~\ref{lem:remaining-particle}. Its trials concern
an uninformed particle $x$ and the other particles, all of which are
Brownian in this system. The source is needed only to ensure that the
giant has received the information by the deterministic start $t_0$.
The Poisson coupling, particle-count estimate, and probability that $x$
contacts the informed giant do not use the source's subsequent motion.
Thus the proof applies with $X_0\in\mathcal I_K$, and the probability
that the giant is not informed throughout the trials is added separately.

More explicitly, let $\mathcal A_{t_0}$ require retention after $t_0$.
The preceding source bound and retention give
$\PP(\mathcal A_{t_0}^c)\le C(\log N)^{-(b+2)}+CN^{-A}$.
For $k$ trials, Lemma~\ref{lem:remaining-particle}, a union bound, and
Markov's inequality for the number still uninformed give
\[
 \begin{aligned}
 \PP(T_{\rm br}>t_0+k\Delta)&\le\PP(\mathcal A_{t_0}^c)+CN e^{-ck},\\
 \PP(T_{\rm br}(\eta)>t_0+k\Delta)&\le\PP(\mathcal A_{t_0}^c)+C\eta^{-1}e^{-ck}.
 \end{aligned}
\]
Take $\eta=(\log N)^{-\alpha}$. Starting at $t_0$, order $L$ trials suffice for almost-full broadcast,
and order $\log N$ trials suffice for full broadcast. Including the
initial waiting time gives the bounds
\[
 T_{\rm br}((\log N)^{-\alpha})\le Cr^2L^3q_d(N),\qquad
 T_{\rm br}\le Cr^2\log N L^2
\]
with the probabilities in Corollaries~\ref{thm:drift-complete}(i) and~\ref{cor:almost-full-broadcast}.
The initial waiting time is absorbed into the full-broadcast bound
because $Lq_d(N)=o(\log N)$. Both times are $o(r)$, so
\eqref{eq:drift-broadcast-tails} transfers the estimates to the interacting
system. Section~\ref{app:interacting-means} proves the expectation bounds
by integrating up to a deterministic cutoff and bounding the remaining
waiting time through direct contacts with $X_0$.

For the lower bound, Lemma~\ref{lem:persistent-isolation} gives a Brownian
particle $Y_i$ that remains more than $2r$ from all other Brownian
particles and $Y_0=X_0$ until $t_N=c_*r^2\log N$, with high probability.
Proposition~\ref{prop:synchronous} gives
\[
 \max_{i\in[N]}\sup_{s\le t_N}d(X_i(s),Y_i(s))
 \le c_0Bt_Ne^{c_1t_N}=o(r)
\]
except with probability $3N^{-A}$. Its time restriction holds because
$t_N\log N=c_*r^2(\log N)^2\to0$.
Thus $X_i$ remains more than $r$ from every other particle and the source,
and cannot receive the information by $t_N$. Applying the two estimates
with a sufficiently large $A$ gives the probability bound
\begin{equation}\label{eq:full-broadcast-lower}
 \PP(T_{\rm br}^X\le c_*r^2\log N)\le N^{-A},\qquad
 \EE T_{\rm br}^X\ge c_*r^2\log N\,(1-o(1)).
\end{equation}
This lower bound holds at every fixed positive density. For every $0\le\eta<1$, also $\EE T_{\rm br}(\eta)\ge\EE T_{\rm det}\ge cr_N^2$. The remaining
subcritical bounds are proved in Section~\ref{sec:subcritical-proof}.
\end{revision}

\end{revision}

\section{Subcritical propagation and direct contacts}\label{sec:subcritical-proof}
\reviewblue{For the subcritical lower bound in this section, the reference source belongs to $\mathcal S_0$. The transfer to the interacting system uses $X_0\in\mathcal S_B$. The direct-contact estimate below applies to the general class $\mathcal I_K$.} Information must pass through a succession of small components. We bound its progress over intervals of length \(h=\delta r^2\).
\begin{proposition}[Subcritical broadcast]\label{sub:prop:lower}
For the Brownian reference system \reviewblue{with $X_0\in\mathcal S_0$ and} \(\lambda<\lambdaCrit\),
\begin{equation}\label{sub:eq:lower}
 \PP(T_{\rm br}<c_0r)\le Ce^{-c_1/r}+Ce^{-c_1N}
\end{equation}
for constants \(c_0,c_1,C>0\) depending only on \(d,\lambda\).
\end{proposition}
Let \(x_0\) be the source's initial position. The following estimate contains the propagation argument.
\begin{lemma}[Propagation over short intervals]\label{sub:lem:propagation}
There are \(\delta,a,c>0\) and \(M\ge e\), independent of \(N\), such that, for \(h=\delta r^2\), \(k\ge1\), and \(0<R<\operatorname{diam}(\mathcal M)\),
\begin{equation}\label{sub:eq:main-propagation}
 \PP\left(\max_{i\in\mathcal I(kh)}d(X_i(kh),x_0)\ge R\right)
 \le e^{k\log M-aR/r}+Ce^{-cN}.
\end{equation}
\end{lemma}
Over one interval, enlarge each particle's radius-\(r/2\) ball by its maximum displacement. Every contact creates an intersection of these balls. Subcriticality bounds the exponential weight of the root component by a constant \(M\). We reveal the components reached in one interval while retaining a conditional Poisson description of the particles not yet examined. This allows the expected weight to increase by at most a factor \(M\) in each interval. After \(k\) intervals its expectation is at most \(M^k\). A particle at distance \(R\) contributes weight at least \(e^{aR/r}\), so Markov's inequality gives the displayed bound. The following argument supplies these steps, including the Poisson comparison.
\subsection{Proof of the propagation estimate}\label{app:cluster-detail}\label{app:subcritical-details}

Fix $\eta>0$ with $(1+\eta)\lambda<\lambdaCrit$ and put $\rho_N=(1+\eta)N$.
Over an interval $h=\delta r^2$, attach to each Poisson particle and an added root at $x$ the ball $B(X_j(0),r/2+D_j)$, where $D_j=\sup_{s\le h}d(X_j(s),X_j(0))$.
Every contact produces an intersection of these balls. We call this added particle the root. Write $\CC_x$ for its component in the graph joining particles whose attached balls intersect.
\begin{lemma}[Propagation in one interval]\label{sub:sec:brownian-cluster}\label{sub:lem:cluster}
For some $\delta,a>0$ and $M\ge e$, uniformly over Poisson intensities bounded by $\rho_N\mu$,
\begin{equation}\label{sub:eq:weighted-cluster}
\sup_x\EE\sum_{j\in\CC_x}e^{a d(X_j(h),x)/r}\le M.
\end{equation}
\end{lemma}
\begin{proof}
\smallskip\noindent\emph{A dominating radius law.}
\label{sub:eq:radius-law}
For a Brownian particle started at any point, Lemma~\ref{lem:main-displacement}
gives $\PP(D_j>r\sqrt\delta\,u)\le Ce^{-cu^2}$.
Choose a nonnegative random variable $W$ with tail
$\PP(W>u)=\min\{1,Ce^{-cu^2}\}$, increasing $C$ if necessary.
Then every attached radius is stochastically bounded by
$rR_\delta$, where $R_\delta=1/2+\sqrt\delta W$.
Conditional on the initial positions, the Brownian paths are independent.
We can therefore make these comparisons using independent copies of $W$,
also independent of the Poisson centers, by the quantile coupling.

Choose a small fixed $\varepsilon>0$ and a fixed intensity
$\bar\lambda>(1+\eta)\lambda$ so that
$\bar\lambda(1+\varepsilon)^d<\lambdaCrit$.
The Boolean model with intensity $\bar\lambda$ and constant radius
$(1+\varepsilon)/2$ is then subcritical.
As $\delta\downarrow0$, the laws of $(1+\varepsilon)R_\delta$
converge to this constant radius from above. They have a common
exponential tail and are dominated by the law at any fixed positive
$\delta_0$, which has all moments. The continuity result in
\cite[Proposition~2.2]{erhard2017} therefore keeps the model subcritical
for sufficiently small fixed $\delta$.
The exponential-tail estimate in \cite[Theorems~1.2 and~1.4]{duminil2020}
then bounds connection to distance $L$ by $Ce^{-cL}$ for this fixed
dominating model. We reserve a smaller fixed part of $\varepsilon$ for
the coordinate and covering comparisons below.

\smallskip\noindent\emph{Comparison inside a normal chart.}
Choose $\ell_0>0$ small enough that normal coordinates in
$B(x,2\ell_0)$ have metric and volume distortions within the chosen
fixed factors, uniformly in $x$. After scaling by $r^{-1}$, the
Poisson intensity density is at most
$(1+o(1))(1+\eta)\lambda$ times the volume-distortion factor.
Our choices make this smaller than $\bar\lambda$ for large $N$.
The metric comparison enlarges each radius by a fixed factor less
than $1+\varepsilon$. Thus ball intersections inside this chart are
dominated by those in the Euclidean model just described.

\label{sub:eq:huge-ball}
There are a Poisson number of ordinary particles and one added root.
Their radius tails and the first-moment bound for this count give
\[
 \PP(\text{some attached radius exceeds }\ell_0/8)
 \le C(1+\rho_N)e^{-c\ell_0^2/r^2}.
\]
On the complementary event, any chain followed from $x$ until it
first leaves $B(x,\ell_0/2)$ uses centers in the larger chart.
The Euclidean comparison is therefore valid for this stopped chain.

The added root has a random radius, so we also explain how to use the
Euclidean connection bound for it. At distance $L$ in rescaled units,
either the root radius exceeds $L/4$, or its component outside the root
connects a point in $B(0,L/4)$ to distance comparable to $L$.
The first alternative has probability at most $Ce^{-cL^2}$.
For the second, cover $B(0,L/4)$ by a fixed-mesh lattice with
$O((1+L)^d)$ sites. All radii are bounded below by a positive constant.
After the reserved arbitrarily small enlargement of radii, any point
in an occupied ball can be replaced by a nearby lattice site in the
same enlarged ball. Consequently the second alternative is contained
in a union of $O((1+L)^d)$ point-to-distance connection events.
The exponential connection bound gives
$C(1+L)^de^{-cL}\le C'e^{-c'L}$.

\smallskip\noindent\emph{Extent and total weight of the component.}
\label{sub:eq:cluster-tail}
Let $F$ be the greatest geodesic distance from $x$ attained by the
union of the balls in the root component. The preceding comparison,
including the oversized-ball error, gives
\[
 \PP(F>s)\le Ce^{-bs/r},\qquad r\le s\le\ell_0/4.
\]
If $s>\ell_0/4$, reaching distance $s$ first requires reaching
$\ell_0/4$. Hence the probability is at most $Ce^{-b\ell_0/(4r)}$.
Since $s\le\operatorname{diam}(\mathcal M)$, decreasing $b$ gives
the same bound $Ce^{-bs/r}$ on the entire distance range.
The oversized-ball error is also absorbed into this bound for large $N$,
because $N e^{-c/r^2}$ is smaller than $e^{-c'/r}$.

For $k\ge0$, let $Q_k$ count ordinary Poisson centers in
$B(x,(k+1)r)$. Uniform volume comparison gives
$\EE Q_k\le C(1+k)^d$. The Poisson second-moment formula gives
\[
 \EE(1+Q_k)^2=1+3\EE Q_k+(\EE Q_k)^2\le C(1+k)^{2d}.
\]
On $kr\le F<(k+1)r$, all component centers and final positions lie
in this ball. There are at most $1+Q_k$ particles including the root,
and their total exponential weight is at most
$(1+Q_k)e^{a(k+1)}$. Therefore, without assuming independence of
$Q_k$ and $F$, Cauchy--Schwarz gives
\[
 \begin{aligned}
 \EE\sum_{j\in\CC_x}e^{a d(X_j(h),x)/r}
 &\le\sum_{k\ge0}e^{a(k+1)}
       \EE[(1+Q_k)\mathbf1_{\{F\ge kr\}}]\\
 &\le C\sum_{k\ge0}(1+k)^d e^{a(k+1)-bk/2}<\infty
 \end{aligned}
\]
when $0<a<b/2$. Increasing the finite bound to at least $e$ defines $M$.
For an intensity measure smaller than $\rho_N\mu$, add independent
Poisson points to reach that intensity. Adding points only enlarges the
root component and its weight. The same bound therefore holds uniformly
over all the intensities in the statement.
\end{proof}

\paragraph{Bounding the particles that information can reach.}\label{sub:sec:brownian-propagation}
Let $\mathcal J_0$ contain only $X_0$, and put $x_0=X_0(0)$. At each interval include every ball component meeting $\mathcal J_k$, ignoring contact order, to obtain $\mathcal J_{k+1}$. This construction may include particles that are still uninformed in the original dynamics.
\label{sub:eq:containment}Then $\mathcal I(kh)\subseteq\mathcal J_k$ for $k\ge1$, with time-zero exchange included in the first update.
The exploration reveals the trajectories needed to identify these
components, as well as the absence of further trajectories in each
queried region of path space. It does not reveal all the remaining
particles or their total number. Let $\mathcal H_k$ record precisely
this information through $t_k=kh$, together with the source prefix.
The distinction matters: revealing the total Poisson count would destroy
the conditional Poisson property used in the next lemma.
\begin{lemma}[Particles outside $\mathcal J_k$]\label{sub:lem:exploration}
Given $\mathcal H_k$, the positions of particles outside $\mathcal J_k$ form a Poisson process of intensity at most $\rho_N\mu$. All particles have independent Brownian continuations from their current positions.
\end{lemma}
\begin{proof}
\smallskip\noindent\emph{The objects exposed by the exploration.}
Represent the particles other than $X_0$ by a Poisson process $\Pi_k$ of Brownian trajectories on $E_k=C([0,t_k],\Man)$, with intensity $\rho_NP_\mu^k$, where $P_\mu^k$ is Brownian trajectory law with uniform initial position, independently of $X_0$. Let $Z_k$ be the set of trajectories examined so far, starting with $Z_0=\varnothing$. For a trajectory through $t_{k+1}$, put
$b_k(\omega)=B(\omega(t_k),r/2+\sup_{t_k\le s\le t_{k+1}}d(\omega(s),\omega(t_k)))$.
\begin{revision}

Extend the finitely many particles in $\mathcal J_k$, including the source,
only through $t_{k+1}$ and call their path set $R_0$. Let
$\widehat Z_k$ be the inverse image of $Z_k$ under restriction to $[0,t_k]$.
For $n\ge0$ define the closed query region
\[
\begin{gathered}
 C_n=\{\omega:d(\omega(t_k),\xi(t_k))\le r+D_k(\omega)+D_k(\xi)
                 \text{ for some }\xi\in R_n\},\\
 D_k(\omega)=\sup_{t_k\le u\le t_{k+1}}d(\omega(u),\omega(t_k)).
\end{gathered}
\]
and set
\[
 R_{n+1}=R_n\cup\operatorname{supp}(\Pi_{k+1}|_{C_n\setminus\widehat Z_k}),
 \qquad Z_{k+1}=\widehat Z_k\cup\bigcup_{n\ge0}C_n.
\]
The query records the restriction of the Poisson measure to the entire
region, including the fact that no further points lie there. It does not
reveal the complement or its count. The ball-intersection criterion is
the displayed distance inequality because $\mathcal M$ is geodesic.
The distance and supremum functionals are continuous in the uniform path
metric, so each $C_n$ is closed. Starting from $Z_0=\varnothing$,
restriction has closed inverse images. The finite Poisson population
makes $R_n$, and then $C_n$, stabilize after finitely many additions.
Thus the final queried region is a finite union of closed regions,
and $Z_{k+1}$ is a random closed set. We do not assert that
$C_n\setminus\widehat Z_k$ is closed.

The discovered path set $R_n$ and the queried region $C_n$ have
different roles. The first contains actual particles. The second is a
set of all possible trajectories that would connect to those particles.
Querying it reveals both the particles present and the absence of any
others in that region. At a step with no new particle, $R_{n+1}=R_n$
and the same query is repeated, so the procedure has finished.

\smallskip\noindent\emph{Why the queried region is a stopping set.} Given any deterministic closed region
$F\subset E_{k+1}$, run the same exploration using only the restriction
of the configuration to $F$, and stop if a computed query is not
contained in $F$. Each query is a measurable function of previously
revealed paths. On $\{Z_{k+1}\subset F\}$ this restricted procedure
reconstructs every query and every discovered particle of the full
procedure. Conversely, if all its queries stay in $F$, no outside
particle can change the exploration. This proves the stopping-set measurability criterion, including the
previously examined inverse-image region. Equivalently, replacing the
point measure outside the final examined region by any other finite
configuration leaves every query, and hence the final region, unchanged.
This is the restriction identity (A.1) of the cited theorem. Closedness
is convenient here but is not a hypothesis of that general formulation. Conditional on the exposed source prefix, the Poisson
stopping-set theorem \cite[Appendix~A, Theorem~A.3]{last2023} applies.
Its conclusion is a conditional distributional statement: once the
queried region and the Poisson measure inside it are known, the points
outside form a Poisson process with the original intensity restricted
to that complement. At completed step $k+1$ this intensity is
$\rho_N\mathbf1_{E_{k+1}\setminus Z_{k+1}}P_\mu^{k+1}$.

\smallskip\noindent\emph{Positions and continuations at the next trial.}
Apply the same statement at step $k$, conditional on $\mathcal H_k$.
Mapping each unexamined path to its endpoint gives a Poisson process
on $\mathcal M$. For every Borel set $A$, its conditional intensity is
\[
 \Lambda_k(A)=\rho_N\int_{E_k\setminus Z_k}
  \mathbf1_{\{\omega(t_k)\in A\}}P_\mu^k(\dif\omega)
 \le\rho_N\mu(A).
\]
The last inequality uses stationarity:
$\int_{E_k}\mathbf1_{\{\omega(t_k)\in A\}}P_\mu^k(\dif\omega)=\mu(A)$.
Thus the residual positions need not be uniform, but their intensity
measure is bounded above by $\rho_N\mu$.

The stopping set depends only on prefixes through $t_k$. Marking these
remaining prefixes with their independent Brownian futures therefore
gives intensity $\Lambda_k(\dif x)P_x(\dif\omega_{\rm future})$.
The already exposed particles likewise have independent Brownian
continuations after $t_k$. No future after $t_k$ is revealed in
$\mathcal H_k$, and no conditioning on a fixed total Poisson count is used.

\end{revision}
\end{proof}

\begin{lemma}[Growth in one interval]\label{sub:lem:weight}
For $W_k=\sum_{i\in\mathcal J_k}e^{a d(X_i(kh),x_0)/r}$, one has $\EE(W_{k+1}\mid\mathcal H_k)\le MW_k$.
\end{lemma}
\begin{proof}
Fix $\mathcal H_k$. For $i\in\mathcal J_k$, let $\CC_i$ be the
ball component formed during the next interval using particle $i$ and
the particles outside $\mathcal J_k$. Every particle in
$\mathcal J_{k+1}$ belongs to at least one $\CC_i$.
Indeed, follow a ball-intersection path from $\mathcal J_k$ to that
particle and retain its suffix after the last vertex in $\mathcal J_k$.
Every remaining vertex is outside $\mathcal J_k$, so this suffix lies
in the component rooted at that last vertex.

For $j\in\CC_i$, the triangle inequality implies
\[
 e^{a d(X_j((k+1)h),x_0)/r}
 \le e^{a d(X_i(kh),x_0)/r}
       e^{a d(X_j((k+1)h),X_i(kh))/r}.
\]
Sum over $\CC_i$ and then over $i\in\mathcal J_k$. A particle may
be counted more than once, which only increases the sum. Hence
\[
 W_{k+1}\le\sum_{i\in\mathcal J_k}e^{a d(X_i(kh),x_0)/r}
       \sum_{j\in\CC_i}e^{a d(X_j((k+1)h),X_i(kh))/r}.
\]
Conditional on $\mathcal H_k$, Lemma~\ref{sub:lem:exploration}
gives a Poisson configuration of intensity at most $\rho_N\mu$
outside $\mathcal J_k$, with independent Brownian continuations.
The root also has an independent Brownian continuation.
Lemma~\ref{sub:lem:cluster} therefore bounds the conditional expectation
of each inner sum by $M$. The outer factor is determined by
$\mathcal H_k$. Taking conditional expectations proves
$\EE(W_{k+1}\mid\mathcal H_k)\le MW_k$.
No independence between the components $\CC_i$ is used.
\end{proof}
\begin{proof}[Proof of \cref{sub:lem:propagation}]
The initial weight is $W_0=1$. Taking expectations in
Lemma~\ref{sub:lem:weight} and iterating gives $\EE W_k\le M^k$.
If any particle in $\mathcal J_k$ is at distance at least $R$ from
$x_0$, its contribution to $W_k$ is at least $e^{aR/r}$.
Markov's inequality therefore gives
\begin{equation}\label{sub:eq:front}
\PP(\exists i\in\mathcal J_k:d(X_i(kh),x_0)\ge R)\le e^{k\log M-aR/r}.
\end{equation}
Take an infinite sequence of independent stationary Brownian paths,
independent of the source, and an independent
$Z\sim\operatorname{Poisson}((1+\eta)N)$.
Use the first $N$ paths for the original system and the first $Z$
for the Poisson system. A Chernoff bound gives $\PP(Z<N)\le e^{-cN}$.
On $Z\ge N$, every contact of the original system occurs at the same
time between the same paths in the Poisson system. Thus every
chronological information path is preserved. In particular, the original
informed set is contained in the Poisson informed set, which is contained
in $\mathcal J_k$. Add the count-failure probability to the preceding
bound to prove \cref{sub:lem:propagation}. 
\end{proof}

\begin{proof}[Proof of \cref{sub:prop:lower}]
Choose a fixed $R>0$ so small that
$q:=\sup_x\mu(B_R(x))<1$. Let $k=\lceil c_0r/h\rceil$.
Since $h=\delta r^2$,
\[
 k\log M-aR/r
 \le \frac{c_0\log M/\delta-aR}{r}+\log M.
\]
Take $c_0\log M/\delta<aR/2$. The right-hand side is at most
$-c/r$ for small $r$, after decreasing $c$.

Conditional on $x_0$, the ordinary particle positions at the deterministic
time $kh$ are independent with law $\mu$. Thus
\[
 \PP(X_i(kh)\in B_R(x_0)\text{ for all }i\in[N]\mid x_0)
 =\mu(B_R(x_0))^N\le q^N\le e^{-c'N}.
\]
If broadcast has completed by $c_0r\le kh$ and this event fails,
at least one informed particle at time $kh$ is outside $B_R(x_0)$.
Lemma~\ref{sub:lem:propagation} bounds the probability of the latter
event. Adding $q^N$ proves the assertion.
\end{proof}
For interacting particles, choose \(\epsilon>0\) with \((1+\epsilon)^d\lambda<\lambdaCrit\). Synchronous comparison transfers every interacting information path to the larger-radius Brownian graph up to time \(cr\). The same lower bound follows with an additional \(CN^{-A}\) error.

\begin{revision}

\subsection{Conditional smoothing and direct contacts}\label{sub:sec:sde-upper}
The source may have zero diffusion coefficient. We condition on its entire
independent path and use smoothing of one of the other particles.
Put $a_2(r)=\log(1/r)$ and $a_d(r)=r^{2-d}$ for $d\ge3$, with $0<r<e^{-1}$.

\begin{lemma}[Conditional smoothing]\label{lem:conditional-smoothing}
Let $Z$ have Brownian second-order part $\Delta_g/2$ on $\mathcal M$
and a progressively measurable tangent drift bounded by $B$.
For every finite stopping time $\sigma$, its conditional law at $\sigma+t$
has a density $q_{\sigma,t}$ relative to $\mu$ satisfying, almost surely,
\begin{align}
 q_{\sigma,t}(y)&\le Ct^{-d/2}
       \exp\{-d(Z_\sigma,y)^2/(Ct)\},&&0<t\le2,\label{eq:conditional-gaussian}\\
 q_{\sigma,t}(y)&\ge c,&&1\le t\le2.\label{eq:conditional-lower}
\end{align}
The constants are uniform in the past, the drift functional, and $N$.
\end{lemma}
\begin{proof}
\smallskip\noindent\emph{A forward equation for the conditional marginals.}
Fix a regular conditional law given $\mathcal F_\sigma$, outside a null
set, and write $x=Z_\sigma$. Under this law the process starts at the
fixed point $x$. Bounded-drift Girsanov gives absolute continuity with
respect to Brownian motion on each bounded time interval, so its
positive-time marginal has a density.
Disintegrate $\dif t\,\PP(\dif\omega\mid\mathcal F_\sigma)$ with
respect to $(t,Z_{\sigma+t})$ and define
\[
 \bar b(t,y)=\EE[\beta(\sigma+t)\mid Z_{\sigma+t}=y,\mathcal F_\sigma].
\]
This defines a jointly measurable tangent vector field up to sets of
zero time-marginal measure. Extend it measurably on those sets, retaining
$|\bar b|\le B$. For a smooth test function $f$, conditional It\^o's
formula gives
\[
 \EE f(Z_{\sigma+t})-f(x)
 =\int_0^t\EE\left[\tfrac12\Delta_g f(Z_{\sigma+u})
              +\bar b(u,Z_{\sigma+u})\cdot\nabla f(Z_{\sigma+u})\right]\dif u.
\]
Thus the conditional marginals solve, in the weak sense,
\[
 \partial_t p=\tfrac12\Delta_g p-\operatorname{div}_g(\bar b p),
 \qquad p_0=\delta_x.
\]
This equation describes the marginals only. It does not require the
original history-dependent process to be Markov.

\smallskip\noindent\emph{The kernel for the bounded measurable field.}
Temporarily regard $\bar b$ as a deterministic time-dependent field.
Bounded-drift Girsanov gives a weakly unique diffusion with this drift.
Its transition density $p(0,x;t,y)$ satisfies the heat-semigroup formula
\[
 p(0,x;t,y)=h_t(x,y)+\int_0^t\int_{\mathcal M}
 p(0,x;u,z)\bar b(u,z)\cdot\nabla_z h_{t-u}(z,y)\,\dif\mu(z)\,\dif u.
\]
The Gaussian and gradient bounds, with the heat kernel extended over
any fixed bounded time range by the semigroup property, imply for a
fixed sufficiently large $a>1$ that
\[
 h_t(x,y)\le C h_{at}(x,y),\qquad
 |\nabla_xh_t(x,y)|\le Ct^{-1/2}h_{at}(x,y),\qquad 0<t\le2.
\]
For the comparison, choose $a$ so that the exponent in the lower bound
for $h_{at}$ decays more slowly than the upper Gaussian exponent being
bounded. Constants handle the remaining times in the compact interval.

Iterate the integral formula. Its term with $j$ drift factors has
$j$ gradient kernels and one initial heat kernel. The spatial convolution
of their upper bounds is $h_{at}(x,y)$ by the semigroup identity.
The remaining time integral is
\[
 \int_{0<u_1<\cdots<u_j<t}
 (u_2-u_1)^{-1/2}\cdots(u_j-u_{j-1})^{-1/2}(t-u_j)^{-1/2}
 \,\dif u_1\cdots\dif u_j
 =\frac{\Gamma(1/2)^j t^{j/2}}{\Gamma(1+j/2)}.
\]
For $j=1$, the product before $(t-u_1)^{-1/2}$ is empty.
The identity follows by scaling by $t$ and applying the beta integral
successively. The initial time gap $u_1$ has exponent zero.
Consequently the absolute value of the $j$th term is at most
\[
 C(CB)^j\frac{\Gamma(1/2)^j t^{j/2}}{\Gamma(1+j/2)}h_{at}(x,y).
\]
The sum converges uniformly after division by $h_{at}$ for $0<t\le2$.
It bounds the kernel by $C_Bh_{at}$ and proves the Gaussian upper bound.

\smallskip\noindent\emph{A lower bound at times between one and two.}
For sufficiently small $t$, the sum of terms with $j\ge1$ is at most
$C_B\sqrt t\,h_{at}(x,y)$. If $d(x,y)\le\sqrt t$, the Brownian
lower bound is $h_t(x,y)\ge ct^{-d/2}$ and $h_{at}(x,y)\le Ct^{-d/2}$.
Choose $t_*>0$ so the error is at most half this lower bound whenever
$t\le t_*$. Then
\[
 p(s,x;s+t,y)\ge ct^{-d/2},\qquad
 d(x,y)\le\sqrt t,\quad 0<t\le t_*,
\]
uniformly in the starting time $s$, since the same argument applies
to every time translate of the field.

Choose a fixed integer $n$ large enough that $2/n\le t_*$ and
$\operatorname{diam}(\mathcal M)/n\le\tfrac12\sqrt{1/n}$.
For $1\le t\le2$, put $\tau=t/n$ and place $n+1$ equally spaced
points along a minimizing geodesic from $x$ to $y$.
In the Chapman--Kolmogorov integral, restrict the $n-1$ intermediate
positions to balls of radius $\sqrt\tau/8$ about these points.
Successive positions are within $\sqrt\tau$, so each transition
factor is at least $c\tau^{-d/2}$. Each intermediate ball has volume
at least $c'\tau^{d/2}$. Their product gives
\[
 p(s,x;s+t,y)\ge(c\tau^{-d/2})^n(c'\tau^{d/2})^{n-1}
 \ge c_*>0.
\]
All constants are fixed independently of the drift field and history.

\smallskip\noindent\emph{Identification with the original marginals.}
It remains to show that the weak forward equation has only one
probability solution. If $\nu_t$ is the difference of two solutions
with the same initial law, its heat-semigroup formula and the integrated
gradient estimate give
\[
 \|\nu_t\|_{\TV}\le CB\int_0^t(t-u)^{-1/2}\|\nu_u\|_{\TV}\,\dif u.
\]
For $0\le t\le\tau_0$, the right side is at most
$2CB\sqrt{\tau_0}\sup_{u\le\tau_0}\|\nu_u\|_{\TV}$.
Choose $2CB\sqrt{\tau_0}<1$ and take the supremum over $t$.
The supremum must be zero. Restart this argument at $\tau_0$ and
repeat finitely many times to cover $[0,2]$.
Thus the original conditional marginals coincide with the bounded-field
kernel just estimated. All constants depend only on $\mathcal M$ and $B$,
which proves the asserted uniformity. Related Euclidean estimates for
history-dependent drifts appear in \cite{taguchi2019}.
\end{proof}

\begin{lemma}[Contact with an independent source]\label{sub:lem:radial}\label{sub:lem:sde-restart}\label{app:pair-hitting}
Let $X_0\in\mathcal I_K$, and define
$\tau_i^s=\inf\{t\ge s:d(X_i(t),X_0(t))\le r\}$.
For every deterministic $s\ge0$, uniformly over initial positions and histories,
\begin{equation}\label{sub:eq:residual}
 \PP(\tau_i^s-s>t\mid\mathcal F_s)\le C e^{-ct/a_d(r)},\qquad
 \EE[\tau_i^s-s\mid\mathcal F_s]\le Ca_d(r).
\end{equation}
In particular, for the first contact time $\tau_i=\tau_i^0$,
$\EE[\tau_i-s\mid\mathcal F_s]\le Ca_d(r)$ on $\{\tau_i>s\}$.
\end{lemma}
\begin{proof}
Enlarge the filtration by the complete independent source path, writing
$\mathcal G_t=\mathcal F_t\vee\sigma(X_0(u):u\ge0)$, with the usual
augmentation. By the source assumption, the Brownian motions of the
other particles remain Brownian in this filtration and their drifts
remain adapted and bounded. Write $x_0(u)$ for the revealed path.
Lemma~\ref{lem:conditional-smoothing} applies to $X_i$ in this filtration.
For any $v$ and $0<u\le1$, uniformly in the known center $x_0(v+u)$,
\begin{equation}\label{eq:moving-ball-upper}
 \PP\{X_i(v+u)\in B_r(x_0(v+u))\mid\mathcal G_v\}
 \le C\min\{1,r^d u^{-d/2}\}.
\end{equation}
The supremum bound on the density and the uniform ball-volume bound
suffice for this estimate. The source enters only through the known
center of the ball, so no regularity or ellipticity of its motion is needed.
Set
\[
 A_r=\int_1^2\mathbf1_{\{X_i(s+u)\in B_r(x_0(s+u))\}}\,\dif u.
\]
The time-one lower density bound and the upper bound give
$cr^d\le\EE[A_r\mid\mathcal G_s]\le Cr^d$.
Write $I_u=\mathbf1_{\{X_i(s+u)\in B_r(x_0(s+u))\}}$.
Fubini's theorem and symmetry in the two time variables give
\[
 \EE[A_r^2\mid\mathcal G_s]
 =2\int_1^2\int_u^2\EE[I_u I_v\mid\mathcal G_s]\,\dif v\,\dif u.
\]
Conditional on $\mathcal G_{s+u}$, the probability of $I_v=1$ is at
most $C\min\{1,r^d(v-u)^{-d/2}\}$. Also
$\EE[I_u\mid\mathcal G_s]\le Cr^d$ for $1\le u\le2$.
The tower property therefore bounds the last display by
$Cr^d\int_0^1\min\{1,r^dw^{-d/2}\}\,\dif w$.
Split this integral at $r^2$. For $d=2$ it is
\[
 r^2+r^2\int_{r^2}^1w^{-1}\,\dif w
 =r^2+2r^2\log(1/r)\le Cr^2\log(1/r).
\]
For $d>2$ it is
\[
 r^2+r^d\frac{r^{2-d}-1}{d/2-1}\le C_dr^2.
\]
Multiplying by $Cr^d$ proves the respective second-moment bounds.
Conditional Cauchy--Schwarz therefore yields
\[
 \PP(\tau_i^s\le s+2\mid\mathcal G_s)
 \ge\PP(A_r>0\mid\mathcal G_s)
 \ge\frac{\EE[A_r\mid\mathcal G_s]^2}{\EE[A_r^2\mid\mathcal G_s]}
 \ge c/a_d(r).
\]
Repeat on intervals $[s+2k,s+2k+2]$. The bound holds after every
history, including previous failures, so the tower property gives
$\PP(\tau_i^s>s+2k\mid\mathcal G_s)\le(1-c/a_d(r))^k$.
This proves the tail and mean, then conditioning back on $\mathcal F_s$
proves the assertion. The bound also holds for an arbitrary independent
continuous source path under the same nonanticipating construction.
\end{proof}

\begin{corollary}[Restart tail]\label{cor:pair-restart-tail}
For a suitable $K_1$, $\PP(\tau_i^s>s+2K_1a_d(r)k\mid\mathcal F_s)\le2^{-k}$.
\end{corollary}
\begin{proof}
Choose $K_1$ at least the constant in the conditional mean bound.
At the beginning $u$ of any interval, conditional Markov's inequality gives
\[
 \PP(\tau_i^u-u>2K_1a_d(r)\mid\mathcal F_u)\le\tfrac12.
\]
On the event that contact has not yet occurred, this bounds the chance
of another failed interval. Conditioning successively at the deterministic
times $s+2jK_1a_d(r)$ and applying the tower property gives $2^{-k}$.
\end{proof}

\begin{proposition}[Direct-contact bound]\label{sub:prop:sde-upper}\label{lem:ito-fallback}
For every $X_0\in\mathcal I_K$, from arbitrary positions and histories,
\begin{equation}\label{sub:eq:sde-pair-tail}
 \PP\left(\max_{i\in[N]}(\tau_i^s-s)>t\mid\mathcal F_s\right)
 \le\min\{1,CN e^{-ct/a_d(r)}\}.
\end{equation}
The conditional mean additional time for all particles to contact the
source is at most $M_N=Ca_d(r)\log(N+1)$, for bounded drifts as well as $B=0$.
\end{proposition}
\begin{proof}
Take a union bound in \eqref{sub:eq:residual}. Independence of the
contact times is not needed. Let $U=\max_i(\tau_i^s-s)$ and choose
$t_0=(a_d(r)/c)\log(CN)$, increasing $C$ so $CN\ge1$.
Integrating the bound separately below and above $t_0$ gives
\[
 \begin{aligned}
 \EE[U\mid\mathcal F_s]
 &\le t_0+\int_{t_0}^\infty CN e^{-ct/a_d(r)}\,\dif t\\
 &=t_0+a_d(r)/c\le C'a_d(r)\log(N+1).
 \end{aligned}
\] Direct contact informs a
particle, so the same upper bounds hold for broadcast at every density.
\end{proof}

\end{revision}

\subsection{Supercritical expectation bounds}\label{app:interacting-means}
\begin{revision}
Let $X_0\in\mathcal I_K$ and fix $\alpha>0$.
Write $L_N=\log\log N$ and $\eta_N=(\log N)^{-\alpha}$.
We first work with independent Brownian particles and put $S=T_{\rm perc}$.
Theorem~\ref{thm:percolation-time} gives $\EE S=O(r^2)$ and, for any
fixed $A>0$,
\[
 \PP(S>s_*)\le CN^{-A},\qquad s_*=C_Ar^2(\log N)^3L_N.
\]
The retention proof uses no property of the source after first contact.
Thus the probability that the giant is not informed throughout the trials
starting at a deterministic $s$ is at most $\PP(S>s)+CN^{-A}$.
The contact trials involve only the ordinary Brownian particles, so
the same estimates hold for this general source.

Choose $q>4$ and put
\[
 h_f=C_Ar^2\log N\,L_N^2,\quad
 h_a=C_{\alpha,q}r^2L_N^3,\quad H_*=s_*+h_f.
\]
There are enough trials in $h_f$ to make the full-broadcast error
$CN^{-A}$, and enough in $h_a$ to make the fraction error
$C(\log N)^{-q}$. For each deterministic $0\le s\le H_*$, with
$s+h_f\le1$ or $s+h_a\le1$ respectively, the resulting inequalities are
\[
 \begin{aligned}
 \PP(T_{\rm br}>s+h_f)&\le\PP(S>s)+CN^{-A},\\
 \PP(T_{\rm br}(\eta_N)>s+h_a)&\le\PP(S>s)+C(\log N)^{-q}+CN^{-A}.
 \end{aligned}
\]
All times used here are less than one for large $N$, since $H_*+h_f=o(1)$.

Split the expectation integrals at $h_f$ and $h_a$, respectively:
\[
 \begin{aligned}
 \EE(T_{\rm br}\wedge H_*)
 &\le h_f+\int_0^{s_*}[\PP(S>s)+CN^{-A}]\,\dif s
 \le h_f+\EE S+CH_*N^{-A},\\
 \EE(T_{\rm br}(\eta_N)\wedge H_*)
 &\le h_a+\int_0^{(H_*-h_a)_+}
 [\PP(S>s)+C(\log N)^{-q}+CN^{-A}]\,\dif s\\
 &\le h_a+\EE S+CH_*((\log N)^{-q}+N^{-A}).
 \end{aligned}
\]
Moreover, the first tail inequality at $s=s_*$ gives
$\PP(T_{\rm br}>H_*)\le CN^{-A}$.
The additional fraction term is negligible because
\[
 H_*(\log N)^{-q}=O(r^2(\log N)^{3-q}L_N)=o(r^2L_N^3).
\]

For interacting particles, couple particles $1,\ldots,N$ to Brownian
particles and leave the source unchanged. Apply the preceding bounds at
the reduced radius, which differs by a fixed factor from $r$.
Since $H_*=o(r)$, the graph comparison holds throughout $[0,H_*]$
except with probability $CN^{-A}$. At every time in that interval the
interacting broadcast tail is at most the Brownian tail plus $CN^{-A}$.
Its integral therefore adds at most $CH_*N^{-A}$ to each truncated mean.
The probability of incomplete full broadcast at $H_*$ is still $CN^{-A}$.

Finally, Proposition~\ref{lem:ito-fallback} applies after every history
at $H_*$. On the event of incomplete broadcast it bounds the conditional
remaining mean by $M_N=Ca_d(r)\log(N+1)$. Hence
\[
 \EE(T_{\rm br}-H_*)_+
 \le M_N\PP(T_{\rm br}>H_*)\le CM_NN^{-A}=o(r^2)
\]
on taking $A>1$. The last comparison follows from
$M_NN^{-A}/r^2=O(N^{1-A}\log N)$ for $d\ge3$ and
$O(N^{1-A}(\log N)^2)$ for $d=2$.
Almost-full broadcast occurs no later than full broadcast, so its
remaining expectation obeys the same bound.
Combining these estimates proves
\[
 \EE T_{\rm br}=O(r^2\log N\,L_N^2),\qquad
 \EE T_{\rm br}(\eta_N)=O(r^2L_N^3).
\]
The high-probability estimate for a general source uses a time by which
$S$ is small with the prescribed failure probability. In dimension two,
that choice introduces the additional factor $q_2(N)$.
The expectation calculation instead uses
$\int_0^\infty\PP(S>s)\,\dif s=O(r^2)$ directly, so that factor is absent.
\end{revision}

\begin{revision}
\section{Discussion}
We obtain quantitative detection, giant-component, percolation, and
broadcast bounds for a \reviewblue{finite system on $\Man$} with bounded,
potentially history-dependent drifts. The time-uniform giant estimates
support rapid supercritical broadcast, while the subcritical lower
bound gives a polynomial separation between the two regimes.

Persistent isolation gives a full-broadcast lower bound
$\Omega(r_N^2\log N)$, with polynomially small failure probability and
in expectation, for every source in $\mathcal I_K$. It holds at every
fixed positive density and transfers to bounded interacting drifts.
In the supercritical regime it leaves a factor $(\log\log N)^2$ between
the lower and upper bounds. Closing this remaining gap, and the larger
gap between the subcritical upper and lower bounds, remains open.
Extending geometric control beyond the $O(r_N)$ comparison interval
for interacting particles would help address longer-time behavior.
On these short intervals, the comparison horizon is determined by keeping
the accumulated drift displacement, of order $BT$, small relative to $r_N$.
Restarting the coupling does not restore independent uniform positions,
so extending the argument requires additional geometric or distributional
control at the restart times.
The constants depend on the fixed manifold. Manifolds with boundary, noncompact spaces, and uniform estimates for collapsing families are outside the present scope. The present estimates also leave open near-critical scaling,
dimension growing with $N$, and propagation with a positive
transmission time per edge. These require additional control beyond
the fixed-dimension, fixed-distance-from-criticality setting studied here.

\end{revision}

\par\medskip\noindent\textbf{Declaration of AI assistance.}
\reviewblue{LLMs assisted with exposition, illustrative visualizations, and drafting and checking mathematical arguments. The authors are responsible for the statements, proofs, and references in the final manuscript.}

\label{last-body-page}

\clearpage
\bibliographystyle{plainnat}
\bibliography{giants-in-motion}

\clearpage
\appendix
\section{Geometric estimates used in the proofs}\label{sec:static}\label{sec:dynamic}\label{sec:kd-geometry}\label{app:completion}\label{app:notation-index}\label{app:static-details}
\begin{revision}
\paragraph{Coordinates.}\label{def:box}\label{app:box-coordinates}\label{app:tessellation}
Write $A=\exp_x(A')$, where $A'$ is a bounded-aspect rectangle
contained in a tangent ball of radius $C_*a_A$ about the origin,
$a_A$ is its shortest side, $L_A=a_A/r$, and $f_A=\exp_x^{-1}$.
The constants may depend on the fixed aspect and location bound $C_*$.
The requirement that $A'$ lie within $C_*a_A$ of the chart origin
is important for the error estimate below. A small subdivision far from
the origin of a fixed chart does not satisfy that requirement.
For such subdivisions we retain the distortion bound of the original
chart. Alternatively, at the subdivision center we change coordinates
linearly so the metric there is the identity. Smoothness then makes the
metric and volume-density errors tend uniformly to zero with the
subdivision diameter. We use this latter observation for the cells
of fixed rescaled size in the displacement argument.
\begin{lemma}[Coordinate comparison]\label{lem:main-flatten}
Uniformly over sufficiently small boxes,
\[
 d(y,z)=(1+O(a_A^2))|f_A(y)-f_A(z)|,
 \qquad \frac{\dif(f_A)_*\mu}{\dif u}=1+O(a_A^2).
\]
\end{lemma}
The estimates follow from $g_{ij}(u)=\delta_{ij}+O(|u|^2)$ in normal
coordinates and uniform bounds on the derivatives of the metric on the
compact manifold. Integrating the metric along curves gives the distance
comparison, as in Lemma~\ref{lem:uniform-coordinates}. Taking the square
root of its determinant gives the volume density.
See also \cite[Lemma~8]{dubin2026geometry}.

We will also use a finite family of larger coordinate rectangles
$A_i$ with smaller rectangles $Q_i$ satisfying
$\overline Q_i\subset\operatorname{int}A_i$ and $\bigcup_i Q_i=\mathcal M$.
One obtains such a family by the covering construction of
Section~\ref{sec:geometry-main} at a sufficiently small fixed scale.
The outer rectangles can be chosen to overlap in coordinate boxes of
positive volume whenever their centers are neighbors. Their neighbor
graph is connected. Since this family is finite,
\[
 h_*:=\min_i d(\overline Q_i,\mathcal M\setminus A_i)>0.
\]
Thus a path starting in $Q_i$ and leaving $A_i$ must travel a fixed
positive distance. This is the purpose of the buffer.
Subdividing these rectangles at scale $a$ produces $O(a^{-d})$ boxes
with bounded overlap. The disjoint family used for size sums is a
different construction, given in \eqref{eq:disjoint-box-family} below.

\paragraph{Static results used without proof.}
We use the local and manifold uniqueness estimates of
\cite[Lemmas~13--14]{dubin2026geometry}. We use the Euclidean giant-size
estimates of \cite{penrose-pisztora1996,penrose2003random} in coordinate
boxes. The consequences needed below are a giant fraction arbitrarily
close to $\pDim(\alpha\lambda)$, a smaller fraction for every competing
component, and exponentially small error in the rescaled box side.
For Poisson intensity $\alpha N\mu$, $\alpha\lambda>\lambdaCrit$,
the manifold uniqueness estimate is
\begin{equation}\label{eq:dgm-static-uniqueness}
 \PP\bigl(\text{there is not exactly one component of diameter}
                 \ \ge r\phi\bigr)
 \le Cr^{-d}e^{-c\phi},
 \qquad \phi\ge\phi_0,\quad r\phi\le c_0.
\end{equation}
Inside one box, their local estimate has error $Ce^{-cL}$ for a
fixed relative diameter threshold, where $L$ is the side in units of $r$.

In rescaled normal coordinates the intensity density is
$\alpha Nr^d(1+O(a_A^2))$. It is therefore close to $\alpha\lambda$,
uniformly in the chart. The metric comparison changes the connection
radius by a factor close to one. Choose these errors small enough to
keep the comparison intensities strictly supercritical.
For a bounded-aspect rectangle, cover it by a fixed number of overlapping
cubes of comparable side. Choose an overlap cube of comparable volume
for every neighboring pair. A giant in an overlap is larger than every
competing component of either parent cube when the size tolerance is
small enough. It therefore joins the two parent giants.
A union bound over this fixed family retains an error $Ce^{-cL}$.

Taking $\phi=K_q\log N$ in \eqref{eq:dgm-static-uniqueness} gives
\[
 Cr^{-d}e^{-c\phi}\le CN^{1-cK_q}.
\]
Thus $K_q$ can be chosen for any required power of $N^{-1}$.
Conditioning a Poisson count of mean $N$ to equal $N$ divides an error
probability by $\PP(\operatorname{Poi}(N)=N)\asymp N^{-1/2}$.
Choosing $K_q$ larger absorbs this cost whenever a global polynomial
bound is sufficient.

To pass from diameter to particle count, take a net of mesh $r$ on
$\mathcal M$, with at most $Cr^{-d}$ points. Every ball of radius
$Kr\log N$ is contained in a ball centered at the net of radius
$(K\log N+1)r$. The mean count there is at most $C_K(\log N)^d$.
A Chernoff bound followed by a union bound over the net gives a uniform
count bound $C_q(\log N)^d$, with any prescribed polynomial failure
probability after increasing the constant. A component of bounded
diameter lies in such a ball centered at any one of its particles.

\begin{lemma}[Poisson box bounds]\label{lem:main-poisson-box}\label{lem:box-second}\label{lem:box-volume}
For a Poisson process of intensity $\alpha N\mu$, with
$\alpha\lambda>\lambdaCrit$, fix $\eta>0$. For a normal box $A$ with
$a_A\le a_0(\mathcal M,\alpha,\lambda,\eta)$ sufficiently small and $L_A\ge L_0$, the following hold with failure $Ce^{-cL_A}$:
\[
 \left|\frac{|\CC_1(A)|}{\alpha N\mu(A)}-\pDim(\alpha\lambda)\right|\le\eta,
 \quad |\CC_2(A)|\le\eta\alpha N\mu(A),
 \quad \mu\left(A\cap\bigcup_{j\in\CC_1(A)}B_{r/2}(X_j)\right)\ge c\mu(A).
\]
\end{lemma}
\begin{proof}
\smallskip\noindent\emph{Component sizes.}
In coordinates, the intensity density differs from $\alpha N$ by
$O(a_A^2)$, and distances differ from coordinate distances by the
same relative order. Fix a small $\delta>0$ and then choose $a_0$
so both errors are smaller than the slack represented by $\delta$.
The coordinate point process can be placed between homogeneous
Poisson processes of intensities $(1-\delta)\alpha N$ and
$(1+\delta)\alpha N$. Use a reduced radius $(1-\delta)r$ for the
lower process and an enlarged radius $(1+\delta)r$ for the upper one,
increasing the slack by a fixed factor if needed. Every edge of the
lower graph is an edge of the manifold graph, and every manifold edge
is an edge of the upper graph.

Write $m=\alpha N\mu(A)$ and $p=\pDim(\alpha\lambda)>0$.
Continuity of the giant fraction, including the small change in expected
particle count, lets us choose $\delta$ so both comparison giants have
sizes in $[(p-\varepsilon)m,(p+\varepsilon)m]$, except with error
$Ce^{-cL_A}$. On the same event, every competing upper component has
at most $\varepsilon m$ particles.
Choose $\varepsilon<p/4$. The lower giant stays connected in the upper
graph and has more particles than any competing upper component.
It is consequently contained in the upper giant.

The component of the manifold graph containing the lower giant has
size between the two giant sizes. A competing component either lies
outside the upper giant or inside the upper giant minus the lower giant.
Its size is therefore at most
\[
 \max\{\varepsilon m,(p+\varepsilon)m-(p-\varepsilon)m\}
 =2\varepsilon m.
\]
This is smaller than the lower giant. Thus the containing component is
the largest manifold component. Taking $2\varepsilon\le\eta$ proves
both size bounds.

\smallskip\noindent\emph{Volume covered by the giant.}
\label{lem:kd-box}
Partition the rescaled rectangle into unit cubes, allowing partial cubes
at its boundary. There are at most $C L_A^d$ cubes. Their Poisson
counts $Z_Q$ are independent and have uniformly bounded means.
For a cutoff $K$, put $Y_Q=Z_Q\mathbf1_{\{Z_Q>K\}}$.
Fix a small $\tau>0$. The Poisson exponential moment shows that
\[
 \sup_Q\EE e^{\tau Y_Q}\longrightarrow1\quad\text{as }K\to\infty.
\]
For example, $e^{\tau Y_Q}\le1+e^{\tau Z_Q}\mathbf1_{\{Z_Q>K\}}$,
and the last expectation tends uniformly to zero because the means are
bounded and a larger exponential moment is uniformly finite.
The giant has at least $c_*L_A^d$ particles on the size event.
Choose $K$ so that the product exponential-moment bound gives
\[
 \PP\left(\sum_QY_Q>c_*L_A^d/2\right)
 \le e^{-\tau c_*L_A^d/2}\prod_Q\EE e^{\tau Y_Q}
 \le e^{-cL_A^d}.
\]
Thus at least half the giant's particles lie in cubes containing at most
$K$ points each. The giant must meet at least $cL_A^d$ distinct cubes.

Color the coordinate unit lattice by coordinate residues modulo a fixed
integer, say five. Some color contains a fixed fraction of these cubes,
and distinct cubes of that color are separated by a fixed positive
distance in rescaled coordinates. Select one giant particle in each.
For a sufficiently small fixed $\kappa>0$, the manifold balls of radius
$\kappa r\le r/2$ around the selected particles are disjoint.
Each intersects $A$ in volume at least $cr^d$. This remains true at
faces and corners of a rectangle by uniform coordinate comparison.
The covered volume is therefore at least
$cL_A^dr^d\ge c'\mu(A)$.

Finally, a set contained in a ball of coordinate radius $u$ meets at
most $C(1+u)^d$ unit cubes. Meeting $cL_A^d$ cubes forces coordinate
diameter at least $c'L_A$ for large $L_A$. Returning to manifold
distances proves diameter at least $c_0a_A$.
\end{proof}

\begin{revision}
\paragraph{Displacement robustness.}\label{app:planar-connections}
Subdivide a coordinate rectangle into cells with side lengths between
$Mr$ and $2Mr$, merging a short final interval into its neighbor when
necessary. Denote a cell by $Q_z$. Let $V_z$ be the union of cells at
coordinate lattice distance at most three from $Q_z$, and let $W_z$
use distance at most six. Intersect these neighborhoods with the original
rectangle at its faces. They are coordinate rectangles with uniformly
bounded aspect ratios. If a rectangle is too small for this construction,
increase the lower scale cutoff $L_0$ first. The width between $Q_z$
and the artificial boundary of $V_z$ is at least $cMr$.
The determining region $W_z$ contains $V_z$ and the neighborhoods
needed for its neighboring overlaps.

For every nearest-neighbor pair of cells, fix a coordinate box inside
$V_z\cap V_{z'}$ with side comparable to $Mr$. All constants in these
choices depend only on the dimension and the coordinate bounds.
There is a fixed upper bound on the number of determining regions
containing any given cell.

We now specify the good-cell event. At the comparison radii, require
the size estimates of Lemma~\ref{lem:main-poisson-box} in $V_z$ and
its prescribed overlap boxes. Require also that every component other
than the giant in $V_z$ have diameter less than one quarter of the
buffer width. Choose the size tolerance so an overlap giant is larger
than every competing component in either neighboring $V$-rectangle.
Finally, exclude pairs in $W_z$ whose distance is within $C\epsilon r$
of the unperturbed cutoff $r$, and exclude particles within
$C\epsilon r$ of any boundary used to define these boxes.
The constant $C$ is fixed large enough to include both comparison
radii and the allowed displacement errors. Write $\CC_z$ for the
selected reduced-radius giant in $V_z$.

Here and below an exiting path means a particle path in the geometric
graph starting in $Q_z$ and leaving $V_z$, not a Brownian trajectory.
Its portion before exit has diameter at least the buffer width minus
one edge length. It cannot lie in a competing component of $V_z$.
It therefore meets $\CC_z$. If two neighboring cells are good, their
overlap giant lies in both selected components by the size comparison.
These are the two deterministic properties of goodness that we use.
\begin{lemma}[Connections under small displacements]\label{lem:main-slack}\label{lem:kd-block}
For every $\delta>0$, suitable fixed $M$ and then $\epsilon>0$ make
a cell good with probability at least $1-\delta$, simultaneously
under displacements at most $\epsilon r$ and for intermediate graphs
between the chosen radius bounds. Goodness is determined in $W_z$.
\end{lemma}
\begin{proof}
First work at the unperturbed radius. Lemma~\ref{lem:main-poisson-box}
and the local uniqueness estimate in \cite[Lemma~13]{dubin2026geometry}
apply to the fixed finite family of neighborhoods and overlaps of one
cell. Their rescaled sides are comparable to $M$.
Take the relative diameter tolerance smaller than the ratio of the
buffer width to the neighborhood diameter. Take the size tolerance
smaller than the overlap giant fraction times the minimum volume ratio.
A union bound gives failure at most $Ce^{-cM}$.
Choose $M$ large enough to make this less than $\delta/3$.

For this fixed $M$, consider the excluded pairs. The second factorial
moment formula for a Poisson process and uniform volume comparison give
\[
 \begin{aligned}
 \EE\#\{\{x,y\}\subset W_z:|d(x,y)-r|\le C\epsilon r\}
 &\le C N^2\mu(W_z)\epsilon r^d\\
 &\le C_M\epsilon.
 \end{aligned}
\]
For each of the fixed number of box faces, its $C\epsilon r$-strip
has volume at most $C(Mr)^{d-1}\epsilon r$. The expected number of
particles in all such strips is at most $C_M\epsilon$ as well.
Markov's inequality bounds the probability of either exclusion failing
by $C_M\epsilon$.
Choose $\epsilon$ after $M$ so this is at most $\delta/3$ and all
comparison radii are supercritical.

On the exclusion event, no pair distance crosses any chosen cutoff
when the radius is varied or each endpoint moves by at most $\epsilon r$.
No particle crosses a prescribed box boundary either.
Thus all graphs and vertex memberships used in the size and crossing
comparisons agree with the unperturbed ones in the determining region.
This explains why the conclusion holds simultaneously for every allowed
displacement and every intermediate graph.

For a cell away from the origin of a fixed chart, linearly normalize
the metric at its center. The coordinate intensity and distance errors
on its $O(Mr)$ neighborhood tend uniformly to zero as $N\to\infty$.
They can be bounded by coupling the local Poisson laws and excluding
pairs within the resulting vanishing error of a cutoff. For fixed $M$
the expected number of discrepancies tends to zero, so it is below
$\delta/3$ for large $N$. All requirements involve only particles in
$W_z$. Disjoint determining regions therefore give independent good-cell
events for Poisson input. Adding the three errors proves the claim.
\end{proof}

\paragraph{Additional confinement for displacement robustness.}\label{lem:kd-confinement}
We first bound the probability of a large connected set of bad cells.
We then give the deterministic argument that confines components avoiding
the connected set selected from the good cells.

\smallskip\noindent\emph{The probability of a large bad set.}
Let $G$ be the nearest-neighbor lattice of cell indices. Join two indices
in $G^J$ when their $G$-distance is at most $J$.
Choose a fixed $J\ge2$ larger than the number of cell steps spanned by
any permitted particle edge or any of the neighborhood buffers.
All neighborhood-to-cell ratios are fixed, so $J$ can be fixed before
$M$ is chosen. Bad components are defined using $G^J$.

Each determining region intersects at most $D-1$ other determining
regions, for a fixed $D$. From any set of $m$ cells, greedily select a
cell and discard all cells with intersecting determining regions.
At least $m/D$ selections are possible. Their good-cell events are
independent, so the probability that the whole original set is bad
is at most $\delta^{m/D}$.
The graph $G^J$ has a fixed maximum degree. A connected set of $m$
cells containing a prescribed cell can be encoded by a spanning-tree
traversal of length at most $2m$. Hence the number of such sets is at
most $C_J^m$ for a fixed $C_J$.
There are at most $CL_A^d$ possible starting cells. Choose
$\delta$ so that $C_J\delta^{1/D}<1/2$, and then choose $M$ and
$\epsilon$ as in Lemma~\ref{lem:main-slack}. Summing over connected
sets proves
\begin{equation}\label{eq:bad-animal}
 \PP(\text{some bad component has at least }m\text{ cells})
 \le C L_A^d2^{-m}.
\end{equation}
For a fixed-size rectangle, $L_A^d\asymp r^{-d}\asymp N$.
This accounts for the polynomial prefactor in the later applications.

\smallskip\noindent\emph{Removing boundary effects.}
Reflect the finite cell array across its faces, periodically in each
coordinate, to obtain an array on $\mathbb Z^d$.
Copy each cell's good or bad status. This creates no new random trials.
The reflection is used only to make a deterministic lattice argument.
Suppose every original bad component has fewer than $m$ cells and
$Jm$ is smaller than a fixed fraction of the shortest side of the array.
A reflected bad component folds to a connected bad set in the original
array. Since folding does not increase lattice distance, this set lies
in one original bad component. Its diameter is at most $Jm$.
It cannot reach two successive reflection boundaries in any coordinate.
There are therefore at most $2^d$ copies of each original cell in this
reflected component, so its size is at most $2^dm$.
Absorb this fixed factor into the constants below.

\smallskip\noindent\emph{Filling finite holes around a bad component.}
Let $\CC$ be a reflected bad component. Denote the infinite component
of $G\setminus\CC$ by $\CC_\infty(\CC)$ and put
$F_{\CC}=\mathbb Z^d\setminus\CC_\infty(\CC)$.
Thus $F_{\CC}$ consists of $\CC$ together with all finite regions
separated from infinity by $\CC$.
It lies in the coordinate bounding box of $\CC$: a point outside that
box can travel to infinity in a coordinate direction without meeting
$\CC$. Since a $G^J$-connected set of $m$ cells has coordinate diameter
at most $Jm$, the filled set has diameter $O_J(m)$.

Its exterior collar is
\[
 S_{\CC}=\{z\in\CC_\infty(\CC):d_G(z,\CC)\le J\}.
\]
Every cell in this collar is good. Otherwise it would be a bad cell
within $G$-distance $J$ of $\CC$ and would belong to the same bad
component. The collar is connected in $G$ by
\cite[Theorem~4]{timar2013}, applied to $G$ and $G^J$.
To check its cycle hypotheses, use elementary lattice squares to
generate the cycle space of $G$. Their vertices have $G$-distance at
most two and thus form cliques in $G^J$. For an added edge of $G^J$,
join its endpoints by a shortest $G$-path. All vertices on this cycle
have mutual $G$-distance at most $J$, so this cycle also forms a clique
in $G^J$. The visible outer boundary in that theorem is exactly
$S_{\CC}$.

\smallskip\noindent\emph{How filled sets fit together.}
Distinct bad components are at $G$-distance greater than $J$.
Replace the edges of a $G^J$-path inside one bad component by shortest
$G$-paths. None can meet another bad component, since it has length
at most $J$. Thus each bad component lies wholly in one connected
component of the complement of any other.
If $\CC'$ lies in a finite region of $G\setminus\CC$, then a path
from infinity to $\CC'$ must first encounter $\CC$.
It follows that $\CC_\infty(\CC)\subseteq\CC_\infty(\CC')$ and
$F_{\CC'}\subseteq F_{\CC}$.

In the remaining case, each bad component is in the infinite complement
of the other. The filled sets are then disjoint. To verify this, suppose
a vertex lay in both. Within $F_{\CC}$ it can be joined to $\CC$ by
following its finite complementary region to its boundary, if needed.
Because $\CC$ is outside $F_{\CC'}$, this path must cross $\CC'$.
That would place a vertex of $\CC'$ in $F_{\CC}$, contrary to
$\CC'\subseteq\CC_\infty(\CC)$.
Thus two filled sets are either nested or disjoint.

Keep only maximal filled sets and let $U$ be their complement.
The boundary vertices of a filled set lie in its bad component.
A shortest path between two distinct maximal filled sets therefore
has endpoints in their respective bad components and length greater
than $J$. In particular the maximal filled sets are separated by more
than the range of a permitted particle edge.

The set $U$ is connected in $G$. Start with any finite lattice path
between two of its vertices. Whenever it enters a maximal filled set,
replace the excursion by a path in that set's connected exterior collar.
This collar cannot meet another maximal filled set. Indeed, a path of
length at most $J$ from a collar vertex to $\CC$ would then cross the
other set's bad boundary, contradicting separation of bad components.
The replacement thus stays in $U$ and avoids all filled sets.
Only finitely many replacements are needed along a finite path.
Also, every point of a filled set can leave its bounding box within
$O_J(m)$ steps. It follows that every lattice cell is within
$O_J(m)$ of $U$.

\smallskip\noindent\emph{Returning to particle components.}
Every cell of $U$ is good. Its selected particle component joins that
of every neighboring cell of $U$, through the prescribed overlap giant.
Since $U$ is connected, these components form one reduced-radius
connected set $\mathcal K$.
Assign every reflected cell the particle labels and connections of its
original cell. Adjacent reflected cells fold to adjacent original cells
or to the same cell. An overlap connection consequently folds to an
actual particle path, possibly with repeated vertices. The folded
$\mathcal K$ is therefore connected in the original particle graph.

Consider a particle component avoiding this set.
If it has a particle in a cell $Q_z$ with $z\in U$, it cannot leave
$V_z$: such a path would meet the selected component of that good cell.
Its diameter is then $O(Mr)$.
Otherwise all its particles lie in cells of the filled sets. Each edge
spans fewer than $J$ cell steps, so it cannot connect distinct maximal
filled sets. All its particles lie in one such set, whose physical
diameter is $O_J(Mrm)$. These two cases give a uniform confinement
bound $CMrm$, including all allowed displacements and intermediate graphs.

In a fixed rectangle take $m=C_q\log N$ in \eqref{eq:bad-animal}.
Increasing $C_q$ gives any prescribed polynomial failure bound.
For a local box and desired diameter tolerance $\xi a_A$, take
$m=c_\xi L_A/M$, with $c_\xi$ sufficiently small. The polynomial
prefactor $L_A^d$ is absorbed into the exponential for large $L_A$,
giving error $Ce^{-cL_A}$. Increase $L_0$ so the reflection condition
holds in this application.
The box giant has diameter at least $c_0a_A$ by
Lemma~\ref{lem:main-poisson-box}. If $\xi<c_0$, it cannot be a component
avoiding $\mathcal K$. It must contain $\mathcal K$, identifying the
exceptional component in the confinement assertion.

\end{revision}
\begin{revision}
\begin{lemma}[Two-radius confinement]\label{lem:two-radius-confinement}
Fix $\lambda>\lambdaCrit$ and $q>0$. For sufficiently small fixed
$\epsilon>0$, put $\rho_\pm=(1\pm8\epsilon)r$ and
$D^-=\CC_1(t_i,\rho_-)$ at a deterministic time $t_i$.
With probability at least $1-CN^{-q}$, every component of
\[
 G_N(t_i,\rho_+)\bigl[[N]\setminus D^-\bigr]
\]
has diameter at most $C_qr\log N$ and at most $C_q(\log N)^d$
particles. Consequently, after displacements of at most $\epsilon r$,
every component avoiding $D^-$ in an intermediate graph has the
same size bound and diameter at most $C_qr\log N+2\epsilon r$.
\end{lemma}
\begin{proof}
\smallskip\noindent\emph{Confinement within each fixed chart.}
Use the finite buffered cover
$\overline Q_\ell\subset\operatorname{int}A_\ell$ introduced above.
Apply the good-cell construction in each $A_\ell$ at radii $\rho_\pm$,
with bad-component cutoff $m=C_q'\log N$.
There are finitely many charts, and each has at most $CN$ cells.
Thus \eqref{eq:bad-animal} gives total failure at most
$CN2^{-C_q'\log N}$, which is at most $CN^{-q-2}$ on choosing $C_q'$
sufficiently large.

Write $\mathcal K_\ell^0$ for the connected set selected from good cells
in this construction. Let $\mathcal K_\ell$ be its entire component in
the reduced-radius graph restricted to $A_\ell$.
The exclusion of pair distances near the cutoff in the good-cell event
ensures that the graphs at $\rho_-$ and $\rho_+$ agree within every
good determining region. This is stronger than the assertion that a
selected reduced-radius component stays connected.
In particular, an enlarged-radius path starting in a good core and
crossing its buffer is a reduced-radius path until that exit. Its
pre-exit portion belongs to the selected component and hence to
$\mathcal K_\ell$. A path avoiding $\mathcal K_\ell$ cannot make this
crossing. The filled-region argument above therefore confines every
component of the enlarged graph after deleting $\mathcal K_\ell$ to
diameter $C_qr\log N$ inside $A_\ell$.

\smallskip\noindent\emph{Identification with the reduced-radius giant.}
The reduced-radius giant in $A_\ell$ has diameter at least a fixed
positive multiple of the side of $A_\ell$, by the box estimate.
For large $N$ this is greater than $C_qr\log N$.
It cannot avoid $\mathcal K_\ell^0$, so its whole reduced-radius
component is $\mathcal K_\ell$.
Apply the static manifold uniqueness estimate
\eqref{eq:dgm-static-uniqueness} at radius $\rho_-$ with threshold
$Kr\log N$. It identifies a unique global component of at least that
diameter. Every other global component has at most $C(\log N)^d$
particles by the uniform ball-count estimate. Since the local giant
has order $N\mu(A_\ell)$ particles, it lies in the global largest
component $D^-$. Thus $\mathcal K_\ell\subseteq D^-$ for every $\ell$.
This uses the static uniqueness input, not the local-to-global lemma
that will be deduced later.

\smallskip\noindent\emph{A residual component cannot leave its chart.}
Let $\mathcal C$ be a component of the enlarged graph after deleting
$D^-$. Choose one of its particles in $Q_\ell$, which is possible
because the inner sets cover the manifold.
If a path in $\mathcal C$ leaves $A_\ell$, the part inside $A_\ell$
before the first exit has diameter at least $h_*-\rho_+$.
That part avoids $\mathcal K_\ell\subseteq D^-$, contradicting the
local confinement bound for large $N$. Hence the whole component stays
in $A_\ell$ and has diameter at most $C_qr\log N$.

Choose a net of mesh $r$ on the manifold. There are at most $Cr^{-d}$
net points, and every ball of radius $C_qr\log N$ is contained in a
net-centered ball with radius larger by $r$. The latter count has mean
at most $C_q'(\log N)^d$. A Chernoff bound at a sufficiently large
multiple of that mean, followed by a union bound over the net, gives
the particle-count assertion with any prescribed polynomial error.
For this global bound, one may transfer from Poisson input by conditioning
the total count to equal $N$. Its probability is at least $cN^{-1/2}$,
so a Poisson failure bound $CN^{-q-2}$ remains at most $CN^{-q}$.

Finally, a component of an intermediate graph that avoids $D^-$ is
contained, as a set of particle labels, in one of these residual
enlarged-radius components before displacement. Moving each endpoint
by at most $\epsilon r$ increases pairwise distances by at most
$2\epsilon r$. Its diameter therefore increases by at most this amount,
and its cardinality is unchanged. This proves the last assertion.
\end{proof}
\end{revision}

\paragraph{Poisson--binomial comparison.}\label{app:local-binomial}
\begin{lemma}[Poisson--binomial coupling]\label{lem:poisson-binomial-coupling}
For fixed $\zeta>0$, uniform $N$-point input $\Phi_N$ can be coupled
between Poisson processes $\Pi_-,\Pi_+$ of intensities
$(1\mp\zeta)N\mu$, with failure $Ce^{-c_\zeta N}$.
\end{lemma}
\begin{proof}
Take an independent infinite sequence of uniform points and independent
counts $M_-\sim\operatorname{Poi}((1-\zeta)N)$ and
$J\sim\operatorname{Poi}(2\zeta N)$. Use the first $M_-$, $N$, and
$M_-+J$ points, respectively. Chernoff bounds give $M_-\le N\le M_-+J$
with the stated probability. Assigning each point one independent
Brownian path preserves inclusion for all times on this same event.
\end{proof}
\label{app:diameter-sandwich}
For local exponential errors we avoid conditioning on the total count.
Use instead the nested processes in Lemma~\ref{lem:poisson-binomial-coupling}.
Require a good determining region $W_z$ to contain no point of
$\Pi_+\setminus\Pi_-$. This difference is a Poisson process of
intensity $2\zeta N\mu$, independent of $\Pi_-$.
Since $\mu(W_z)\le C(Mr)^d$ and $Nr^d$ stays bounded,
\[
 \PP((\Pi_+\setminus\Pi_-)(W_z)>0)
 =1-e^{-2\zeta N\mu(W_z)}\le C_M\zeta.
\]
Choose $\zeta$ after $M$ so this additional error is within the
good-cell failure tolerance. This choice is fixed independently of $L_A$.

Goodness now depends on the restrictions of the two independent Poisson
processes $\Pi_-$ and $\Pi_+\setminus\Pi_-$ to $W_z$.
For disjoint determining regions these restrictions are independent.
Thus the same connected-bad-set estimate applies before imposing the
global event $\Pi_-\subseteq\Phi_N\subseteq\Pi_+$.
In a good region the lower and upper configurations agree, so every
intermediate configuration has exactly the same vertices there.
Together with the cutoff exclusion, it has the same local edges as well.
The deterministic confinement argument therefore holds simultaneously
for all intermediate configurations on this local event.

Intersect with the global inclusion event only at the end.
If $E$ denotes the collection of local events needed for confinement
and $I$ the global inclusion, then
\[
 \PP(E^c\cup I^c)\le Ce^{-cL_A}+Ce^{-c_\zeta N}.
\]
No conditional Poisson law is used in this inequality. In particular,
there is no factor $\sqrt N$ in the local error.

\begin{lemma}[Uniform particles in a box]\label{lem:main-static}
Under the same small-box assumptions, the Poisson box size and coverage bounds hold for $N$ independent $\mu$-points with error $Ce^{-cL_A}+Ce^{-c_\zeta N}$, where $\zeta$ is fixed independently of $L_A$. For every fixed $\xi>0$,
the giant has diameter at least $c_0a_A$ and every other component has
diameter below $\xi a_A$, with the same error. These statements also
hold after deleting one particle specified in advance.
\end{lemma}
\begin{proof}
Use the nested Poisson coupling with sufficiently small fixed $\zeta$.
For the lower and upper processes, the expected giant sizes per unit
volume are close to
$(1-\zeta)N\pDim((1-\zeta)\lambda)$ and
$(1+\zeta)N\pDim((1+\zeta)\lambda)$, respectively.
Continuity of $\alpha\pDim(\alpha\lambda)$ at $\alpha=1$ permits
both to be within any prescribed tolerance of $N\pDim(\lambda)$.
The lower giant is too large to lie in a competing upper component.
Thus it is contained in the upper giant. The same size argument as in
Lemma~\ref{lem:main-poisson-box} identifies the largest intermediate
component and bounds every competitor by the larger of the upper
second-component size and the difference of the two giant sizes.
This proves the binomial size assertions.

For coverage, apply the separated-cube construction to the lower Poisson
giant. It is contained in the binomial giant on the inclusion event,
so its disjoint balls also provide coverage by the binomial giant.
The same lower giant gives the diameter lower bound.
For confinement, impose the added-point exclusion just described and
apply the deterministic good-cell argument with diameter tolerance $\xi$.
The lower giant has macroscopic box diameter and is therefore the
exceptional component. Every other intermediate component has diameter
less than $\xi a_A$. Add the local and global coupling errors to obtain
$Ce^{-cL_A}+Ce^{-c_\zeta N}$ in all these assertions.

If a particle specified in advance is deleted, the remaining positions
are still independent with law $\mu$. Apply the argument with $N-1$
in place of $N$. Since $(N-1)r^d\to\lambda$ and $(N-1)/N\to1$,
the same conclusions follow after a fixed adjustment of the tolerances.
\end{proof}

\paragraph{Global and local consequences.}
\begin{proof}[Proof of Corollary~\ref{lem:static-global-giant}]
We first establish the global conclusions from the appendix's local
box and confinement estimates, without using the local-to-global
inclusion in Lemma~\ref{lem:main-local}.
For size sums, put $b_N=\sqrt{r\log N}$, fix $\zeta>0$, and choose
pairwise disjoint coordinate boxes $\mathcal D_{b_N,\zeta}^{(N)}$,
with side lengths comparable to $b_N$,
such that
\begin{equation}\label{eq:disjoint-box-family}
 \mu\!\left(\bigcup_{D\in\mathcal D_{b_N,\zeta}^{(N)}}D\right)
 \ge1-\zeta,\qquad |\mathcal D_{b_N,\zeta}^{(N)}|=O(b_N^{-d}).
\end{equation}
Here is a construction of this family. Assign every point to the first
chart containing it in a fixed ordering of a finite atlas.
This gives a measurable partition. By regularity of $\mu$, choose in
each part a compact subset so the total omitted volume is less than
$\zeta/4$. These finitely many disjoint compact sets have disjoint
open neighborhoods, each contained in its chart. A sufficiently fine
finite coordinate grid covers the compact subsets by rectangles inside
those neighborhoods, with only null overlaps along faces.
Discarding or slightly shrinking faces if necessary gives finitely many
disjoint coordinate rectangles covering volume at least $1-\zeta/2$.

Tile the interiors of these fixed rectangles by boxes of side $b_N$.
The unused strips along their finitely many faces have volume $O(b_N)$.
For large $N$ this is less than $\zeta/2$, proving the volume bound.
Each retained box has volume at least $cb_N^d$, so their number is
$O(b_N^{-d})$. The original fixed charts are chosen small enough for
the required metric and density tolerances. Their fixed distortions,
not an error at the smaller subdivision scale, are used for these boxes.

\smallskip\noindent\emph{The global component and its competitors.}
Above criticality, apply the static manifold uniqueness input at radius
$r$ with threshold $Kr\log N$. The uniform ball-count estimate bounds
all competing components by $C(\log N)^d$ particles.
For the version with displacement, construct reduced-radius giants
in the finite buffered atlas. Their overlap regions have fixed positive
volume. On the joint local event an overlap giant has order $N$
particles, exceeding the competing-component size in either parent
rectangle. It is consequently part of both parent giants.
The connected overlap graph joins these giants into one set $S$.
The good-cell construction makes their connections persist under the
permitted displacement and radius perturbation.

A component avoiding $S$ cannot leave an outer rectangle $A_i$ after
starting in its inner rectangle $Q_i$. Its portion before exit would
have diameter at least $h_*/2$ for large $N$, while local confinement
bounds it by $Cr\log N$. Since the inner rectangles cover the manifold,
every competing component is confined to one chart. It has diameter
$O(r\log N)$ and at most $C(\log N)^d$ particles.

\smallskip\noindent\emph{A lower bound for the global size.}
Write $\theta=\pDim(\lambda)$ and use the disjoint family
$\mathcal D=\mathcal D_{b_N,\zeta}^{(N)}$ above.
The side in units of $r$ is $b_N/r\gg\log N$.
Summing the local failure probabilities over $O(b_N^{-d})$ boxes
therefore gives an error smaller than any fixed power of $N^{-1}$.
On the resulting event, each local giant has at least
$(\theta-\eta_0)N\mu(D)$ particles and diameter at least $cb_N$.
Since $b_N\gg r\log N$, it cannot belong to a global competing
component. It is part of the global giant.
The boxes are disjoint, so
\[
 |\CC_1|\ge\sum_{D\in\mathcal D}|\CC_1(D)|
 \ge(\theta-\eta_0)N\sum_{D\in\mathcal D}\mu(D)
 \ge(\theta-\eta_0)(1-\zeta)N.
\]

\smallskip\noindent\emph{An upper bound for the global size.}
Apply the local confinement construction inside each $D$ with cutoff
$m=C_q\log N$. Its polynomial failure bound can also be summed over
the disjoint family. A global-giant particle in $D$ but outside
$\CC_1(D)$ belongs to a local competing component.
That local component must have a path to the exterior of $D$.
Otherwise it would itself be the entire global component of that
particle and could not be the global giant. Follow such a path to its
first exit. The last vertex inside $D$ is within one edge length of
the boundary, and local confinement puts every vertex of its local
component within $Cr\log N$ of that boundary.

Let $B_N$ be the union of these boundary strips. The total face area
of the boxes is $O(b_N^{-1})$, so
\[
 \mu(B_N)\le C\frac{r\log N}{b_N}=o(1).
\]
The count in this deterministic set is binomial with mean $N\mu(B_N)$.
For every fixed $\eta_1>0$, a Chernoff bound makes the probability that
it exceeds $\eta_1N$ exponentially small for large $N$.
Let $O_N$ be the region omitted by the disjoint family.
It has volume at most $\zeta$, and another Chernoff bound gives at
most $2\zeta N$ particles there except with error $e^{-c_\zeta N}$.
Every global-giant particle is therefore counted either in a local giant,
in $B_N$, or in $O_N$. Hence
\[
 |\CC_1|\le\sum_{D\in\mathcal D}|\CC_1(D)|+\eta_1N+2\zeta N
 \le(\theta+\eta_0+\eta_1+2\zeta)N.
\]
Choose $\zeta,\eta_0,\eta_1$ sufficiently small compared with the
required $\eta$. Together with the lower bound, this gives the strict
size tolerance in the corollary.

For the displaced version apply these size estimates at the bounding
radii. Their limiting intensities differ from $\lambda$ by arbitrarily
small fixed factors. Continuity of $\pDim$ makes the bounding giant
fractions as close to $\theta$ as required. The connected set $S$
lies between these bounding giants, and the preceding confinement
argument controls its competitors. It is therefore the largest
intermediate component and satisfies the same size tolerance.
In particular, a box giant of side $Kr\log N$ joins this component
when its diameter lower bound exceeds the global competing-component
diameter bound. Choose $K$ sufficiently large for that comparison.

\label{sec:subcritical}\label{lem:kd-subcritical}
\begin{revision}
Below criticality, increase intensity and radius slightly while remaining
subcritical. The Euclidean component containing an added point then has
exponential tails for both its cardinality and its radius in rescaled
coordinates \cite[Section~10.1]{penrose2003random}. Use a finite buffered
atlas with metric and density distortions smaller than this fixed slack,
and dominate the binomial input by a Poisson process as in
Lemma~\ref{lem:poisson-binomial-coupling}. A component starting in an inner
chart either stays in the outer chart, where the cardinality tail applies,
or crosses its fixed-width buffer, an event of probability $Ce^{-c/r}$.
For the dominating Poisson process, let $Y_u$ count particles whose
components have at least $u$ vertices. The Poisson insertion formula
gives its expectation as the intensity integral of the corresponding
probability for a particle inserted at $x$.
The local cardinality tail bounds this probability by $Ce^{-cu}$
unless its component crosses the chart buffer, whose probability is
$Ce^{-c/r}$. Uniformity in $x$ therefore gives
\[
 \EE Y_u\le CN(e^{-cu}+e^{-c/r}).
\]
If a component has at least $u$ vertices then $Y_u\ge1$.
Markov's inequality and the Poisson coupling failure now give, at each
deterministic time $t$ and for $u\ge1$,
\begin{equation}\label{eq:subcritical-static-cardinality}
 \PP\bigl(|\CC_1(t,r)|\ge u\bigr)
 \le CN e^{-cu}+CN e^{-c/r}+Ce^{-cN}.
\end{equation}
Taking $u=K'\log N$ with $K'$ sufficiently large gives any prescribed
polynomially small error. Hence the largest component has $O(\log N)$
particles, globally and in every induced box graph, and diameter
$O(r\log N)$. The local size is $o(N\mu(A))$ at side $Kr\log N$.
\end{revision}
\end{proof}

\begin{proof}[Proof of Lemma~\ref{lem:main-local}]
For $\lambda<\lambdaCrit$, dominate the coordinate configuration
by a slightly denser, still-subcritical Poisson graph. The rooted
component-cardinality tail gives
$\PP(|\CC_1(B)|>\eta N\mu(B))\le CL^d e^{-c_\eta L^d}+Ce^{-cN}$.
For $L\ge L_0$, the polynomial $L^d$ is absorbed by
$e^{-c_\eta L^d/2}$, which is at most $Ce^{-c'L}$.
Also $L\le\ell_0/r=O(N^{1/d})$, so $e^{-cN}$ can be absorbed into
this bound. This proves (ii), since
$\pDim(\lambda)=0$ and $|\CC_2(B)|\le|\CC_1(B)|$.
We now assume $\lambda>\lambdaCrit$.
The mass, second-component, coverage, and diameter estimates follow
from Lemmas~\ref{lem:main-poisson-box} and~\ref{lem:main-static}.
Choose $\ell_0$ small enough for these estimates and all fixed
coordinate enlargements below. We prove local-to-global inclusion
in two ranges.

If $L\le K_*\log N$, double $B$ concentrically until its side lies
between $K_*r\log N$ and $2K_*r\log N$. For successive cubes $B_j\subset B_{j+1}$, uniform volume comparison
gives $\mu(B_{j+1})\le K_v\mu(B_j)$ with a fixed $K_v$.
Choose $\eta_0>0$ so that $\theta-\eta_0>K_v\eta_0$, where
$\theta=\pDim(\lambda)>0$. On the joint size event,
\[
 |\CC_1(B_j)|\ge(\theta-\eta_0)N\mu(B_j)
 >\eta_0N\mu(B_{j+1})\ge|\CC_2(B_{j+1})|.
\]
The first component is connected in the next box, so its containing
component must be that box's giant. Induction puts the original box
giant inside the giant of the final cube. The final giant joins the
global giant by its diameter, using the global confinement estimate
with $K_*$ sufficiently large. The error is
\[
 C\sum_{j\ge0}e^{-c2^jL}+C\log N\,e^{-cN}+CN^{-q}
 \le Ce^{-c'L},
\]
To bound the first sum, use $2^jL\ge L+jL$ and sum a geometric
series. For the last term, $L\le K_*\log N$ implies
$N^{-q}\le e^{-(q/K_*)L}$. Choose $q$ large enough for the desired
exponential rate. The count-error term is smaller still for large $N$.

If $L>K_*\log N$, the box giant has diameter at least $c_0rL$
and order $N\mu(B)$ particles, except with error $Ce^{-cL}$.
Choose a fixed $\xi<c_0/2$, small enough that the particle-count
bound in a ball of radius $\xi rL$ is less than the box giant's
lower size bound. Apply \eqref{eq:dgm-static-uniqueness} with
$\phi=\xi L$. Reduce $\ell_0$ so $r\phi$ is in its allowed range.
Conditioning the Poisson count to equal $N$ costs at most $C\sqrt N$,
so the global uniqueness failure is at most
$CN^{3/2}e^{-cL}\le Ce^{-c'L}$ for sufficiently large $K_*$.
The resulting unique component of diameter at least $\xi rL$
contains the box giant. Every other component lies in a ball of
radius $\xi rL$ and has fewer particles than that giant by the
choice of $\xi$, so this is the largest component. For the particle-count comparison, cover the manifold by a net with
mesh a fixed fraction of $\xi rL$. Its cardinality is at most $CN$.
Every ball of radius $\xi rL$ lies in a net-centered ball of radius
$2\xi rL$, whose mean count is at most $C\xi^dL^d$.
Choose $\xi$ so this is less than half the lower bound $cL^d$ for
the box giant. Chernoff's inequality then gives failure $Ce^{-c'L^d}$
per net point, and $CN e^{-c'L^d}$ overall.
Because $L>K_*\log N$, the polynomial prefactors in both this bound
and $N^{3/2}e^{-cL}$ are absorbed by reducing the exponential rate
and choosing $K_*$ sufficiently large. This proves (i). The binomial coupling
error $Ce^{-cN}$ is absorbed as well, since $L\le\ell_0/r=O(N^{1/d})$.
\end{proof}

\begin{proof}[Proof of Corollary~\ref{cor:local-contact}]
\smallskip\noindent\emph{A comparison process near the prescribed point.}
Use normal coordinates centered at $x$ and rescale distances by $r^{-1}$.
Choose $\rho_-<\lambda$ and $a_-<1$ so close to their upper endpoints
that $\rho_-a_-^d>\lambdaCrit$. Put
$\theta_-:=\pDim(\rho_-a_-^d)>0$.
The coordinate intensity and metric estimates, together with the nested
Poisson coupling, allow a homogeneous process of intensity $\rho_-$
to be placed below the local particle configuration. Edges of length
at most $a_-$ in rescaled coordinates are then manifold edges of length
at most $r$. The global inclusion failure has probability $Ce^{-cN}$.

Choose the size tolerance after fixing $\rho_-$ and $a_-$.
If $m_-$ is the expected lower-process box count and $m_+$ the upper
comparison count, their ratio is bounded below by a positive constant.
We may therefore choose $\varepsilon$ so that
\[
 (\theta_--\varepsilon)m_->\varepsilon m_+.
\]
This ensures that the lower box giant is larger than every competing
upper component, and thus belongs to the actual box giant whenever
the box estimates and inclusion hold.

\smallskip\noindent\emph{Using an infinite path only to find local contact.}
Extend the lower Poisson process to all of $\mathbb R^d$ and add the
origin as a test vertex with connection radius $a_-$.
It belongs to an infinite component with probability $\theta_-$.
On this event choose a simple infinite graph path from the origin and
stop immediately before its first exit from the centered box.
The last vertex inside is within $a_-$ of the box boundary.
Removing the test origin leaves a connected path whose first vertex
is within $a_-$ of zero and whose last vertex is at distance at least
$cL-a_-$ from zero. Its diameter is at least $cL-2a_-$.

The local confinement estimate says that every component other than
the lower box giant has diameter below $\xi L$ in these coordinates,
except with probability $Ce^{-cL}$. Choose $\xi<c/2$ and then $L_0$
large enough that $cL-2a_->\xi L$. The stopped path must belong to
the lower box giant. In particular this giant has a particle within
$a_-$ of the origin. The size comparison places it in the actual
box giant, so that particle gives contact within manifold distance $r$.

Let $P$ be the event of origin percolation for the extended process,
$E$ the required unconditioned box events, and $I$ the coupling event.
No independence between these events is needed:
\[
 \PP(P\cap E\cap I)\ge\PP(P)-\PP(E^c)-\PP(I^c)
 \ge\theta_--Ce^{-cL}-Ce^{-cN}.
\]
Choose $L_0$ and then $N$ so the two errors sum to at most
$\theta_-/2$. We obtain
\[
 \PP\{d(x,\CC_1(B))\le r\}\ge p:=\theta_-/2>0.
\]
All coordinate, intensity, and volume bounds are uniform in the center
and frame, so the same $p$ works throughout the manifold.
\end{proof}

\end{revision}

\end{document}